\documentclass[11pt,a4paper,reqno]{amsart}
\usepackage[T1]{fontenc}
\usepackage{lmodern,amsmath,amssymb,amsthm}
\IfFileExists{mathtools.sty}{\usepackage{mathtools}}{}
\usepackage[left=3.2cm,right=3.2cm,top=3.2cm,bottom=2.5cm]{geometry}
\usepackage{array,enumitem,microtype}
\usepackage[nointegrals]{wasysym}
\usepackage[colorlinks=true,linkcolor=blue,citecolor=blue,urlcolor=blue]{hyperref}
\makeatletter
\@ifundefined{subjclassname@2020}{%
  \@namedef{subjclassname@2020}{\textup{2020} Mathematics Subject Classification}%
}{}
\IfFileExists{pgflibraryarrows.meta.code.tex}{%
  \IfFileExists{tikzlibraryquotes.code.tex}{%
    \IfFileExists{tikz-cd.sty}{\usepackage{tikz-cd}}{}%
  }{}%
}{}
\ifcsname tikzcd\endcsname\else
\usepackage{tikz}
\usetikzlibrary{matrix}

\def\ihdc@axis{\fontdimen22\textfont2}
\pgfdeclareshape{ihdc math node}{%
  \inheritsavedanchors[from=rectangle]
  \inheritanchor[from=rectangle]{base}
  \inheritanchor[from=rectangle]{north}
  \inheritanchor[from=rectangle]{south}
  \inheritbackgroundpath[from=rectangle]
  \anchor{center}{\pgf@anchor@rectangle@center\pgf@y=\ihdc@axis}
  \anchor{west}{\pgf@anchor@rectangle@west\pgf@y=\ihdc@axis}
  \anchor{east}{\pgf@anchor@rectangle@east\pgf@y=\ihdc@axis}
  \anchorborder{%
    \pgf@xb=\pgf@x
    \pgf@yb=\pgf@y
    \southwest
    \pgf@xa=\pgf@x
    \northeast
    \advance\pgf@x by-\pgf@xa
    \pgf@xc=.5\pgf@x
    \advance\pgf@xa by\pgf@xc
    \ifdim\pgf@yb>0pt
      \pgf@yc=\pgf@y
      \advance\pgf@yc by-\ihdc@axis
    \else
      \southwest
      \pgf@yc=-\pgf@y
      \advance\pgf@yc by\ihdc@axis
    \fi
    \edef\ihdc@border{%
      \noexpand\pgfpointborderrectangle
        {\noexpand\pgfqpoint{\the\pgf@xb}{\the\pgf@yb}}%
        {\noexpand\pgfqpoint{\the\pgf@xc}{\the\pgf@yc}}%
    }%
    \pgf@process{\ihdc@border}%
    \advance\pgf@x by\pgf@xa
    \advance\pgf@y by\ihdc@axis
  }
}
\tikzset{
  ihdc diagram/.style={baseline=0pt,/ihdc diagram/.cd,row sep=normal,column sep=normal},
  /ihdc diagram/row sep/.is choice,
  /ihdc diagram/row sep/normal/.style={/tikz/row sep=1.8em},
  /ihdc diagram/row sep/small/.style={/tikz/row sep=0.9em},
  /ihdc diagram/column sep/.is choice,
  /ihdc diagram/column sep/normal/.style={/tikz/column sep=2.4em},
  /ihdc diagram/column sep/large/.style={/tikz/column sep=3.6em},
  /ihdc diagram/column sep/small/.style={/tikz/column sep=1.2em},
  /tikz/ihdc cell/.style={shape=ihdc math node,inner xsep=1ex,inner ysep=0.85ex},
  /tikz/ihdc arrow/.style={draw,line width=+\the\fontdimen8\textfont3,-ihdc arrowhead},
  /tikz/ihdc/dashed/.style={dash pattern=on 7\pgflinewidth off 4\pgflinewidth},
  /tikz/ihdc/equal/.style={-,double=white,double distance between line centers=0.45ex},
  /tikz/ihdc/hook/.style={ihdc hook-ihdc arrowhead},
  /tikz/ihdc/two heads/.style={-ihdc double to},
  /tikz/ihdc label/.style={auto,inner sep=0.5ex,
    font=\everymath\expandafter{\the\everymath\scriptstyle}}
}
\def\ihdc@tipends{%
  \pgfarrowsleftextend{+-5.7\pgflinewidth}%
  \pgfarrowsrightextend{+.5\pgflinewidth}%
  \@ifundefined{pgfarrowssetlineend}{}{%
    \pgfarrowssetlineend{-.5\pgflinewidth}%
  }%
}
\def\ihdc@tip{%
  \pgfsetdash{}{0pt}%
  \pgfsetroundcap
  \pgfsetroundjoin
  \pgfpathmoveto{\pgfqpoint{-5.2\pgflinewidth}{6\pgflinewidth}}%
  \pgfpathcurveto
    {\pgfqpoint{-4.250012\pgflinewidth}{2.4\pgflinewidth}}%
    {\pgfqpoint{-2.132988\pgflinewidth}{.7\pgflinewidth}}%
    {\pgfpointorigin}%
  \pgfpathcurveto
    {\pgfqpoint{-2.132988\pgflinewidth}{-.7\pgflinewidth}}%
    {\pgfqpoint{-4.250012\pgflinewidth}{-2.4\pgflinewidth}}%
    {\pgfqpoint{-5.2\pgflinewidth}{-6\pgflinewidth}}%
  \pgfusepathqstroke
}
\pgfarrowsdeclare{ihdc arrowhead}{ihdc arrowhead}{\ihdc@tipends}{\ihdc@tip}
\pgfarrowsdeclare{ihdc double to}{ihdc double to}
  {\ihdc@tipends\pgfarrowsleftextend{+-9.3\pgflinewidth}}{%
    \pgftransformxshift{-3.6\pgflinewidth}%
    \ihdc@tip
    \pgftransformxshift{3.6\pgflinewidth}%
    \ihdc@tip
  }
\pgfarrowsdeclare{ihdc hook}{ihdc hook}{%
  \pgfarrowsleftextend{+-.5\pgflinewidth}%
  \pgfarrowsrightextend{+3.6\pgflinewidth}%
  \@ifundefined{pgfarrowssetlineend}{}{\pgfarrowssetlineend{0pt}}%
}{%
  \pgfsetdash{}{0pt}%
  \pgfsetroundcap
  \pgfsetmiterjoin
  \begingroup
    \pgf@x=3.1\pgflinewidth
    \pgftransformxscale{\pgf@sys@tonumber\pgf@x}%
    \pgf@y=-2.45\pgflinewidth
    \pgftransformyscale{\pgf@sys@tonumber\pgf@y}%
    \pgfpathmoveto{\pgfqpoint{0pt}{2pt}}%
    \pgfpatharc{90}{-90}{1pt}%
  \endgroup
  \pgfusepathqstroke
}
\let\ihdc@paths\@empty
\newenvironment{tikzcd}[1][]{%
  \tikzpicture[ihdc diagram,/ihdc diagram/.cd,#1]%
  \let\arrow\ihdc@arrow
  \let\ar\ihdc@arrow
  \global\let\ihdc@paths\@empty
  \matrix (ihdc matrix) [matrix of math nodes,inner sep=0pt,
    every cell/.append style={ihdc cell}]\bgroup
}{%
  \pgfmatrixendrow\egroup;
  \ihdc@paths
  \endtikzpicture
}

\def\ihdc@arrow[#1]{\relax\ihdc@split#1,\@nil}
\def\ihdc@split#1,#2\@nil{%
  \edef\ihdc@from{ihdc matrix-\the\pgfmatrixcurrentrow-\the\pgfmatrixcurrentcolumn}%
  \edef\ihdc@to{ihdc matrix-\number\numexpr\pgfmatrixcurrentrow
    \csname ihdc@row@#1\endcsname\relax-\number\numexpr\pgfmatrixcurrentcolumn
    \csname ihdc@col@#1\endcsname\relax}%
  \def\ihdc@style{ihdc arrow}%
  \let\ihdc@node\@empty
  \@for\ihdc@part:=#2\do{%
    \expandafter\ihdc@option\ihdc@part\@nil
  }%
  \edef\ihdc@saved{%
    \noexpand\path[\ihdc@style] (\ihdc@from) to
    \unexpanded\expandafter{\ihdc@node} (\ihdc@to);%
  }%
  \expandafter\g@addto@macro\expandafter\ihdc@paths\expandafter{\ihdc@saved}%
}
\def\ihdc@row@r{+0}\def\ihdc@col@r{+1}
\def\ihdc@row@l{+0}\def\ihdc@col@l{-1}
\def\ihdc@row@d{+1}\def\ihdc@col@d{+0}
\def\ihdc@row@ur{-1}\def\ihdc@col@ur{+1}
\def\ihdc@option#1\@nil{%
  \if\relax\detokenize{#1}\relax\else
    \ihdc@optionstart#1\@nil
  \fi
}
\def\ihdc@optionstart#1#2\@nil{%
  \ifx"#1%
    \ihdc@label#2\@nil
  \else
    \edef\ihdc@style{\ihdc@style,/tikz/ihdc/#1#2}%
  \fi
}
\def\ihdc@label#1"#2\@nil{%
  \if\relax\detokenize{#2}\relax
    \def\ihdc@node{node[ihdc label] {$#1$}}%
  \else
    \def\ihdc@node{node[ihdc label,swap] {$#1$}}%
  \fi
}
\fi
\makeatother
\setlist[enumerate,1]{label=\textup{(\arabic*)},leftmargin=*,labelindent=1em}
\allowdisplaybreaks[3]
\numberwithin{equation}{section}
\theoremstyle{plain}
\newtheorem{theorem}{Theorem}[section]
\newtheorem{proposition}[theorem]{Proposition}
\newtheorem{lemma}[theorem]{Lemma}
\newtheorem{corollary}[theorem]{Corollary}
\theoremstyle{definition}
\newtheorem{definition}[theorem]{Definition}
\newtheorem{example}[theorem]{Example}
\theoremstyle{remark}
\newtheorem{remark}[theorem]{Remark}
\theoremstyle{plain}
\newtheorem{mainthm}{Theorem}

\newcommand{\ang}{\textnormal{\pentagon}}
\newcommand{\M}{\mathcal M}
\newcommand{\A}{\mathcal A}
\newcommand{\T}{\mathcal T}
\newcommand{\R}{\mathcal R}
\newcommand{\V}{\mathcal V}

\newcommand{\E}{\mathcal E}
\newcommand{\Fc}{\mathcal F}

\newcommand{\Db}{D^b}
\newcommand{\Kb}{K^b}
\newcommand{\add}{\operatorname{add}}
\newcommand{\Hom}{\operatorname{Hom}}
\newcommand{\Ext}{\operatorname{Ext}}
\newcommand{\nExt}{n\text{-}\operatorname{Ext}}
\newcommand{\eff}{\operatorname{eff}}
\newcommand{\fp}{\operatorname{mod}}
\newcommand{\thick}{\operatorname{thick}}
\newcommand{\im}{\operatorname{Im}}
\newcommand{\Ker}{\operatorname{Ker}}
\newcommand{\Z}{\mathbb Z}
\newcommand{\Un}{\mathcal U_n}

\title[Bounded $n$-derived categories]{Bounded $n$-derived categories of $n$-abelian categories}
\author{Jing He and Jin He}
\address{School of Mathematics and Statistics,
Hunan University of Technology and Business, 410205  Changsha, Hunan, P. R. China}
\email{jinghe1003@163.com}

\address{School of Mathematics and Statistics, Hunan University of Technology and Business, 410205  Changsha, Hunan, P. R. China}
\email{hejinmath@163.com}
\date{}
\subjclass[2020]{18G80; 18G15; 16G10}
\keywords{$n$-abelian category; bounded $n$-derived category; $(n+2)$-angulated category; cluster tilting subcategory; Yoneda extension}
\hypersetup{pdftitle={Bounded n-derived categories of n-abelian categories},pdfauthor={Jing He and Jin He}}
\begin{document}
\begin{abstract}
We introduce an intrinsic notion of a bounded $n$-derived category for an $n$-abelian category. It recovers the usual bounded derived category for $n=1$. For $n\geq2$, we prove that such a category exists precisely when the canonical abelian envelope has homological dimension at most $n$. When it exists, it is unique up to $(n+2)$-angulated equivalence compatible with the stalk embeddings. For every $n\geq2$, we exhibit the obstruction to existence in examples that realize all Yoneda extensions in an ambient $(n+2)$-angulated category.
\end{abstract}
\maketitle

\section{Introduction}\label{sec:introduction}

Let $\A$ be an abelian category and let $D^b(\A)$ denote its bounded derived category. We identify $X\in\A$ with its stalk complex in degree zero and write $[q]$ for the $q$th power of the cohomological shift. A short exact sequence in $\A$ gives a distinguished triangle. More generally, a Yoneda extension of $X$ by $Y$ of length $q$ gives a morphism from $X$ to $Y[q]$. Verdier's Yoneda description  and the fully faithful embedding $D^b(\A)\to D(\A)$ give the natural isomorphism
$$
 \Ext^q_{\A}(X,Y)\ \simeq\ \Hom_{D^b(\A)}(X,Y[q])\hspace{2mm}(q\geq0),
$$
where $\Ext^0_\A=\Hom_\A$ by \cite{Verdier}. This comparison holds without assuming enough projectives or enough injectives. Moreover, the stalk complexes generate $D^b(\A)$ under shifts and cones. We ask which parts of this description persist when the source is an $n$-abelian category.

Fix a positive integer $n$. In an $n$-abelian category in the sense of Jasso \cite{Jasso}, the role of a short exact sequence is played by an $n$-exact sequence
$X_1\to X_2\to\cdots\to X_{n+2}$.
The two Hom exactness conditions recalled in Section~\ref{sec:definition} say that its first $n$ arrows form an $n$-kernel of the last arrow and its last $n$ arrows an $n$-cokernel of the first. In an $(n+2)$-angulated category in the sense of Geiss, Keller and Oppermann \cite{GKO}, the analogue of a triangle has the form
$$
 X_1\longrightarrow X_2\longrightarrow\cdots\longrightarrow X_{n+2}
       \longrightarrow\Sigma X_1 .
$$
Here $\Sigma$ is the suspension functor of the $(n+2)$-angulated category. In the standard construction inside a triangulated category it is the restriction of $[n]$.

An example comes from higher Auslander theory. An $n$-cluster tilting subcategory $\M$ in the sense of Jasso \cite[Definition~3.14]{Jasso} generates and cogenerates its abelian ambient category and admits left and right approximations. An object $X$ belongs to $\M$ precisely when $\Ext^i(M,X)=0$ for every $M\in\M$ and $1\le i<n$. The same criterion holds with the two variables reversed. Write $\add M$ for the subcategory consisting of the direct summands of finite direct sums of copies of $M$, and use $\add$ in the same sense for a family of objects.

Let $\Lambda$ be an algebra of finite dimension over a field $k$. In this example $\operatorname{mod}\Lambda$ denotes the category of left modules over $\Lambda$ of finite dimension over $k$. Following Iyama and Oppermann \cite{IOAPR}, we call $\Lambda$ $n$-representation-finite if its global dimension is at most $n$ and $\add M$ is an $n$-cluster tilting subcategory for some $M\in\operatorname{mod}\Lambda$. J{\o}rgensen \cite{JorgensenTorsion} interprets
$
 \mathcal C(\Lambda)=\add\{M[qn]\mid q\in\Z\}
       \ \subseteq\ D^b(\operatorname{mod}\Lambda)
$
as the $n$-derived category of $\add M$. Jasso and K\"ulshammer \cite{JKNakayama} give the same interpretation in their treatment of higher Nakayama algebras. The cluster tilting theorem of Iyama \cite[Theorem~1.21]{Iyama} and the construction of Geiss, Keller and Oppermann \cite[Theorem~1]{GKO} give its $(n+2)$-angulated structure.

For a suitable $n$-abelian category $\M$, J{\o}rgensen \cite[Question~7.4, Theorem~7.6 and Remark~7.7]{Jorgensen} asks for a category of this kind that realizes Yoneda extensions and both of their long exact sequences. The question allows an ambient category larger than the one generated by $\M$. Jasso and K\"ulshammer \cite{JK} gave a $2$-abelian subcategory $\M$ of a module category for which no $2$-cluster tilting subcategory of the ambient bounded derived category both contains $\M$ and is closed under $[2]$ and $[-2]$. We ask when such a target can be generated by $\M$ and, if it can, whether $\M$ determines its distinguished $(n+2)$-angles.

We consider a fully faithful additive functor $j\colon \M\to\Fc$, where $\Fc$ is $(n+2)$-angulated with suspension functor $\Sigma$. We require the image of every $n$-exact sequence to extend to an $(n+2)$-angle. For $X,Y\in\M$ we require $\Fc(jX,\Sigma^qjY)=0$ for $q<0$, where $\Fc(-,-)$ denotes the morphism group. For $q>0$, each morphism $a\colon jX\to\Sigma^qjY$ must be \emph{right effaceable}, that is, $a\,j(p)=0$ for some epimorphism $p\colon X'\to X$ in $\M$. Finally, $j\M$ must generate $\Fc$ under isomorphisms, finite direct sums, existing direct summands, suspensions in either direction, and passage from $n+1$ terms of an $(n+2)$-angle to its remaining term. This last operation is the completeness condition of Bergh and Thaule \cite[Definition~4.1(3)]{BT}. Definition~\ref{primary} calls such a pair $(\Fc,j)$ a bounded $n$-derived category of $\M$.

To state the existence criterion, let $\A_\M$ denote the canonical abelian envelope of $\M$. Ebrahimi and Nasr-Isfahani \cite[Theorem~A]{HA} and, independently, Kvamme \cite[Corollary~1.3(ii)]{KvammeAb} realize $\M$ as an $n$-cluster tilting subcategory of an abelian category. We use the quotient description of $\A_\M$ recalled below. We identify $\M$ with its image. Homological dimension at most $n$ means that $\Ext^t_{\A_\M}(A,B)=0$ for all $A,B\in\A_\M$ and $t>n$.

\begin{mainthm}[see Theorems~\ref{classical}, \ref{exists}, \ref{bottomsplit} and~\ref{interior}]\label{intro:existence}
For $n=1$, the usual $D^b(\M)$ is a bounded $1$-derived category of every abelian category $\M$. For $n\ge2$, a bounded $n$-derived category of $\M$ exists if and only if $\A_\M$ has homological dimension at most $n$. When $n\ge2$ and this dimension bound holds, the canonical category is
$$
 D^b_n(\M)=\add\{M[qn]\mid M\in\M,\ q\in\Z\}\subseteq D^b(\A_\M).
$$
It is the unique $n$-cluster tilting subcategory of $D^b(\A_\M)$ containing $\M$ and closed under $[n]$ and $[-n]$. For $n\ge2$, every object of any bounded $n$-derived category of $\M$ is a finite direct sum of suspensions of objects of $j\M$.
\end{mainthm}

Iyama \cite{Iyama} proved the cluster tilting assertion when the envelope is the module category of an algebra of finite dimension over a field and of global dimension at most $n$. His result applies to any absolute $n$-cluster tilting subcategory, meaning one that is cluster tilting in the whole module category. Theorem~\ref{intro:existence} allows an arbitrary abelian envelope. To prove necessity, we construct cohomology in $\A_\M$ for objects of an arbitrary bounded $n$-derived category. We show that the lowest nonzero cohomology object belongs to $\M$ and that its identity lifts to a section and a retraction. Successive splittings give the decomposition. Applying it to an $(n+2)$-angle that starts with a morphism $jM\to\Sigma^2jN$ forces that morphism to vanish. The extension comparison then gives the dimension bound. In the $n$-representation-finite case the construction gives precisely the category $\mathcal C(\Lambda)$ of J{\o}rgensen \cite{JorgensenTorsion}, with its prescribed stalks and suspension. In a different direction, starting from a hereditary abelian category, J{\o}rgensen and Sen \cite{JS} have also constructed higher abelian categories inside its bounded derived category.

The decomposition in Theorem~\ref{intro:existence} describes the objects of a bounded $n$-derived category. To recover its distinguished $(n+2)$-angles we use finitely presented functors. For an additive category $\mathcal S$, let $\fp\mathcal S$ denote the category of contravariant additive functors to abelian groups that admit a presentation by two representable functors. The subcategory $\eff\M$ consists of functors with a presentation induced by an epimorphism in $\M$. In this notation $\A_\M$ is the abelian quotient $(\fp\M)/(\eff\M)$. For $\mathcal S=D^b_n(\M)$, Geiss, Keller and Oppermann \cite[Proposition~2.5]{GKO} show that $\fp\mathcal S$ is Frobenius, meaning that it has enough projectives and injectives and that these objects coincide. Write $\underline{\fp}\,\mathcal S$ for its stable category, obtained by factoring out morphisms through projectives. An equivalence over $\M$ is compatible, up to natural isomorphism, with the two given embeddings of $\M$.

\begin{mainthm}[see Theorems~\ref{stabledefects} and~\ref{absoluteunique}]\label{intro:unique}
Let $n\ge2$ and suppose that $\M$ admits a bounded $n$-derived category. For $\mathcal S=D^b_n(\M)$ there is a triangle equivalence
$$
 D^b(\eff\M)\ \simeq\ \underline{\fp}\,\mathcal S .
$$
Every bounded $n$-derived category of $\M$ is $(n+2)$-angulated equivalent to $\mathcal S$ over $\M$. In particular, every such category is algebraic.
\end{mainthm}

Following Jasso \cite[Definition~5.12]{Jasso}, we call an $(n+2)$-angulated category algebraic if it is $(n+2)$-angulated equivalent to the stable category of a Frobenius $n$-exact category. In the $n$-representation-finite case, Iyama and Oppermann \cite{IOstable} proved the displayed equivalence and described the functor inducing it. For an arbitrary $\M$ admitting a bounded target, we construct the equivalence by sending each effaceable functor to a functor supported on the stalks in suspension degree zero. Two candidate $(n+2)$-angulated structures give the same connecting morphisms on $n$-exact sequences. Under the correspondence of Geiss, Keller and Oppermann \cite[Proposition~3.4]{GKO}, their Heller isomorphisms therefore agree on the effaceable functors. The factorization criterion of D\'{i}az Cabrera and Muro \cite{DMdefect} extended this agreement to bounded complexes by induction on their number of terms.

In dimension one, Theorem~\ref{classical} gives a separate criterion for uniqueness. A bounded target $(\Fc,j)$ is triangle equivalent to $D^b(\M)$ over $\M$ if and only if $j$ extends to a triangle functor $K^b(\M)\to\Fc$, where $K^b(\M)$ is the homotopy category of bounded complexes.

The proof of the existence criterion uses a comparison with Yoneda extensions before one assumes bounded generation. A morphism $a\colon jX\to\Sigma^qjY$ is \emph{left effaceable} if $(\Sigma^q j(u))a=0$ for some monomorphism $u\colon Y\to Y'$ in $\M$. The side on which a morphism is effaced may depend on the morphism.

\begin{mainthm}[see Theorem~\ref{bootstrap}]\label{intro:extensions}
Let $m\ge1$ and  $j\colon\M\to\Fc$ be a fully faithful additive functor from an $n$-abelian category to an $(n+2)$-angulated category with suspension functor $\Sigma$. Suppose that the image of every $n$-exact sequence extends to an $(n+2)$-angle. If each $jX\to\Sigma^qjY$ is effaceable on at least one side for $1\le q\le m$, there are natural isomorphisms
$$
 \Ext^{qn}_{\A_\M}(X,Y)\ \simeq\ \Fc(jX,\Sigma^qjY)
 \hspace{2mm}(0\le q\le m).
$$
Moreover, $\Ext^t_{\A_\M}(\M,\M)=0$ for $0<t<(m+1)n$ with $n\nmid t$.
\end{mainthm}

For the heart of a bounded $t$-structure, Chen, Han and Zhou \cite{CHZ} show that an isomorphism in one degree gives an injection in the next, and describe its image by factorizations through shifts of heart objects. In higher dimension, Ebrahimi and Nasr-Isfahani \cite{EN} relate vanishing between multiples of $n$ to splicing $n$-exact sequences along a common end object. Theorem~\ref{bootstrap} identifies the image in a prescribed $(n+2)$-angulated target. Under the hypotheses of Theorem~\ref{intro:extensions}, the comparison in degree $m+1$ is injective. Its image is both the subgroup of right effaceable morphisms and the subgroup of left effaceable morphisms.

For the first suspension, Klapproth \cite[Theorem~I]{Klapproth} treats an $n$-extension closed subcategory $\mathcal B$ of a Krull--Schmidt $(n+2)$-angulated category $\Fc$ with $\Fc(\Sigma\mathcal B,\mathcal B)=0$. Here $n$-extension closed means that every morphism $C\to\Sigma A$ with $A,C\in\mathcal B$ occurs as the last morphism of an $(n+2)$-angle with all its intermediate terms in $\mathcal B$. Using the $n$-exangulated structure of Herschend, Liu and Nakaoka \cite{HLN}, Klapproth \cite{KlapprothExtension} obtains the induced $n$-exact structure and extension groups $\Fc(C,\Sigma A)$ without the Krull--Schmidt hypothesis. Our comparison starts with the given $n$-exact sequences in $\M$. Effacement through degree $m$ determines how far their connecting morphisms and their composites account for morphisms in the target.

An $n$-cluster tilting subcategory is $n\Z$-cluster tilting if extensions between its objects vanish in all positive degrees outside $n\Z$, the set of multiples of $n$. The intrinsic condition on the $n$-abelian category is called $n\Z$-abelian by Ebrahimi and Nasr-Isfahani \cite{EN}. For such a category, In Corollary~\ref{intrinsiccriteria}, we reduce the existence criterion to the vanishing of the group of Yoneda classes obtained by splicing two $n$-exact sequences. In the following family the splice of two $n$-exact sequences can be nonzero.

\begin{mainthm}[see Theorems~\ref{line} and~\ref{larger}]\label{intro:obstruction}
Let $n,r\ge2$, let $k$ be a field and let $\Lambda=kQ/J^2$, where $Q$ is the quiver $0\to1\to\cdots\to rn$ and $J$ is the ideal of its path algebra generated by the arrows. In the category of finite dimensional right $\Lambda$-modules, let $\M$ be the additive closure of the simple modules at the vertices $0,n,\cdots,rn$ together with all modules that are both projective and injective. Then $\M$ is $n\Z$-cluster tilting and has no bounded $n$-derived category. It nevertheless embeds fully faithfully in a standard $(n+2)$-angulated category of higher type $A$ in which all its $n$-exact sequences and Yoneda extensions are realized.
\end{mainthm}

For $n=r=2$, this gives a realization of the category of Jasso and K\"ulshammer \cite{JK} in an ambient $(n+2)$-angulated category. For the entire family, the embedding identifies the two long exact sequences of Yoneda groups with those obtained by applying Hom to the corresponding $(n+2)$-angle. Thus it satisfies all four requirements in J{\o}rgensen \cite[Question~7.4]{Jorgensen}, and the objects in its image still fail to generate the target.

The paper is organized as follows. In Section~\ref{sec:definition}, we introduce the definition, prove the Yoneda comparison and treat the classical and semisimple cases. In Section~\ref{sec:envelope}, we construct the canonical category in the derived category of its abelian envelope. In Section~\ref{sec:projective}, we prove the converse by decomposing objects of an arbitrary bounded $n$-derived category and apply the decomposition to torsion classes. In Section~\ref{sec:line}, we prove Theorem~\ref{intro:obstruction}. In Section~\ref{sec:external}, we give a criterion for realization by a triangle functor. In Section~\ref{sec:anytarget}, we prove Theorem~\ref{intro:unique} and describe the functors between bounded $n$-derived categories.

\section{\texorpdfstring{Bounded $n$-derived categories and Yoneda extensions}{Bounded n-derived categories and Yoneda extensions}}\label{sec:definition}

Fix a positive integer $n$. We use a larger universe, when needed, for functor categories, Yoneda extensions and localizations. This convention permits an abelian category of arbitrary size in the original universe.

We recall the definitions of Jasso \cite[Definitions 2.2, 2.4 and 3.1]{Jasso}. Consider a complex in an additive category $\M$
$$
 X_1\xrightarrow{\alpha_1}X_2\longrightarrow\cdots
 \longrightarrow X_{n+1}\xrightarrow{\alpha_{n+1}}X_{n+2}.
$$
The first $n$ arrows form an \emph{$n$-kernel} of $\alpha_{n+1}$ if the first sequence below is exact for every $T\in\M$. The last $n$ arrows form an \emph{$n$-cokernel} of $\alpha_1$ if the second is exact.
$$
\begin{aligned}
 0&\longrightarrow\M(T,X_1)\longrightarrow\M(T,X_2)
         \longrightarrow\cdots\longrightarrow\M(T,X_{n+2}),\\
 0&\longrightarrow\M(X_{n+2},T)\longrightarrow\M(X_{n+1},T)
         \longrightarrow\cdots\longrightarrow\M(X_1,T).
\end{aligned}
$$
Exactness is required at the terms with an arrow on either side. The complex is \emph{$n$-exact} when both conditions hold. In particular $\alpha_1$ is monic and $\alpha_{n+1}$ is epic. An \emph{$n$-abelian category} is an idempotent complete additive category in which every morphism has an $n$-kernel and an $n$-cokernel, every monomorphism followed by one of its $n$-cokernels is $n$-exact, and dually every epimorphism preceded by one of its $n$-kernels is $n$-exact. Idempotent completeness means that each endomorphism $e$ with $e^2=e$ has a factorization $e=ir$ with $ri=1$. At $n=1$ these definitions give the usual abelian categories and short exact sequences.

Write $(\Fc,\Sigma,\ang)$ for an $(n+2)$-angulated category in the sense of Geiss, Keller and Oppermann \cite[Definition~2.1 and Proposition~2.5]{GKO}. The autoequivalence $\Sigma$ is its suspension and $\ang$ is its class of distinguished $(n+2)$-angles. We write an $(n+2)$-angle in the form
$$
 X_1\xrightarrow{\alpha_1}X_2\longrightarrow\cdots\longrightarrow
 X_{n+2}\xrightarrow{\delta}\Sigma X_1.
$$
Its left rotation ends with $(-1)^{n+2}\Sigma\alpha_1$. Extending the sequence by rotation in both directions gives an exact sequence upon applying either representable functor. In a triangulated category we write $[r]$ for the $r$th power of its ordinary suspension. For the standard $(n+2)$-angulated structure on an $n$-cluster tilting subcategory stable under $[n]$ and $[-n]$, one has $\Sigma=[n]$. We call an $(n+2)$-angulated category \emph{algebraic} if it is equivalent, as an $(n+2)$-angulated category, to the stable category of a Frobenius $n$-exact category, as in Jasso \cite[Theorem~5.11 and Definition~5.12]{Jasso} and Kvamme \cite[Proposition~7.7]{Kvamme}. Here the Frobenius condition refers to the admissible $n$-exact sequences. There are enough projectives and enough injectives relative to these sequences, and the two classes coincide. In the stable category one factors out the morphisms through these objects.

For a full subcategory $\mathcal C\subseteq\Fc$, let $\langle\mathcal C\rangle_n$ be its closure under isomorphisms, finite direct sums, existing direct summands, $\Sigma^{\pm1}$ and the following operation. If $n+1$ of the terms $X_1,\cdots,X_{n+2}$ of a distinguished $(n+2)$-angle have already been obtained, adjoin the remaining term. Each object of the closure is obtained in finitely many steps. For $n>1$, prescribing only the first morphism specifies two terms, whereas this operation requires $n+1$ known terms. The last operation is the completeness condition of Bergh and Thaule \cite[Definition 4.1(3)]{BT}.

\begin{definition}\label{primary}
A \emph{bounded $n$-derived category} of an $n$-abelian category $\M$ is an $(n+2)$-angulated category $\Fc$ with a fully faithful additive functor $j\colon \M\to\Fc$ satisfying the following conditions.
\begin{enumerate}
\item Each $n$-exact sequence $X_1\to\cdots\to X_{n+2}$ admits a morphism $\delta\colon jX_{n+2}\to\Sigma jX_1$ making
$$
 jX_1\longrightarrow jX_2\longrightarrow\cdots\longrightarrow jX_{n+2}
      \xrightarrow{\delta}\Sigma jX_1
$$
a distinguished $(n+2)$-angle. Moreover $\Fc(jX,\Sigma^qjY)=0$ for $X,Y\in\M$ and $q<0$.
\item For $q>0$, each $a\colon jX\to\Sigma^qjY$ admits an epimorphism $p\colon X'\to X$ in $\M$ such that $a\,j(p)=0$.
\item $\Fc=\langle j\M\rangle_n$.
\end{enumerate}
We call $jX$ a \emph{stalk} and sometimes refer to the pair $(\Fc,j)$ as a bounded target for $\M$. An equivalence \emph{over $\M$} between two such pairs is an $(n+2)$-angulated equivalence $F$ together with a natural isomorphism $Fj\simeq j'$.
\end{definition}

At $n=1$ the closure in (3) is $\thick_{\Fc}(j\M)$, the smallest full triangulated subcategory containing $j\M$ and closed under existing direct summands. The stalk embedding in $D^b(\M)$ satisfies the definition for every abelian $\M$, as proved in Theorem~\ref{classical}. We write $D^b_n(\M)$ for the canonical category of Section~\ref{sec:envelope} whenever it exists.

\begin{lemma}\label{boundary}
Suppose that $j\colon \M\to\Fc$ is fully faithful and additive and that the image of every $n$-exact sequence $X_\bullet$ extends to an $(n+2)$-angle. Its connecting morphism $\delta_X\colon jX_{n+2}\to\Sigma jX_1$ is unique. For every chain map $\varphi_\bullet\colon X_\bullet\to Y_\bullet$ of $n$-exact sequences, the following square commutes.
$$
\begin{tikzcd}[column sep=large]
jX_{n+2}\arrow[r,"\delta_X"]\arrow[d,"j(\varphi_{n+2})"'] & \Sigma jX_1\arrow[d,"\Sigma j(\varphi_1)"]\\
jY_{n+2}\arrow[r,"\delta_Y"'] & \Sigma jY_1 .
\end{tikzcd}
$$
\end{lemma}
\begin{proof}
Choose a connecting morphism for each sequence. By the morphism axiom for $(n+2)$-angles, the commutative square on the first two terms of $j\varphi_\bullet$ extends to a morphism of the chosen $(n+2)$-angles. By full faithfulness its underlying chain map comes from a chain map $\psi_\bullet\colon X_\bullet\to Y_\bullet$. Since $\varphi_1=\psi_1$, these maps are homotopic by the comparison lemma of Jasso \cite[Lemma 2.1]{Jasso}. Indeed, each differential after the first is a weak cokernel of its predecessor, and the last differential is epic, so the lemma applies after extending the complexes by zero. At the last term the homotopy says that $\psi_{n+2}-\varphi_{n+2}$ factors through $Y_{n+1}\to Y_{n+2}$. Thus $\delta_Y j(\psi_{n+2}-\varphi_{n+2})=0$. The last square for $\psi_\bullet$ gives the asserted formula. Applying it to the identity of $X_\bullet$ with two choices of connecting morphism gives uniqueness.
\end{proof}

\begin{proposition}\label{completion}
If $(\Fc,j)$ is a bounded $n$-derived category of $\M$, so is $(\Fc^\natural,\iota j)$, where $\iota\colon \Fc\to\Fc^\natural$ denotes the idempotent completion.
\end{proposition}
\begin{proof}
Lin \cite[Theorem~3.3]{Lin} and, for $n=1$, Balmer and Schlichting \cite[Theorem~1.5]{BS} provide the distinguished $(n+2)$-angles on $\Fc^\natural$ and show that $\iota$ preserves them. Full faithfulness of $\iota$ preserves the groups and the vanishing conditions in Definition~\ref{primary}. Each step that constructs an object of $\Fc$ from $j\M$ remains valid after applying $\iota$, since $\iota$ preserves suspensions, summands and distinguished $(n+2)$-angles. The closure of $\iota j\M$ therefore contains $\iota\Fc$. It contains all of $\Fc^\natural$ because every object of the completion is a direct summand of an object of $\iota\Fc$.
\end{proof}

To compare morphisms in $\Fc$ with Yoneda extensions, we realize $\M$ inside its abelian envelope
$$
 \A_\M=(\fp\M)/(\eff\M).
$$
Here $\fp\M$ consists of finitely presented additive functors $\M^{\mathrm{op}}\to\mathbf{Ab}$. The objects of $\eff\M$ admit a presentation $\M(-,U)\to\M(-,V)\to E\to0$ induced by an epimorphism $U\to V$. The higher Auslander formula of Ebrahimi and Nasr-Isfahani \cite[Theorem~A]{HA} identifies $\M$, via Yoneda followed by the quotient, with an $n$-cluster tilting subcategory of $\A_\M$. For $n=1$ we may take $\A_\M=\M$.

Recall from Jasso \cite[Definition 3.14 and Theorem 3.16]{Jasso} that an $n$-cluster tilting subcategory $\M$ of an abelian category $\A$ is generating, cogenerating and functorially finite and satisfies
$$
\begin{aligned}
 \M&=\{A\in\A\mid\Ext^i_\A(A,\M)=0\ \text{for }1\le i<n\}\\
   &=\{A\in\A\mid\Ext^i_\A(\M,A)=0\ \text{for }1\le i<n\}.
\end{aligned}
$$
Generating and cogenerating mean that each object receives an epimorphism from $\M$ and admits a monomorphism to $\M$. Functorial finiteness means that one can choose right and left $\M$-approximations. For an object $A$, all maps $M\to A$ with $M\in\M$ factor through its right approximation, and dually for its left approximation. The $n$-exact sequences in $\M$ are precisely the sequences that are exact in $\A$ after adjoining zero at both ends. An epimorphism in $\M$ remains epic in $\A$, since any nonzero cokernel embeds in an object of $\M$. The dual assertion holds for monomorphisms. The comparison below applies to every such embedding $\M\subseteq\A$, in particular to $\A=\A_\M$.

For $X,Y\in\M$ write $\nExt^{q}_{\M}(X,Y)$ for the group of Yoneda classes of splices of $q$ $n$-exact sequences, with ends $Y$ and $X$ and Baer addition. We use the notation of Ebrahimi and Nasr-Isfahani \cite[Section~5]{EN}. The superscript $q$ counts the $n$-exact factors, so the ordinary extension degree in the abelian envelope is $qn$. Put $\nExt^{0}_{\M}(X,Y)=\M(X,Y)$. An $n$-abelian category is \emph{$n\Z$-abelian} if these groups give a long exact sequence in each variable on each $n$-exact sequence, with the connecting maps given by splicing. For an $n$-cluster tilting subcategory this is equivalent to $\Ext^t_\A(\M,\M)=0$ whenever $t>0$ and $n\nmid t$. In that case the ambient Yoneda map identifies $\nExt^{q}_{\M}$ with $\Ext^{qn}_\A$ for every $q\ge0$, by Ebrahimi and Nasr-Isfahani \cite[Theorems 4.3 and 5.1]{EN}.

Let $j\colon \M\to\Fc$ satisfy the hypotheses of Lemma~\ref{boundary} and put $H^q(X,Y)=\Fc(jX,\Sigma^q jY)$. We call $a\in H^q(X,Y)$ \emph{right effaceable} if $a\,j(p)=0$ for some epimorphism $p\colon X'\to X$ in $\M$, and \emph{left effaceable} if $(\Sigma^q j(u))a=0$ for some monomorphism $u\colon Y\to Y'$ in $\M$.

\begin{theorem}\label{bootstrap}
Let $m\ge1$. Suppose each element of $H^q(X,Y)$ is effaceable on at least one side for every $X,Y\in\M$ and $1\le q\le m$. Then there are natural isomorphisms
$$
 \Ext^{qn}_\A(X,Y)\xrightarrow{\sim}H^q(X,Y)\hspace{2mm}(0\le q\le m),
$$
and $\Ext^t_\A(\M,\M)=0$ for $0<t<(m+1)n$ with $n\nmid t$. The isomorphisms send an $n$-exact sequence to its connecting morphism and a splice to the corresponding shifted composite.

More precisely, effacement through degree $q-1$ gives a natural injection $\Ext^{qn}_\A(X,Y)\hookrightarrow H^q(X,Y)$ whose image is both the right effaceable subgroup and the left effaceable subgroup. At $q=1$ this injection exists for every $j$ as above.

If effacement holds in all positive degrees, $\M$ is $n\Z$-abelian and the isomorphisms induce
$$
 \theta^q_{X,Y}\colon \nExt^{q}_\M(X,Y)
       \xrightarrow{\sim} H^q(X,Y)\hspace{2mm}(q\ge0).
$$
They preserve Yoneda products and both connecting maps. Conversely, if all morphisms between stalks into positive suspensions are shifted composites of connecting morphisms, all of them are effaceable on both sides.
\end{theorem}
\begin{proof}
Full faithfulness gives the comparison in degree zero. The $n$-cluster tilting condition gives $\Ext^i_\A(\M,\M)=0$ for $0<i<n$. Suppose that comparison is known through $q-1$ and that $\Ext^t_\A(\M,\M)=0$ for $0<t<qn$ with $n\nmid t$. Put $B^s(X,Y)=\Ext^{sn}_\A(X,Y)$.

Complete an epimorphism $p\colon E_n\to X$ in $\M$ to an $n$-exact sequence $\xi\colon K\to E_1\to\cdots\to E_n\xrightarrow{p}X$. For $Y\in\M$ the induction hypothesis gives the two vertical isomorphisms in the following diagram with exact rows.
$$
\begin{tikzcd}[column sep=small,row sep=small]
 B^{q-1}(E_1,Y)\arrow[r]\arrow[d,"\sim"'] &
 B^{q-1}(K,Y)\arrow[r,"\partial_B"]\arrow[d,"\sim"'] &
 B^q(X,Y)\arrow[r,"p^*"] & B^q(E_n,Y)\\
 H^{q-1}(E_1,Y)\arrow[r] & H^{q-1}(K,Y)\arrow[r,"\partial"] &
 H^q(X,Y)\arrow[r,"p^*"] & H^q(E_n,Y).
\end{tikzcd}
$$
Here $\partial_B(b)=b\xi$ is the Yoneda product. To obtain the first row, cut $\xi$ at its images in $\A$ and compose the ordinary connecting maps. For $n>1$, vanishing in the degrees $(q-1)n+i$, $0<i<n$, makes the first of these maps surjective, the intermediate ones invertible and the last injective. For $n=1$ there is just one connecting map. The second row comes from the $(n+2)$-angle of $\xi$, with $\partial(b)=(\Sigma b)\delta_\xi$.

The two vertical isomorphisms form a commutative square by naturality in degree $q-1$. Exactness identifies the kernel of $p^*$ in each row with the cokernel of its first arrow. Thus there is an isomorphism between the kernels which takes $b\xi$ to $(\Sigma\theta^{q-1}(b))\delta_\xi$, where $\theta^{q-1}$ denotes the comparison already constructed. This identification is natural for a commutative square of epimorphisms. Indeed the square extends to a chain map of the chosen $n$-kernels by their defining exactness, and Lemma~\ref{boundary} identifies the boundary composites for this chain map. In particular, taking the identity square shows independence of the chosen $n$-kernel.

For two epimorphisms $p_i\colon E_i\to X$ in $\M$, form the pullback $P$ in $\A$ and choose an epimorphism $M\to P$ with $M\in\M$.
$$
\begin{tikzcd}[column sep=large,row sep=normal]
M\arrow[r,two heads] & P\arrow[r,two heads]\arrow[d,two heads] & E_1\arrow[d,two heads,"p_1"]\\
 & E_2\arrow[r,two heads,"p_2"'] & X
\end{tikzcd}
$$
Both projections from $P$ are epic, so the two paths give a common epimorphism $M\to X$ refining $p_1$ and $p_2$. The same construction refines the pullback of $p$ along any $X'\to X$ in $\M$. Every ambient Yoneda class is killed by the last epimorphism of a representing extension, which can itself be refined by an epimorphism from $\M$. For a given class, choose an epimorphism that kills it and use the isomorphism on its kernel. Passing to a common refinement gives the same value for any two choices. Two classes can also be added in the kernel of a common epimorphism, so the resulting map $B^q(X,Y)\to H^q(X,Y)$ is additive. It is injective since the map on each kernel is an isomorphism. The pullback construction gives naturality in $X$, and the two rows give naturality in $Y$. Taking the union of the kernels on the $H$ side shows that the image consists exactly of the right effaceable maps.

The same rows describe this injection on representatives. Each element of $B^q(X,Y)$ is a product $b\xi$, and induction expresses $b$ as a splice when $q>1$. At $q=1$ use the $n$-pushout of $\xi$ along the morphism $b\colon K\to Y$ constructed by Jasso \cite[Theorem~3.8]{Jasso}. The resulting $n$-exact sequence starts in $Y$ and represents the class $b\xi$. The image of each splice is the shifted composite of its connecting morphisms. Its first monomorphism kills this composite by postcomposition after suspension. Thus every right effaceable element is left effaceable. The dual argument expresses every left effaceable element as such a composite and shows that its last epimorphism kills it by precomposition. The construction on either side sends a splice to the same shifted composite, since both use the connecting morphisms of its factors. Thus the two subgroups coincide. The hypothesis in degree $q$ now makes the injection surjective.

To prove the required vanishing up to degree $(q+1)n-1$, we apply the argument of Ebrahimi and Nasr-Isfahani \cite[proof of Theorem 1.1 and Remark 4.6]{EN}. If $t=qn+r$, $0<r<n$, were the first positive degree outside $n\Z$ with $\Ext^t_\A(\M,\M)\ne0$, their proof gives an $n$-exact sequence and an object $T\in\M$ for which $\Ext^{qn}_\A(T,-)$ fails to be exact at an interior term. On $\M$ this functor has just been identified with $\Fc(jT,\Sigma^q j-)$, which is exact there by the $(n+2)$-angle of the sequence. This rules out every such $t$. At $n=1$ there are no intervening degrees.

In the infinite range the resulting vanishing gives the $n\Z$ condition and the intrinsic Yoneda comparison recalled above. The formula on splices gives the product and connecting maps, using the chosen rotation signs. The end maps of the first and last factors of any splice give the two effacements in the converse.
\end{proof}

\begin{remark}
The range of comparison cannot in general be extended to $q=m+1$. Let $\M$ be the category of vector spaces of finite dimension over a field $k$. Embed it in degree zero of the category of such spaces graded by $\Z/(m+1)$, with cyclic suspension and split $(n+2)$-angles. Each map in the latter category is a sum of an isomorphism and a zero map, and the cone of a map of split exact periodic complexes is split exact. The $n$-exact sequences in $\M$ are split, so the embedding satisfies the hypotheses of Lemma~\ref{boundary}. Here $H^q(k,k)=0$ for $1\le q\le m$, while $H^{m+1}(k,k)=k$ and $\nExt^{m+1}_\M(k,k)=0$.
\end{remark}

\begin{corollary}\label{pi}
Suppose every object of $\M$ receives an epimorphism from a projective object. Right effacement in degrees $1,\cdots,m$ is equivalent to $H^q(P,Y)=0$ for every projective $P$, every $Y\in\M$ and $1\le q\le m$. If every object also embeds in an injective object, it suffices to require $H^q(P,I)=0$ for projective $P$ and injective $I$ in the same range.
\end{corollary}
\begin{proof}
An epimorphism onto $P$ splits, so an effaceable map with source $jP$ vanishes. Conversely, $H^q(P,Y)=0$ gives effacement after precomposition with any projective epimorphism onto the source. For the last assertion, complete $Y\hookrightarrow I$ to an $n$-exact sequence ending in $E_n\twoheadrightarrow Q$. The associated $(n+2)$-angle gives
$$
 H^{q-1}(P,E_n)\longrightarrow H^{q-1}(P,Q)\longrightarrow
 H^q(P,Y)\longrightarrow H^q(P,I).
$$
For $q=1$ the first map is surjective by projectivity. For $q>1$ the second group vanishes by induction. Thus $H^q(P,Y)=0$ throughout the specified range.
\end{proof}

\begin{proposition}\label{necessity}
Let $j$ satisfy the hypotheses of Lemma~\ref{boundary}. If every element of $H^q(X,Y)$ for $q>0$ is effaceable on at least one side, the two long sequences of higher Yoneda groups of each $n$-exact sequence are exact. In particular $\M$ is $n\Z$-abelian.
\end{proposition}
\begin{proof}
The comparison $\theta$ of Theorem~\ref{bootstrap} identifies these sequences with those obtained from the distinguished $(n+2)$-angle by applying each representable functor and its suspensions. At the initial Hom term, injectivity follows from the first monomorphism in the covariant sequence and the last epimorphism in the contravariant sequence.
\end{proof}

\begin{corollary}\label{topdegree}
Let $\M$ be an $n$-cluster tilting subcategory of an abelian category $\A$ of finite positive homological dimension $g$. If $j$ satisfies the hypotheses of Lemma~\ref{boundary} and each element of $H^q(X,Y)$ is effaceable on at least one side for $1\le q\le\lfloor g/n\rfloor$, then $n$ divides $g$.

For each $n\ge2$ there is an algebra of finite dimension over a field whose category of finitely generated modules has an $n$-cluster tilting subcategory admitting no such embedding with effacement in degree one. Its algebra can be chosen with global dimension $n+1$ if $n$ is odd or $n=2$, and $n+2$ if $n\ge4$ is even.
\end{corollary}
\begin{proof}
Choose $X,Y\in\A$ with $\Ext^g_\A(X,Y)\ne0$, a monomorphism $X\to M$ and an epimorphism $N\to Y$ with $M,N\in\M$. Vanishing in degree $g+1$ gives surjections
$$
 \Ext^g_\A(M,N)\longrightarrow\Ext^g_\A(M,Y)\longrightarrow\Ext^g_\A(X,Y).
$$
Hence $\Ext^g_\A(M,N)\ne0$. If $0<g<n$, this contradicts the $n$-cluster tilting condition. We may therefore assume $g\ge n$ and put $m=\lfloor g/n\rfloor$. Suppose that $n\nmid g$. Then $mn<g<(m+1)n$. By hypothesis effacement holds through degree $m$, so Theorem~\ref{bootstrap} gives $\Ext^g_\A(M,N)=0$, a contradiction. Thus $n$ divides $g$.

For the examples, Vaso \cite[Theorem 5.14(a),(b) and Remark 5.15]{Vaso} gives the stated global dimensions, including $(n,g)=(2,3)$. Each satisfies $n<g<2n$.
\end{proof}

\begin{corollary}\label{forced}
Let $\M$ be an $n$-cluster tilting subcategory of an abelian category of finite homological dimension $g=sn+r$, with $0<r<n$. Suppose $\M$ has enough projectives and injectives. Every $j$ satisfying the hypotheses of Lemma~\ref{boundary} has $H^q(P,I)\ne0$ for some projective $P$, injective $I$ and $1\le q\le s$.
\end{corollary}
\begin{proof}
The top degree is detected on $\M$, so rigidity gives $s\ge1$. If all the indicated groups vanished, Corollary~\ref{pi} would give right effacement through degree $s$, contradicting Corollary~\ref{topdegree}.
\end{proof}

\begin{corollary}\label{regular}
Let $\Lambda$ be an algebra of finite dimension over a field $k$. Let $\M$ be an $n$-cluster tilting subcategory of the category of finitely generated right $\Lambda$-modules, and take $j$ as in Lemma~\ref{boundary}. Set $D_k=\Hom_k(-,k)$. Right effacement through degree $m$ is equivalent to
$$
 H^q(\Lambda_\Lambda,D_k({}_\Lambda\Lambda))=0\hspace{2mm}(1\le q\le m).
$$
If $n<\operatorname{gl.dim}\Lambda<2n$, every such $j$ therefore satisfies
$$
 H^1(\Lambda_\Lambda,D_k({}_\Lambda\Lambda))\ne0,\hspace{2mm}
 \nExt^{1}_\M(\Lambda_\Lambda,D_k({}_\Lambda\Lambda))=0 .
$$
\end{corollary}
\begin{proof}
The ordinary projectives and injectives belong to $\M$ and provide the required epimorphisms and monomorphisms. Conversely, a projective of $\M$ splits off an ordinary projective mapping onto it, and dually for injectives. These two classes are $\add(\Lambda_\Lambda)$ and $\add(D_k({}_\Lambda\Lambda))$, so the assertion follows from Corollaries~\ref{pi} and~\ref{forced}. An $n$-extension ending in $\Lambda_\Lambda$ has split last epimorphism and hence represents zero.
\end{proof}

For $n=1$ the suspension is the ordinary translation, and the axioms distinguish the given abelian category as a heart. We first verify this for the classical bounded derived category.

Here $K^b(\A)$ denotes the category of bounded complexes with chain maps modulo chain homotopy. For a $t$-structure $(\Fc^{\le0},\Fc^{\ge0})$ the heart is $\Fc^{\le0}\cap\Fc^{\ge0}$, and boundedness means that each object lies between two finite cohomological degrees.
\begin{theorem}\label{classical}
For every abelian category $\A$, the stalk embedding $\A\to\Db(\A)$ satisfies Definition~\ref{primary} for $n=1$. Let $(\Fc,j)$ be a bounded $1$-derived category of $\A$.
\begin{enumerate}
\item The essential image $j\A$ is the heart of a bounded $t$-structure on $\Fc$. In particular, $\Fc$ is idempotent complete.
\item There is a triangle equivalence $\Db(\A)\simeq\Fc$ over $\A$ if and only if $j$ extends to a triangle functor $G\colon\Kb(\A)\to\Fc$. Every such $G$ induces an equivalence after localization.
\item Such an equivalence exists if $\Fc$ is algebraic, if $\Fc$ is the homotopy category of a stable $\infty$-category, or if $\A$ is hereditary.
\end{enumerate}
\end{theorem}

\begin{proof}
The standard $t$-structure gives full faithfulness on stalks and vanishing of negative Hom groups. Short exact sequences give distinguished triangles. By Verdier \cite[Ch.~III, Theorem~1.2.3(a) and Lemma~3.3.1(a)]{Verdier}, the functor $D^b(\A)\to D(\A)$ is fully faithful, and every map $X\to Y[q]$ in $D^b(\A)$ for $q>0$ is represented by a $q$-extension in $\A$. Pullback along the final epimorphism of this extension splits its last short exact sequence via the diagonal section and kills the class. The truncation triangles of a bounded complex give the required generation. The argument applies to arbitrary abelian categories, including those with neither enough projectives nor enough injectives, under the universe convention of Section~\ref{sec:definition}.

Put $\mathcal H=j\A$. By Theorem~\ref{bootstrap} in degree one, every map $jC\to jA[1]$ is the boundary of a short exact sequence in $\A$. Two triangles with this boundary are isomorphic by a morphism fixing the outer terms. Thus $\mathcal H$ is extension closed, with the original short exact sequences as its induced exact structure.

Let $\mathcal C$ be the full subcategory of finite iterated extensions of the shifts of $\mathcal H$. It is closed under both shifts and extensions. For a morphism $U\to V$ in $\mathcal C$, its cone is an extension of $U[1]$ by $V$, so it also belongs to $\mathcal C$. To apply the heart criterion of Bridgeland \cite[Lemma~3.2]{Bridgeland}, we order the factors in decreasing order of their shifts. Consider consecutive factors $A[a],B[b]$ with $A,B\in\mathcal H$ and $a<b$. If $b>a+1$, the extension splits by negative vanishing. If $b=a+1$, its middle term is $\operatorname{Cone}(f)[a]$ for a morphism $f\colon B\to A$. Factoring $f$ through its image and applying the octahedral axiom gives a triangle
$$
 (\Ker f)[a+1]\longrightarrow \operatorname{Cone}(f)[a]
 \longrightarrow (\operatorname{Coker} f)[a]\longrightarrow (\Ker f)[a+2].
$$
Associativity of extensions allows the replacement of this adjacent pair inside the original filtration. Its new factors have shifts $a+1$ and $a$, in decreasing order. In the split case we may simply interchange the two factors. Each replacement reduces the number of pairs that are out of order, and the filtration is finite. Equal shifts then combine because $\mathcal H$ is extension closed. The criterion now gives a bounded $t$-structure on $\mathcal C$ with heart $\mathcal H$. Le and Chen \cite[main theorem]{LC} show that a triangulated category with a bounded $t$-structure is idempotent complete. Hence every idempotent on an object of $\mathcal C$ splits in $\mathcal C$. Any summand that already exists in $\Fc$ is isomorphic to the corresponding summand in $\mathcal C$, by uniqueness of splittings. Definition~\ref{primary}(3) now gives $\mathcal C=\Fc$.

For (2), let $A\xrightarrow{f}B\xrightarrow{g}C$ be short exact. Compare a cone triangle for $jf$ with the triangle attached to the short exact sequence.
$$
\begin{tikzcd}[column sep=large,row sep=normal]
jA\arrow[r,"jf"]\arrow[d,equal] & jB\arrow[r]\arrow[d,equal] & \operatorname{Cone}(jf)\arrow[r]\arrow[d,dashed,"c"] & jA[1]\arrow[d,equal]\\
 jA\arrow[r,"jf"'] & jB\arrow[r,"jg"'] & jC\arrow[r] & jA[1]
\end{tikzcd}
$$
The morphism axiom gives $c$. It is invertible since the first two components are identities, and it is the unique map extending $jg$ since $\Hom(jA[1],jC)=0$. In $K^b(\A)$, the complex $A\to B\to C$ is, up to shift, the cone of the map $\operatorname{Cone}(f)\to C$ induced by $g$. The image of this map under $G$ extends $jg$ and is therefore the isomorphism just obtained. Thus $G$ annihilates the complexes coming from short exact sequences. Krause \cite[Lemma~3.1]{Krause} shows that they generate the bounded acyclic complexes. The universal property of localization consequently gives a realization functor $D^b(\A)\to\Fc$. The effacement criterion of Letz and Sauter \cite[Lemma~2.17 and Corollary~2.19]{LS} applies to $\mathcal H$. Right effacement gives full faithfulness, and $\mathcal H$ thickly generates $\Fc$ by (1). Conversely, precomposing an equivalence over $\A$ with localization gives $G$.

In (3), Letz and Sauter \cite[Theorem~1.1]{LS} supply the realization functor for an algebraic target. Lemma~\ref{stablelift} supplies $G$ in the stable $\infty$-categorical case. If $\A$ is hereditary, Theorem~\ref{bootstrap} gives $\Hom(\mathcal H,\mathcal H[q])=0$ for $q\ge2$. Thus $\mathcal H$ is an admissible hereditary abelian subcategory, and Hubery \cite[Theorem~3.2]{Hubery} extends its inclusion to a triangle equivalence $\Db(\A)\simeq\thick_{\Fc}(\mathcal H)=\Fc$.
\end{proof}

\begin{example}
Let $k$ be a field. For $R=k[\varepsilon]/(\varepsilon^2)$, the complex $R\xrightarrow{\varepsilon}R$ concentrated in two consecutive degrees in $\Db(\fp R)$ has two cohomology modules isomorphic to $k$. The boundary of its truncation triangle represents the Yoneda extension of degree two given by $0\to k\to R\xrightarrow{\varepsilon}R\to k\to0$. The minimal projective resolution of $k$ identifies this class with a generator of $\Ext^2_R(k,k)$. In particular the truncation triangle does not split.
\end{example}

For semisimple coefficients, the description of all bounded targets is the same in every dimension.

\begin{theorem}\label{semisimple}
Let $\M$ be a semisimple abelian category with its split $n$-exact sequences. For every $n\ge1$ its bounded $n$-derived category exists. Every bounded target is $(n+2)$-angulated equivalent over $\M$ to the category of objects of $\M$ graded by $\mathbb Z$ and supported in finitely many degrees, with grading shift and split $(n+2)$-angles.
\end{theorem}
\begin{proof}
In $\Db(\M)$ every object is a finite sum of shifted cohomology objects. The subcategory of sums of $M[qn]$, for $M\in\M$ and $q\in\mathbb Z$, is closed under $[\pm n]$. For $n\ge2$ it is $n$-cluster tilting, as both orthogonality tests detect exactly the degrees divisible by $n$, and projection onto these degrees gives both approximations. Geiss, Keller and Oppermann \cite[Theorem~1]{GKO} give its standard $(n+2)$-angulation. For $n=1$ use $\Db(\M)$. The split $n$-exact sequences give sums of rotations of trivial angles, the positive shifted Hom groups between stalks vanish, and the shifts of stalks generate the displayed subcategory.

Now let $(\Fc,j)$ be any bounded target and let $\mathcal B$ consist of finite sums of $\Sigma^q jM$. All positive Yoneda groups vanish. By Theorem~\ref{bootstrap} and negative vanishing, $\mathcal B$ is the stated semisimple category of graded objects, so it is closed under existing direct summands. Rotate an $(n+2)$-angle to put its unknown term $X$ last, with other terms $B_1,\cdots,B_{n+1}$ in $\mathcal B$ and maps $b_i\colon B_i\to B_{i+1}$. Write $h_Y=\Fc(-,Y)$. Exactness gives
$$
 0\longrightarrow\operatorname{Coker}h(b_n)\longrightarrow h_X
 \longrightarrow\Ker h(\Sigma b_1)\longrightarrow0 .
$$
A morphism in $\mathcal B$ is a direct sum of an isomorphism and a zero morphism. Its kernel and cokernel thus represent the corresponding functors on all of $\Fc$. In particular $\Ker h(\Sigma b_1)$ is representable, hence projective in the category of additive functors. The displayed sequence splits. Both end terms are represented by objects of $\mathcal B$. Their direct sum represents $h_X$, so $X\in\mathcal B$ by Yoneda. Definition~\ref{primary}(3) gives $\Fc=\mathcal B$. Finally, splitting the images in the exact periodic continuation of each angle expresses it as a sum of rotations of trivial angles. These sums are distinguished in every $(n+2)$-angulation, which identifies the angle structures.
\end{proof}

\section{Construction from the abelian envelope}\label{sec:envelope}

The construction begins in the homotopy category of complexes over $\M$. Write $K^b(\M)$ for the homotopy category of bounded complexes in $\M$. Recall that a thick subcategory of a triangulated category is a full triangulated subcategory closed under existing direct summands. Let $\mathcal N_n(\M)$ be the thick subcategory of $K^b(\M)$ generated by the complexes
$$
 M_1\longrightarrow\cdots\longrightarrow M_{n+2}
$$
associated to all $n$-exact sequences, including both end terms. Their placement in degree is immaterial since a thick subcategory is closed under shifts. Write
$$
 \E_n(\M)=K^b(\M)/\mathcal N_n(\M)
$$
for the Verdier quotient, and denote the composite of the stalk embedding with the quotient functor by $i\colon \M\to\E_n(\M)$. A triangle functor out of $K^b(\M)$ factors through this quotient precisely when it annihilates $\mathcal N_n(\M)$.

\begin{proposition}\label{envelope}
Write $\A_\M=(\fp\M)/(\eff\M)$ for the canonical abelian envelope. There is a triangle equivalence
$$ \E_n(\M)\simeq\Db(\A_\M) $$
identifying $i$ with the canonical $n$-cluster tilting embedding into the heart. The stalks of objects of $\M$ thickly generate $\E_n(\M)$.
\end{proposition}
\begin{proof}
For $n=1$ this is the derived Auslander formula of Krause \cite[Lemma~3.1 and Corollary~3.2]{Krause}. Assume $n\ge2$. Under the Yoneda embedding $M\mapsto\M(-,M)$, the objects of $\M$ are precisely the projectives of $\fp\M$ up to isomorphism. Indeed every projective is a summand of a representable and idempotents split in $\M$. An $n$-kernel of the presenting morphism $M_1\to M_0$ gives a representable resolution of its cokernel in $\fp\M$ of length at most $n+1$. Hence $K^b(\M)\simeq D^b(\fp\M)$. When the presenting map is epic, its $n$-kernel completes it to an $n$-exact sequence, and the complex of representables has cohomology only at its last term, where the cohomology is precisely this cokernel. Such cokernels exhaust $\eff\M$. It follows that $\mathcal N_n(\M)$ corresponds to the thick subcategory generated by $\eff\M$.

By the higher Auslander formula of Ebrahimi and Nasr-Isfahani \cite[Theorem~A]{HA}, $\eff\M$ is a Serre subcategory of $\fp\M$ and the quotient is the indicated abelian envelope. A Serre subcategory is closed under subobjects, quotients and extensions. Consequently the thick subcategory generated by $\eff\M$ consists exactly of the bounded complexes whose cohomology objects lie in $\eff\M$, as is seen by taking the successive cohomological truncations. The bounded localization theorem of Miyachi \cite[Theorem~3.2]{Miyachi} identifies the quotient by this subcategory with $D^b(\A_\M)$. The identification takes a representable to its image in the abelian quotient. The assertion about generation follows from the finite filtration of a bounded complex by its terms.
\end{proof}

Suppose that $\M$ is given as an $n$-cluster tilting subcategory of an abelian category $\A$, with its induced $n$-exact structure. Kvamme \cite[Proposition~4.8]{KvammeAb} identifies $\A$ with $\A_\M$ over $\M$. This also follows from the uniqueness of the ambient weakly idempotent complete exact category proved by Kvamme \cite[Corollary~6.9]{Kvamme}. We may thus compute the following morphism groups in $D^b(\A)$.

\begin{definition}\label{definition}
Let $\R_n(\M)$ be the full subcategory of $\E_n(\M)$ consisting of those $X$ for which
$$
 \Hom_{\E_n(\M)}(iM,X[t])=0\hspace{2mm}(M\in\M,\ t\notin n\Z).
$$
Suppose $i\M\subseteq\R_n(\M)$ and $\R_n(\M)$ is $n$-cluster tilting in $\E_n(\M)$. Write $\Un(\M)=\R_n(\M)$ with the standard $(n+2)$-angulation constructed by Geiss, Keller and Oppermann \cite[Theorem~1]{GKO}. Its suspension $\Sigma$ is the restriction of the shift $[n]$ of $\E_n(\M)$. Its $(n+2)$-angles are the sequences obtained from diagrams of $n$ triangles in $\E_n(\M)$. For $n=1$ these are the distinguished triangles of the envelope.
\end{definition}

The subcategory $\R_n(\M)$ is stable under $[n]$ and $[-n]$. It contains the stalks of $\M$ precisely when $\Ext^t_{\A_\M}(\M,\M)=0$ for all positive $t\notin n\Z$. Whenever $\Un(\M)$ exists and $\langle i\M\rangle_n=\Un(\M)$ for its standard angles, we put $D^b_n(\M)=\Un(\M)$. The distinction between $\R_n(\M)$ and $D^b_n(\M)$ matters here. The orthogonality condition defines a full subcategory for every $\M$, whereas the construction of the $(n+2)$-angles requires the cluster tilting property. We first give a criterion for this property and then check bounded generation under the dimension bound.

For $n=1$ the orthogonality condition is vacuous and $\A_\A\simeq\A$. All bounded complexes are generated by their stalks, giving $D^b_1(\A)=\mathcal U_1(\A)\simeq D^b(\A)$.

A full additive subcategory $\mathcal P$ is $n$-rigid if $\Hom(\mathcal P,\mathcal P[t])=0$ for $1\leq t<n$. A right $\mathcal P$-approximation of $X$ is a map $P\to X$ with $P\in\mathcal P$ through which every map from a member of $\mathcal P$ to $X$ factors.
\begin{theorem}\label{one}
Assume $i\M\subseteq\R_n(\M)$ and set $\mathcal P=\R_n(\M)$. The $(n+2)$-angulated category $\Un(\M)$ of Definition~\ref{definition} exists if and only if $\mathcal P$ is $n$-rigid and every object of $\E_n(\M)$ has a right $\mathcal P$-approximation. In this case the following assertions hold.
\begin{enumerate}
\item $\mathcal P$ is the unique full $n$-cluster tilting subcategory of $\E_n(\M)$ containing $i\M$ and closed under $[\pm n]$.
\item The embedding $i\colon \M\to\Un(\M)$ satisfies conditions (1) and (2) of Definition~\ref{primary}. For $q\geq0$,
$$ \nExt^{q}_{\M}(X,Y)\simeq\Hom_{\Un(\M)}(iX,iY[qn]), $$
naturally and compatibly with splicing and connecting maps. The groups on the right vanish for $q<0$.
\end{enumerate}
\end{theorem}
\begin{proof}
For $n=1$ apply Theorem~\ref{classical} and the classical Yoneda isomorphism. Suppose $n\geq2$. Write $\mathcal X*\mathcal Y$ for objects in triangles $X\to Z\to Y\to X[1]$ with $X\in\mathcal X$, $Y\in\mathcal Y$. The operation is associative by the octahedral axiom. Since $i\M\subseteq\mathcal P$ and $\mathcal P[\pm n]=\mathcal P$, rigidity implies
$$
 \mathcal P=\{X\mid\Hom(\mathcal P,X[t])=0\ (1\leq t<n)\}.
$$
To check this, write any $s\notin n\Z$ as $s=kn+t$ with $1\le t<n$. The object $iM[-kn]$ belongs to $\mathcal P$ for every $M\in\M$, so the condition on the right forces $\Hom(iM,X[s])=0$. This gives membership in $\R_n(\M)$, and the opposite inclusion follows from rigidity. For $K_0=X$ take successive right approximation triangles
$$ K_{j+1}\to P_j\to K_j\to K_{j+1}[1]. $$
The approximation gives $\Hom(\mathcal P,K_{j+1}[1])=0$. Rigidity also gives
$$
 \Hom(\mathcal P,K_{j+1}[t])\simeq\Hom(\mathcal P,K_j[t-1])
 \hspace{2mm}(2\leq t<n).
$$
Induction on $j$ therefore gives $\Hom(\mathcal P,K_j[t])=0$ for $1\le t\le j\le n-1$. The orthogonality equality just proved gives $K_{n-1}\in\mathcal P$. Rotating the triangle for $K_j$ exhibits it as an extension of $K_{j+1}[1]$ by $P_j$. Substituting these descriptions successively gives
\begin{equation}\label{filtration}
 \E_n(\M)=\mathcal P*\mathcal P[1]*\cdots*\mathcal P[n-1].
\end{equation}
Put $\mathcal B=\mathcal P[1]*\cdots*\mathcal P[n-1]$. Suppose $\Hom(X,\mathcal P[t])=0$ for $1\leq t<n$. Exactness of $\Hom(X,-)$ on triangles gives $\Hom(X,\mathcal B)=0$. In the triangle $P\to X\to B\to P[1]$ supplied by \eqref{filtration}, the map $X\to B$ is therefore zero. Applying $\Hom(X,-)$ shows that $1_X$ lifts to a morphism $X\to P$. Hence $X$ is a summand of $P$ and belongs to $\mathcal P$. This is the left orthogonality equality. Shifting \eqref{filtration} by one gives $\E_n(\M)=\mathcal B*\mathcal P$. For $1\le t<n$, one has $\Hom(\mathcal P[t],\mathcal P)=0$ by rigidity, since $\mathcal P[-t]=\mathcal P[n-t]$. Exactness on triangles gives $\Hom(\mathcal B,\mathcal P)=0$. Applying $\Hom(-,\mathcal P)$ to the triangle $B\to X\to P'\to B[1]$ now shows that $X\to P'$ is a left approximation. Thus $\mathcal P$ is functorially finite and $n$-cluster tilting. Necessity follows from the definition.

If $\mathcal U$ is another such subcategory, its rigidity and shift closure imply $\mathcal U\subseteq\mathcal P$ by testing against $i\M$. Rigidity of $\mathcal P$ then gives $\mathcal P\subseteq\mathcal U$ by the right orthogonality equality for $\mathcal U$. For the extension formula, the inclusion $i\M\subseteq\R_n(\M)$ and Proposition~\ref{envelope} imply that $\Ext^t_{\A_\M}(\M,\M)=0$ in all positive degrees outside $n\Z$. The comparison of Ebrahimi and Nasr-Isfahani \cite[Theorems~4.3 and~5.1]{EN} therefore applies. Cutting each $n$-exact sequence at its successive images in $\A_\M$ gives the $n$ triangles defining its $(n+2)$-angle. Composing their shifted connecting morphisms gives its Yoneda class. The final epimorphism of the last factor kills its connecting morphism under precomposition, so it effaces the composite as well.
\end{proof}

The criterion becomes explicit when the abelian envelope has homological dimension at most $n$. The dimension bound first determines the objects in $\R_n(\M)$ and then makes it possible to construct right approximations in finitely many cohomological degrees.

\begin{theorem}\label{exists}
Let $n\geq2$, and let $\A$ be an abelian category of homological dimension at most $n$ with an $n$-cluster tilting subcategory $\M$. Then
$$
 \Un(\M)=\add\{M[qn]\mid M\in\M,\ q\in\Z\}\ \subseteq\Db(\A).
$$
With its standard $(n+2)$-angulation and the stalk embedding, this is the canonical bounded $n$-derived category $D^b_n(\M)$. It is the unique $n$-cluster tilting subcategory of $\Db(\A)$ that contains $\M$ and is closed under $[n]$ and $[-n]$.
\end{theorem}
\begin{proof}
Use Proposition~\ref{envelope} to identify $\E_n(\M)$ with $D^b(\A)$. Let $X\in\R_n(\M)$ and choose a bounded complex representing $X$. Write $Z^sX$ for its object of cycles in degree $s$. If $H^sX\ne0$, there is an epimorphism $M\twoheadrightarrow Z^sX$ with $M\in\M$ since $\M$ generates $\A$. Its composite with $Z^sX\hookrightarrow X^s$ gives a chain map $M[-s]\to X$ inducing an epimorphism onto $H^sX$. This map is nonzero in $D^b(\A)$, so the defining condition of $\R_n(\M)$ forces $s\in n\Z$. We claim that any bounded complex $X$ whose cohomology is supported in $n\Z$ is a direct sum of its shifted cohomology objects. The claim includes all the truncations needed for induction. It holds for an acyclic complex and for a complex with cohomology in only one degree. Otherwise let $p$ be the largest degree with $H^pX\ne0$. In the canonical truncation triangle $\tau_{\le p-1}X\to X\to H^pX[-p]\to(\tau_{\le p-1}X)[1]$, the first object has fewer nonzero cohomology groups. If it is a sum of its shifted cohomology objects by induction, the component of the last arrow with target $H^qX[1-q]$, for $q<p$, lies in
$$ \Ext^{p-q+1}_{\A}(H^pX,H^qX)=0. $$
Here $p-q\ge n$, since $p$ and $q$ are distinct multiples of $n$. The last arrow vanishes by the dimension bound, and the triangle splits. This proves the claim. Return to $X\in\R_n(\M)$. For every $p$ with $H^pX\ne0$, its summand $H^pX[-p]$ lies in $\R_n(\M)$, which is closed under direct summands and shifts by multiples of $n$. Hence $H^pX\in\R_n(\M)$. In particular $\Ext^i_{\A}(\M,H^pX)=0$ for $1\le i<n$, and the defining equality for the cluster tilting subcategory of $\A$ gives $H^pX\in\M$. Conversely each $M[qn]$ with $M\in\M$ belongs to $\R_n(\M)$ by rigidity and the homological dimension bound. To see that the resulting subcategory $\mathcal P$ is $n$-rigid, take two shifts $M[an]$, $N[bn]$ and $1\le t<n$. The Hom group from the first to $N[bn+t]$ has degree $(b-a)n+t$ in $\A$. It vanishes in negative degrees, in degrees $1,\cdots,n-1$ by rigidity of $\M$, and in degrees above $n$ by the dimension bound.

Put $\mathcal D=D^b(\A)$. We construct a right $\mathcal P$-approximation of an arbitrary $X\in\mathcal D$. Fix $s\in n\Z$. Let $\tau_{\le a}$ and $\tau_{\ge a}$ denote the standard cohomological truncations. Put $L=\tau_{\le s-n}X$, $T=\tau_{\le s}X$, and $W=\tau_{\ge s-n+1}T$. There is a triangle
$$ L\longrightarrow T\longrightarrow W\longrightarrow L[1]. $$
For every $M\in\M$, the natural map $\mathcal D(M[-s],T)\to\mathcal D(M[-s],X)$ is an isomorphism by the standard $t$-structure. Moreover $\mathcal D(M[-s],L[1])=0$. Indeed, the cohomological filtration reduces this to $\Ext^{s-p+1}_{\A}(M,H^pL)=0$ for $p\le s-n$.

To approximate the maps $M[-s]\to T$, consider first their composites with $T\to W$. Represent $W$ by a complex $C$ in degrees $s-n+1,\cdots,s$, using canonical truncations. We may arrange that $C^p\in\M$ for $p<s$ in this interval. Starting at the left, choose a monomorphism $C^p\to M^p$ with $M^p\in\M$. Form the pushout in the left square, and put $Q=M^p/C^p$. The rows below are short exact.
$$
\begin{tikzcd}[column sep=large,row sep=normal]
C^p\arrow[r,hook]\arrow[d,"d^p"'] & M^p\arrow[r,two heads]\arrow[d] & Q\arrow[d,equal]\\
 C^{p+1}\arrow[r,hook] & C^{p+1}\amalg_{C^p}M^p\arrow[r,two heads] & Q
\end{tikzcd}
$$
The middle column replaces $C^p\to C^{p+1}$ in the new complex. The quotient by the old complex is $Q\xrightarrow{1}Q$ in degrees $p,p+1$. Thus each step is a quasi-isomorphism and leaves the earlier terms fixed.

The quotient complex $C/C^s[-s]$ has a finite filtration with factors $C^p[-p]$ for $s-n+1\le p<s$. For each such $p$,
$$ \mathcal D(M[-s],C^p[-p])=\Ext^{s-p}_{\A}(M,C^p)=0. $$
It follows that every map $M[-s]\to W$ factors through $C^s[-s]\to W$. A right $\M$-approximation $U_s\to C^s$ therefore gives the required factorization in $W$. The map $U_s[-s]\to W$ lifts to $u_s\colon U_s[-s]\to T$ by the vanishing of $\mathcal D(U_s[-s],L[1])$.

It remains to consider morphisms $M[-s]\to L$. Put $r=s-n$. The projection $L\to H^rX[-r]$ induces an isomorphism
$$
 \mathcal D(M[-s],L)\xrightarrow{\ \sim\ }\Ext^n_{\A}(M,H^r X).
$$
In fact, the preceding truncation $\tau_{\le r-1}X$ and its shift by $[1]$ both receive zero maps from $M[-s]$ by the dimension bound. Choose a bounded representative $X^\bullet$ and an epimorphism $V_s\to Z^r(X^\bullet)$ with $V_s\in\M$. It gives a map $v_s\colon V_s[-r]\to L$ inducing an epimorphism $V_s\to H^rX$. The induced map
$$ \Ext^n_{\A}(M,V_s)\longrightarrow\Ext^n_{\A}(M,H^rX) $$
is onto since $\Ext^{n+1}_{\A}(M,\Ker(V_s\to H^rX))=0$. Consequently every map $M[-s]\to L$ factors through $v_s$. Given $f\colon M[-s]\to T$, its image in $W$ factors through the image of $u_s$. Subtracting the corresponding map through $u_s$ leaves a morphism through $L$, hence through $v_s$. Thus $f$ factors through the map $U_s[-s]\oplus V_s[-r]\to T$. Both sources belong to $\mathcal P$ since $s,r\in n\Z$.

If $H^pX$ is supported in $[a,b]$, only $a\le s\le b+n$ contribute. This follows by testing its cohomology stalks, since $\Ext^{s-p}_{\A}(M,H^pX)$ can be nonzero only for $0\le s-p\le n$. Composing the finitely many pairs of maps with $T\to X$ and taking their direct sum gives a right $\mathcal P$-approximation. Theorem~\ref{one} now gives the cluster tilting property and uniqueness.
The subcategory is closed under direct summands in the idempotent complete category $D^b(\A)$. Since $D^b(\A)$ is algebraic, the Frobenius construction of Kvamme \cite[proof of Proposition~7.7]{Kvamme} applied to this $n\Z$-cluster tilting subcategory shows that its standard $(n+2)$-angulation is algebraic. Conditions (1) and (2) of Definition~\ref{primary} follow from Theorem~\ref{one}. Condition (3) follows directly from the additive description.
\end{proof}

The construction recovers the standard category in the motivating example, including its connecting maps.
\begin{corollary}\label{jorgcomparison}
Let $\Lambda$ be an algebra of finite dimension over a field $k$, of global dimension at most $n$ with an $n$-cluster tilting left module $M$. Put $\M(\Lambda)=\add M$ and $\mathcal C(\Lambda)=\add\{M[qn]\mid q\in\Z\}$ in $D^b(\operatorname{mod}\Lambda)$. The identity on stalks induces an $(n+2)$-angulated equivalence
$$
 D^b_n\bigl(\M(\Lambda)\bigr)\ \simeq\ \mathcal C(\Lambda).
$$
It identifies the suspension with $[n]$ and the connecting morphism of each $n$-exact sequence with its Yoneda class in $\Ext^n_\Lambda$.
\end{corollary}
\begin{proof}
We use left modules as in J{\o}rgensen \cite[Setup~3.1]{JorgensenTorsion}. For $n\ge2$, Theorem~\ref{exists} gives the same full subcategory of $D^b(\operatorname{mod}\Lambda)$ with the same diagrams of $n$ triangles. The last arrow of the diagram attached to an $n$-exact sequence is the composite of the shifted connecting maps of its short exact factors, hence is its Yoneda class. When $n=1$ the category $\operatorname{mod}\Lambda$ is hereditary. Splitting bounded complexes into their shifted cohomology objects gives the assertion in that case.
\end{proof}

J{\o}rgensen \cite[Setup~3.1]{JorgensenTorsion} assumes that the field is algebraically closed and that $\Lambda$ and $M$ are basic. Corollary~\ref{jorgcomparison} applies to this whole class. Fedele \cite[Section~4]{Fedele} also uses the subcategory of shifted modules in this setting. The next example shows that the construction of Theorem~\ref{exists} applies to a category with objects of arbitrarily large cardinality in the original universe.

\begin{example}\label{large-line}
Fix a field $k$ and $n\ge2$. Let $\A$ consist of diagrams of arbitrary $k$-vector spaces
$$ V_0\longrightarrow V_1\longrightarrow\cdots\longrightarrow V_n $$
in which each consecutive composite is zero. Write $L_i$ for $k$ at vertex $i$ and zero elsewhere. For $0\le i<n$ let $B_i$ be the diagram having $k\xrightarrow{1}k$ at $i,i+1$ and zero elsewhere. Put
$$
 G=L_0\oplus L_n\oplus\bigoplus_{i=0}^{n-1}B_i,
 \hspace{2mm}\M=\operatorname{Add}(G),
$$
where $\operatorname{Add}$ allows direct sums indexed by arbitrary sets and their direct summands. This $\M$ is an $n$-cluster tilting subcategory of $\A$, and its canonical bounded $n$-derived category is
$$
 D^b_n(\M)=\add\{M[qn]\mid M\in\M,\ q\in\Z\}\subseteq\Db(\A).
$$
Here $\add$ uses finite sums. The angle
$$
 L_n\longrightarrow B_{n-1}\longrightarrow\cdots\longrightarrow B_0
 \longrightarrow L_0\xrightarrow{\delta}L_n[n]
$$
has nonzero last map. In particular the corresponding $n$-exact sequence does not split.
\end{example}

\begin{proof}
Apply Theorem~\ref{line-unique} below to the semisimple category of all $k$-vector spaces. The projective resolution of $L_0$ there ends on the left in $L_n\to B_{n-1}$. Applying $\Hom(-,L_n)$ to that resolution gives $\Ext^n(L_0,L_n)\simeq k$, since $\Hom(B_{n-1},L_n)=0$. Under this isomorphism the displayed sequence represents $1\in k$. Theorem~\ref{exists} gives the displayed category. Finally, the diagrams $L_n^{(J)}$ retain the cardinal dimensions of their vertex spaces, so $\M$ is not essentially small in the original universe.
\end{proof}

An additive functor between $n$-abelian categories is called $n$-exact if it preserves $n$-exact sequences. Since the quotient $\E_n(\M)$ is defined by these sequences, an $n$-exact functor acts termwise on the quotient. The following result specifies when it preserves the subcategory with its standard $(n+2)$-angles.

\begin{proposition}\label{functors}
An additive $n$-exact functor $F\colon \M\to\M'$ induces a triangle functor $\widehat F\colon \E_n(\M)\to\E_n(\M')$. Suppose the $(n+2)$-angulated categories $\Un(\M)$ and $\Un(\M')$ exist.
\begin{enumerate}
\item If $F$ has an $n$-exact left adjoint $L$, then $\widehat F$ restricts to an $(n+2)$-angulated functor $\Un(\M)\to\Un(\M')$. In particular an $n$-exact equivalence induces an $(n+2)$-angulated equivalence compatible with the given embeddings.
\item For an adjoint triple $L\dashv F\dashv G$ of $n$-exact functors, the restrictions of $\widehat F$ and $\widehat G$ are adjoint.
\item If the source satisfies Theorem~\ref{exists}, every $n$-exact $F$ restricts in this way, with no adjoint required. At $n=1$ the construction on exact functors is the usual bounded derived functor.
\end{enumerate}
\end{proposition}
\begin{proof}
Applying $F$ termwise sends every generating complex of $\mathcal N_n(\M)$ to one of $\mathcal N_n(\M')$, and hence sends the first thick subcategory into the second. The universal property of the Verdier quotient gives $\widehat F$. Units and counits of adjunctions descend as well. For $N\in\M'$, $X\in\R_n(\M)$ and $t\notin n\Z$, adjunction identifies $\Hom(i'N,\widehat F X[t])$ with $\Hom(iLN,X[t])=0$. The restriction preserves the angle diagrams since its ambient functor is exact. Apply this argument to both right adjoints in the triple. For (3) use the description of the source in Theorem~\ref{exists}. Its stalks and their shifts by multiples of $n$ map into $\Un(\M')$.
\end{proof}

For the converse to Theorem~\ref{exists} we will need a dimension bound on the entire abelian envelope. It suffices to test finitely many extension degrees on objects of the given $n$-cluster tilting subcategory.
\begin{proposition}\label{windowtest}
Let $\M$ be an $n$-cluster tilting subcategory of an abelian category $\A$, with $n\ge1$. The following conditions are equivalent.
\begin{enumerate}
\item The homological dimension of $\A$ is at most $n$.
\item $\Ext^t_\A(\M,\M)=0$ for $n<t\le2n$.
\end{enumerate}
If $\M$ is $n\Z$-cluster tilting, these conditions are also equivalent to $\nExt^{2}_\M(-,-)=0$.
\end{proposition}
\begin{proof}
Only the implication from (2) to (1) needs proof. By Jasso \cite[Proposition~3.17]{Jasso} and its dual, each object of $\A$ has a resolution and a coresolution by objects of $\M$, both of length at most $n-1$. Given $Y\in\A$, put $K_0=Y$ and write the resolution as short exact sequences $0\to K_{j+1}\to M_j\to K_j\to0$ for $0\le j<n-1$, with $K_{n-1}\in\M$. For $n=1$ take $K_0=Y\in\M=\A$.

Fix $M\in\M$. At the $j$th step, $\Ext^{n+1+j}_\A(M,M_j)=0$ by (2), so the connecting map gives an injection
$$
 \Ext^{n+1+j}_\A(M,K_j)\longrightarrow\Ext^{n+2+j}_\A(M,K_{j+1}).
$$
The last group in this chain is $\Ext^{2n}_\A(M,K_{n-1})=0$, again by (2). For $n=1$ the same vanishing is (2) itself. Consequently $\Ext^{n+1}_\A(M,-)=0$ on all of $\A$. Every longer Yoneda extension ending at $M$ factors through its last $n+1$ short exact factors, so $\Ext^t_\A(M,-)=0$ for all $t>n$. Applying the long exact sequences in the first variable to an $\M$-coresolution of any $X$ gives the same vanishing for arbitrary $X$. Indeed, let $0\to X_j\to M^j\to X_{j+1}\to0$ be a short exact factor of the coresolution. Since both $\Ext^t_\A(M^j,Y)$ and $\Ext^{t+1}_\A(M^j,Y)$ vanish for $t>n$, its connecting morphism identifies $\Ext^t_\A(X_j,Y)$ with $\Ext^{t+1}_\A(X_{j+1},Y)$. Iteration ends at an object of $\M$. This proves (1). In the $n\Z$ case all the degrees in (2) below $2n$ already vanish, and the comparison of Ebrahimi and Nasr-Isfahani \cite[Theorems~4.3 and~5.1]{EN} identifies the remaining group with the indicated Yoneda group.
\end{proof}
For $n=1$ this proposition detects when $D^b(\A)$ consists of finite sums of shifted stalks. Indeed hereditary vanishing splits the truncation triangles. Conversely, a class $A\to B[2]$ gives a triangle $B[1]\to X\to A\to B[2]$. These are the two cohomology stalks of $X$. If $X$ splits into its cohomology, its canonical truncation triangle splits, so the class is zero. Existence of $D^b_1(\A)$ itself holds for every $\A$ by Theorem~\ref{classical}.

\section{Cohomology and decomposition}\label{sec:projective}

\subsection{Cohomology in the abelian envelope}
Theorem~\ref{exists} gives the construction under the dimension bound. For the converse we start with a given $(n+2)$-angulated category and recover cohomology directly from the morphisms out of its stalks.

Let $\A$ be the abelian envelope. Write $\mathcal I=\operatorname{Ind}\A$ for its category of filtered colimits, in a universe in which $\A$ is essentially small. This is a locally coherent Grothendieck category with finitely presented objects $\A$. Let $\operatorname{Mod}\M$ be the category of additive functors $\M^{\mathrm{op}}\to\mathbf{Ab}$, where $\mathbf{Ab}$ is the category of abelian groups. For $U\in\mathcal I$ put $yU=\mathcal I(-,U)|_\M$.

The higher Auslander formula of Ebrahimi and Nasr-Isfahani \cite[Theorem~A]{HA}, in the form of Proposition~\ref{envelope}, identifies $\A$ with $\fp\M/\eff\M$. Ebrahimi and Nasr-Isfahani \cite[Propositions~2.9 and~3.2 and Lemma~3.1]{ENcompletion} identify the quotient of $\operatorname{Mod}\M$ by its weakly effaceable modules with a locally coherent category whose finitely presented objects are $\A$. Its identification with $\mathcal I=\operatorname{Ind}\A$ gives an exact localization $L\colon\operatorname{Mod}\M\to\mathcal I$ with fully faithful right adjoint $y$ and with
$$ L(yM)=M\hspace{2mm}(M\in\M). $$ A module $D$ is weakly effaceable if each $x\in D(M)$ is killed by restriction along some epimorphism $M'\to M$ in $\M$. Equivalently, $D$ is a filtered colimit of the finitely presented defects $\operatorname{Coker}(yM_1\to yM_0)$ with $M_1\to M_0$ epic. For every module $D$, the unit $D\to yLD$ becomes an isomorphism under $L$. Its kernel and cokernel are therefore weakly effaceable.

\begin{lemma}\label{indlemm}
Let $n\ge2$ and let $\M$ be an $n$-cluster tilting subcategory of
an abelian category $\A$. Suppose that $j\colon \M\to\Fc$ satisfies
{\rm(1)} and {\rm(2)} of Definition~\ref{primary}. Put
$\mathcal G=\langle j\M\rangle_n$. There are additive functors
$H^q\colon \mathcal G\to\A$, $q\in\Z$, with $H^q X=H^0(\Sigma^q X)$,
which take angles in $\mathcal G$ and their translates to long exact
sequences. For $N\in\M$ we have $H^0jN=N$ and $H^qjN=0$ for
$q\ne0$. For each $X\in\mathcal G$ only finitely many $H^qX$ are
nonzero, and the evaluation map
$$
 \Fc(X,jN)\longrightarrow\Hom_\A(H^0X,N)
$$
is surjective.
\end{lemma}

\begin{proof}
For $X\in\Fc$ define the right $\M$-module $G_X^q$ and an object of $\mathcal I$ by
$$ G_X^q(M)=\Fc(jM,\Sigma^qX),\hspace{2mm} H^qX=LG_X^q. $$
The long exact sequence of representable functors on an angle remains exact after applying $L$. For a stalk $jN$ the module in degree zero is $yN$. The modules in negative degrees vanish, and those in positive degrees are weakly effaceable by (2). Hence $H^qjN$ has the stated value. In an angle with one unknown term, write $A_1\to A_2\to H^qX\to A_3\to A_4$ for the corresponding part of this long exact sequence. Exactness gives
$$ 0\longrightarrow\operatorname{Coker}(A_1\to A_2)\longrightarrow H^qX
       \longrightarrow\Ker(A_3\to A_4)\longrightarrow0. $$ The finitely presented objects of $\mathcal I$ are closed under kernels, cokernels and extensions. It follows by the operations defining $\mathcal G$ that $H^qX$ belongs to $\A$ and is zero for all but finitely many $q$ when $X\in\mathcal G$. Under $L(yM)=M$, the unit $G_X^q\to yH^qX$ sends $f\colon jM\to\Sigma^qX$ to $H^0(f)\colon M\to H^qX$. Indeed $f$ induces the corresponding map $yM\to G_X^q$ by Yoneda.

Fix $X\in\mathcal G$ and put $P_X(M)=\Fc(X,jM)$, a covariant $\M$-module. We use the tensor product of a contravariant module with $P_X$, characterized on representables by $yM\otimes_\M P_X=P_X(M)$ and extended by colimits. A right module is flat if tensoring with it preserves exact sequences of left modules. Filtered colimits of representable modules are flat. For every weakly effaceable $D$,
$$ \operatorname{Tor}^{\M}_i(D,P_X)=0\hspace{2mm}(1\le i\le n). $$
Indeed, for $D=\operatorname{Coker}(yM_1\to yM_0)$, complete the epimorphism $M_1\to M_0$ to an $n$-exact sequence. The resulting projective resolution of $D$ has $yM_0$ in degree zero. Applying $-\otimes_\M P_X$ gives the sequence obtained by applying $\Fc(X,-)$ to the associated angle, which is exact at the $n$ internal terms. For a filtered colimit of such $D$ the same vanishing follows since filtered colimits are exact and tensor commutes with them. One may compute these Tor groups with a fixed projective resolution of $P_X$.

Suppose that $J\in\mathcal I$ has the property that every map $A\to J$ with $A\in\A$ factors through some $M\in\M$. The category $(\A\downarrow J)$ of such maps is filtered and its diagram of domains has colimit $J$. Its full subcategory $(\M\downarrow J)$ is filtered and final. In fact a finite diagram in $(\M\downarrow J)$ has a cocone in $(\A\downarrow J)$ whose vertex factors through a member of $\M$. The same argument applied to two factorizations of $A\to J$, including $A$ in the diagram, connects them under $A$. Thus $J=\varinjlim_{M\to J}M$. Every object of $\M$ is finitely presented in $\mathcal I$, so $yJ=\varinjlim_{M\to J}yM$. In particular $yJ$ is flat.

This observation applies to every injective $I\in\mathcal I$, since a map $A\to I$ extends across any monomorphism $A\hookrightarrow M$ with $M\in\M$. We claim that the natural map
$$ yI\otimes_\M P_X\ \longrightarrow\ \mathcal I(H^0X,I) $$
is invertible. On the left a representative consists of a map $u\colon X\to jM$ and a map $v\colon M\to I$. Its image is $vH^0(u)$. For $X=jN$ this is an isomorphism by finite presentability of $N$. For $X=\Sigma^rjN$ with $r>0$, negative vanishing makes the left side zero. For $r<0$, a representative $u$ is a morphism from a stalk to a positive suspension of another stalk after shifting. By Theorem~\ref{bootstrap}, a monomorphism $M\hookrightarrow M'$ in $\M$ kills $u$, and $v$ extends to $M'$ by injectivity. The class in the colimit is therefore zero. This proves the claim on all shifted stalks. The left side is the filtered colimit of the functors $\Fc(X,jM)$ over $M\to I$ and therefore gives long exact sequences in $X$. The right side gives long exact sequences because $I$ is injective. If the comparison is an isomorphism on all shifts of $n+1$ terms of an $(n+2)$-angle, the four neighbouring terms in the two long exact sequences are already isomorphic. The five lemma gives the isomorphism on the remaining term and on its shifts. The comparison also respects finite sums and retracts, so it is an isomorphism on $\mathcal G$.

Take in $\mathcal I$ an injective coresolution segment
$$ 0\longrightarrow N\longrightarrow I^0\longrightarrow\cdots\longrightarrow I^{n-1}\longrightarrow C\longrightarrow0. $$
Krause \cite[Proposition~4.2.19]{KrauseBook} identifies extensions between objects of $\A$ with their extensions in $\mathcal I$. Dimension shifting and the vanishing in Theorem~\ref{bootstrap} give
$$ \Ext^i_{\mathcal I}(M,C)\simeq\Ext^{n+i}_{\mathcal I}(M,N)=0\hspace{2mm}(M\in\M,\ 1\le i<n). $$
For $A\in\A$ choose its $\M$-coresolution of length at most $n-1$ from Proposition~\ref{windowtest}. Write $A\hookrightarrow M$ for its first map and $B$ for the cokernel. The remaining coresolution of $B$ has length at most $n-2$. At each short exact sequence $0\to B'\to M'\to B''\to0$ of that coresolution the connecting map
$$ \Ext^i_{\mathcal I}(B',C)\longrightarrow\Ext^{i+1}_{\mathcal I}(B'',C) $$
is injective for $1\le i<n$, since $\Ext^i_{\mathcal I}(M',C)=0$. Starting with $B'=B$, we reach a zero group $\Ext^i_{\mathcal I}(M'',C)$ with $M''\in\M$ and $1\le i\le n-1$. Thus $\Ext^1_{\mathcal I}(B,C)=0$, and every $A\to C$ extends across $A\hookrightarrow M$. Our observation with $J=C$ now gives flatness of $yC$.

Put $D=\operatorname{Coker}(yI^{n-1}\to yC)$. Applying $y$ to the coresolution gives a flat resolution
$$ 0\longrightarrow yN\longrightarrow yI^0\longrightarrow\cdots\longrightarrow yI^{n-1}\longrightarrow yC\longrightarrow D\longrightarrow0. $$
Exactness at the $yI^j$ follows from $\Ext^i_{\mathcal I}(\M,N)=0$ for $1\le i<n$, and $yN$ is representable. To see that $D$ is weakly effaceable, pull $I^{n-1}\twoheadrightarrow C$ back along a representative $M\to C$. An epimorphism $J\twoheadrightarrow M$ in $\mathcal I$ is refined by an epimorphism $A\twoheadrightarrow M$ with $A\in\A$. Indeed, write $J$ as a filtered colimit of objects of $\A$. Their images exhaust $M$, and finite generation of $M$ makes one image equal to $M$. Composing with an epimorphism from an object of $\M$ onto $A$ kills the given class in $D(M)$.

In the flat resolution, $yC$ is in degree zero and $yI^0$ is in degree $n$. The vanishing of $\operatorname{Tor}^{\M}_n(D,P_X)$ and the evaluation isomorphism for injectives therefore give exactness at the middle term of
$$ \Fc(X,jN)\longrightarrow\mathcal I(H^0X,I^0)\longrightarrow\mathcal I(H^0X,I^1). $$
Here $I^1$ occurs also for $n=2$. The kernel is $\mathcal I(H^0X,N)$, and naturality identifies the first map with $u\mapsto H^0(u)$ followed by $N\hookrightarrow I^0$. Since $H^0X,N\in\A$, this proves the asserted surjectivity.
\end{proof}

\begin{theorem}\label{bottomsplit}
Let $n\ge2$, and let $j\colon \M\to\Fc$ satisfy conditions (1) and (2) of Definition~\ref{primary}, including full faithfulness. Every $X\in\langle j\M\rangle_n$ admits an isomorphism
$$
 X\simeq\bigoplus_{q\in\Z}\Sigma^{-q}j(H^qX).
$$
Only finitely many summands are nonzero, and $H^qX\in\M$ for all $q$.
\end{theorem}
\begin{proof}
Pass first to the idempotent completion of $\Fc$. Proposition~\ref{completion} preserves the $(n+2)$-angulation and the hypotheses on $j$. Let $X$ belong to the subcategory generated by the stalks in this completion. We use $G_X^q$ and $H^qX=LG_X^q$ as in Lemma~\ref{indlemm}.

There is an integer $b_X$ such that $G_X^q=0$ as a functor whenever $q<b_X$. This holds for a stalk by negative vanishing. It passes to shifts, finite sums and retracts. In the periodic continuation of an angle, vanishing on the neighbours of a term implies vanishing at that term by exactness. The lower bounds for the neighbours, shifted by one at the join if necessary, are independent of the test object $M$. Thus the bound holds throughout the generated subcategory.

Suppose $H^qX=0$. Then each $x\in G_X^q(N)$ is killed by some epimorphism $M_0\twoheadrightarrow N$ in $\M$. Choose an $n$-exact sequence ending in this epimorphism,
$$ K\longrightarrow M_{n-1}\longrightarrow\cdots\longrightarrow M_0\longrightarrow N. $$
Its angle gives an exact segment $G_X^{q-1}(K)\to G_X^q(N)\to G_X^q(M_0)$. Thus $G_X^{q-1}=0$ implies $G_X^q=0$ whenever $H^qX=0$. In particular, if all the cohomologies vanish, induction from $b_X$ shows $G_X^q=0$ for every $q$. The objects $B$ for which $\Fc(B,\Sigma^qX)=0$ for every $q$ contain the stalks and are closed under the generating operations. They include $X$, so $1_X=0$.

Otherwise let $a$ be the least integer with $U=H^aX\ne0$. The same induction gives $G_X^{a-1}=0$. We first prove that the unit $G_X^a\to yU$ is an isomorphism. For a finitely presented defect $e=\operatorname{Coker}(yM_0\to yN)$, the displayed $n$-exact sequence gives its projective resolution. Applied to this resolution, $\Hom(-,G_X^a)$ gives the sequence $G_X^a(N)\to G_X^a(M_0)\to G_X^a(M_1)$. The first map is injective since $G_X^{a-1}(K)=0$, and exactness at the middle term follows from the angle. Hence $\Hom(e,G_X^a)=\Ext^1(e,G_X^a)=0$. Write $B$ and $D$ for the kernel and cokernel of the unit. Both are weakly effaceable. Since $B$ is a filtered colimit of defects $e$ and $\Hom(e,G_X^a)=0$ for each $e$, the inclusion $B\to G_X^a$ is zero. This leaves a short exact sequence $0\to G_X^a\to yU\to D\to0$. The equality $\Ext^1(e,G_X^a)=0$ lifts each map $e\to D$ to $yU$. Such a lift is zero since adjunction gives $\Hom(e,yU)=\mathcal I(Le,U)=0$. As $D$ itself is a filtered colimit of these defects, all its structure maps vanish and hence $D=0$.

It follows that $\Hom_\A(-,U)|_\M$ takes every $n$-exact sequence to a sequence exact at the interior terms. We show inductively that $\Ext^i_\A(N,U)=0$ for $N\in\M$ and $1\le i<n$. Given a class $\xi$, choose an epimorphism $M_0\to N$ in $\M$ killing it, by refining the last map of a Yoneda representative. In an $n$-exact sequence ending in this map write $Z_0=N$, $Z_n=K$ and
$$ 0\longrightarrow Z_{j+1}\longrightarrow M_j\longrightarrow Z_j\longrightarrow0\hspace{2mm}(0\le j<n). $$
The connecting map lifts $\xi$ to $\Ext^{i-1}_\A(Z_1,U)$. At each subsequent step the obstruction to lifting lies in $\Ext^{i-j}_\A(M_j,U)=0$ for $1\le j<i$, by induction on $i$. We obtain $b\colon Z_i\to U$ whose successive connecting images give $\xi$. The composite $M_i\twoheadrightarrow Z_i\xrightarrow{b}U$ kills the incoming differential at $M_i$. This incoming map is $K\to M_{n-1}$ if $i=n-1$. Interior exactness gives a map $M_{i-1}\to U$ through which this composite factors. Since $M_i\to Z_i$ is epic, that map extends $b$ across $Z_i\hookrightarrow M_{i-1}$. The first connecting image of $b$ is zero, so $\xi=0$. Cluster tilting orthogonality now gives $U\in\M$.

Apply the unit isomorphism at $U$ to lift $1_U$ to $s\colon jU\to\Sigma^aX$. Lemma~\ref{indlemm} lifts $1_U$ in the other direction to $t\colon \Sigma^aX\to jU$. The composite $ts$ corresponds under full faithfulness on stalks to $H^0(t)H^0(s)=1_U$. Thus $ts=1_{jU}$. The complementary idempotent $1_{\Sigma^aX}-st$ splits in the completion. Shifting the resulting direct sum back gives $X\simeq\Sigma^{-a}jU\oplus X'$. Additivity of $H^q$ gives $H^aX'=0$ and $H^qX'\simeq H^qX$ for $q\ne a$. The retract $X'$ belongs to the generated subcategory, and it has one fewer nonzero cohomology object. Finiteness of the support, together with the zero case, proves the asserted decomposition. If $X$ belongs to the original category, its modules $G_X^q$ are unchanged by the fully faithful inclusion in the idempotent completion. Both ends of the resulting isomorphism lie in the original category, so the isomorphism and its inverse belong to it.
\end{proof}

\begin{theorem}\label{interior}
Let $n\ge2$ and let $\M$ be an $n$-cluster tilting subcategory of an abelian category $\A$. Then $\M$ has a bounded $n$-derived category if and only if $\A$ has homological dimension at most $n$.
\end{theorem}
\begin{proof}
Theorem~\ref{exists} proves sufficiency. Conversely, let $(\Fc,j)$ be a bounded $n$-derived category. For $M,N\in\M$ complete any morphism $a\colon jM\to\Sigma^2jN$ to an angle
$$ jM\xrightarrow{a}\Sigma^2jN\xrightarrow{h}X_2\longrightarrow\cdots\longrightarrow X_{n+1}\longrightarrow\Sigma jM. $$
Put $U_i=H^{-2}X_i$ for $2\le i\le n+1$. Bounded generation and Theorem~\ref{bottomsplit} give $U_i\in\M$. Since $H^{-2}jM=H^{-1}jM=0$, Lemma~\ref{indlemm} gives an exact sequence
$$ 0\longrightarrow N\xrightarrow{H^{-2}h} U_2\longrightarrow U_3\longrightarrow\cdots\longrightarrow U_{n+1}\longrightarrow0. $$
Let $C$ be the cokernel of its first monomorphism. If $n=2$ then $C=U_3$, so $\Ext^1_\A(C,N)=0$. If $n>2$, cut the coresolution $0\to C\to U_3\to\cdots\to U_{n+1}\to0$ at its images. Rigidity gives $\Ext^i_\A(U_j,N)=0$ for $1\le i<n$. The connecting maps therefore give successive injections from $\Ext^1_\A(C,N)$ into $\Ext^{n-1}_\A(U_{n+1},N)=0$. Thus $H^{-2}h$ has a retraction $r\colon U_2\to N$.

The splitting of $X_2$ gives a projection $p\colon X_2\to\Sigma^2jU_2$ with $H^{-2}p=1_{U_2}$, after identifying its summand with $U_2$. The retraction $r$ gives a left inverse to $h$ in the following diagram.
$$
\begin{tikzcd}[column sep=large,row sep=normal]
\Sigma^2jN\arrow[r,"h"]\arrow[d,equal] & X_2\arrow[d,"p"]\\
 \Sigma^2jN & \Sigma^2jU_2\arrow[l,"\Sigma^2j(r)"']
\end{tikzcd}
$$
Indeed $H^{-2}$ sends the composite around the three arrows to $r(H^{-2}h)=1_N$ and is faithful on endomorphisms of $\Sigma^2jN$. Thus the square commutes. Composing $ha=0$ with the left inverse $(\Sigma^2j(r))p$ gives $a=0$. Thus $\Fc(jM,\Sigma^2jN)=0$ for all $M,N\in\M$. Theorem~\ref{bootstrap} identifies this group with $\Ext^{2n}_\A(M,N)$ and gives vanishing in degrees $n<t<2n$. Proposition~\ref{windowtest} gives $\operatorname{hd}\A\le n$.
\end{proof}

\begin{corollary}\label{twooutside}
Suppose $n\ge2$ and $j\colon \M\to\Fc$ satisfies (1) and (2) of Definition~\ref{primary}. Let $q\ge2$. For any nonzero $a\colon jM\to\Sigma^qjN$, every angle beginning with $a$ has at least two of its remaining $n$ objects outside $\langle j\M\rangle_n$. For $n=2$ this holds for both remaining objects. If $\operatorname{hd}\A_\M>n$, such a morphism exists already for $q=2$.
\end{corollary}
\begin{proof}
If all terms belonged to the generated subcategory, Theorem~\ref{bottomsplit} would apply to each of them. The $H^{-q}$ sequence then has zero endpoints since $H^{-q}jM=H^{1-q}jM=0$. The retraction argument of Theorem~\ref{interior} would give $a=0$. If exactly one term lay outside the generated subcategory, its defining closure under passage to the remaining term of an $(n+2)$-angle would put that term inside as well. Finally Theorem~\ref{bootstrap} supplies the $n\Z$ vanishing. Proposition~\ref{windowtest} and $\operatorname{hd}\A_\M>n$ now give $\Ext^{2n}_{\A_\M}(M,N)\ne0$ for some $M,N\in\M$, and Theorem~\ref{bootstrap} realizes a nonzero class by such an $a$.
\end{proof}

\begin{corollary}\label{intrinsiccriteria}
Let $\M$ be $n$-abelian with $n\ge2$. A bounded $n$-derived category of $\M$ exists if and only if $\M$ is $n\Z$-abelian and $\nExt^{2}_\M(-,-)=0$.
Any two bounded targets are equivalent over $\M$ as additive categories with suspension. Every bounded target is idempotent complete.
\end{corollary}
\begin{proof}
Suppose first that a bounded target exists. Theorem~\ref{bootstrap} gives the $n\Z$-abelian condition and identifies $\nExt^2_\M$ with $\Ext^{2n}_{\A_\M}$ on $\M$. The latter vanishes by Theorem~\ref{interior}. Conversely, suppose that $\M$ is $n\Z$-abelian and $\nExt^2_\M=0$. Ebrahimi and Nasr-Isfahani \cite[Theorems~4.3 and~5.1 and Corollary~5.3]{EN} give vanishing in degrees $n<t<2n$ and identify $\Ext^{2n}_{\A_\M}$ on $\M$ with $\nExt^2_\M$. The vanishing required by Proposition~\ref{windowtest} therefore holds in every degree $n<t\le2n$. This gives $\operatorname{hd}\A_\M\le n$, so Theorem~\ref{interior} supplies the bounded target. For each bounded target its idempotent completion is also a bounded target by Proposition~\ref{completion}. Theorem~\ref{bottomsplit} expresses every object of the completion as a sum of suspensions of original stalks, so the inclusion is essentially surjective. Finally, Theorems~\ref{bootstrap} and~\ref{interior} give
$$
 \Fc(\Sigma^a jM,\Sigma^b jN)\simeq
 \begin{cases}
 \M(M,N) & b=a,\\
 \nExt^{1}_{\M}(M,N) & b=a+1,\\
 0 & \text{otherwise}.
 \end{cases}
$$
Composition is given by ordinary composition and the two functorial actions on extensions. Two maps each raising the suspension degree by one have zero composite. These identifications give a fully faithful functor between the additive categories of finite sums of shifted stalks in the two targets, by applying them to the matrix entries. The functor fixes the given stalks and commutes with their suspension. Theorem~\ref{bottomsplit} makes it essentially surjective.
\end{proof}

\subsection{Consequences for modules and torsion classes}
For the applications to modules, we describe the cohomology functors for an algebra $\Lambda$ of finite dimension over a field $k$. Let $n\ge2$, let $\M\subseteq\operatorname{mod}\Lambda$ be an $n$-cluster tilting subcategory of right modules of finite dimension, and let $(\Fc,j)$ be a bounded $n$-derived category of $\M$. Put
$$ H^q_\Lambda X=\Fc(j\Lambda,\Sigma^qX) \hspace{2mm}(X\in\Fc,\ q\in\Z). $$
Precomposition with left multiplication on $\Lambda_\Lambda$ gives $H^q_\Lambda X$ its right $\Lambda$-action. This construction uses only the additive structure of $\Fc$. For $N\in\M$ full faithfulness gives $H^0_\Lambda jN=N$. For $q>0$ Theorem~\ref{bootstrap} and projectivity of $\Lambda$ give $H^q_\Lambda jN=0$, and for $q<0$ this is the negative vanishing in Definition~\ref{primary}.

\begin{lemma}\label{evaluation}
For each $X\in\Fc$, the modules $H^q_\Lambda X$ have finite dimension and vanish for all but finitely many $q$. For an ordinary projective $P$ and an ordinary injective $I$, evaluation gives natural isomorphisms
$$
\begin{aligned}
 \Fc(jP,X)&\simeq\Hom_\Lambda(P,H^0_\Lambda X),\\
 \Fc(X,jI)&\simeq\Hom_\Lambda(H^0_\Lambda X,I).
\end{aligned}
$$
\end{lemma}
\begin{proof}
Theorem~\ref{bottomsplit} writes $X$ as a finite sum of suspended stalks. The preceding computation of $H^q_\Lambda$ on a stalk proves both assertions about its values. The natural comparison for projectives is the identity at $P=\Lambda$ under $\Hom_\Lambda(\Lambda,H^0_\Lambda X)=H^0_\Lambda X$. It extends to finite sums and summands of $\Lambda$, which exhaust the projectives.

For the second comparison apply $H^0_\Lambda$ to a morphism $X\to jI$. By the same decomposition it suffices to check $X=\Sigma^rjN$. If $r=0$, full faithfulness identifies the comparison with the identity on $\Hom_\Lambda(N,I)$. If $r\ne0$, the right side vanishes. The left side vanishes for $r>0$ by negative vanishing. For $r<0$ Theorem~\ref{bootstrap} identifies it with $\Ext^{-rn}_\Lambda(N,I)=0$ by injectivity of $I$. Adding these comparisons proves the assertion for $X$.
\end{proof}

Let $\mathcal W$ be the full subcategory of $\operatorname{mod}\Lambda$ consisting of the modules $U$ satisfying the two vanishing conditions
$$
\begin{aligned}
 \Ext^i_\Lambda(N,U)&=0
      &&(1\le i<n,\ N\in\M,\ \operatorname{pd}_\Lambda N\le n),\\
 \Ext^i_\Lambda(U,N)&=0
      &&(1\le i<n,\ N\in\M,\ \operatorname{id}_\Lambda N\le n).
\end{aligned}
$$
Rigidity gives $\M\subseteq\mathcal W$.
\begin{theorem}[Cohomology and splitting]\label{formality}
For every $X\in\Fc$ and $q\in\Z$ one has $H^q_\Lambda X\in\mathcal W$.
The functors $H^q_\Lambda$ jointly detect isomorphisms. An object $X$ is a finite direct sum of shifts of objects of $j\M$ if and only if $H^q_\Lambda X\in\M$ for every $q$. In that case there is an isomorphism
$$
 \bigoplus_q \Sigma^{-q}j(H^q_\Lambda X)\xrightarrow{\ \sim\ }X .
$$
If $\mathcal W=\M$, every object splits in this way. The underlying additive category with suspension is then equivalent over $\M$ to
$\add\{M[qn]\mid M\in\M,\ q\in\Z\}\subseteq\Db(\operatorname{mod}\Lambda)$ with shift $[n]$.
\end{theorem}
\begin{proof}
Apply Theorem~\ref{bottomsplit}, whose proof works directly in the abelian envelope. Write an object as $X\simeq\bigoplus_q\Sigma^{-q}jN_q$, with $N_q\in\M$ and with only finitely many nonzero terms. The computation on stalks gives $H^q_\Lambda X\simeq N_q$. This identifies the coefficients in the displayed decomposition, proves the splitting criterion and gives $H^q_\Lambda X\in\M\subseteq\mathcal W$.

For a map $f\colon X\to Y$, choose such decompositions and order their summands by $q$, adjoining zero summands for missing indices. A matrix entry from $\Sigma^{-q}jN_q$ to $\Sigma^{-r}jN'_r$ vanishes when $q<r$, by negative vanishing. The diagonal entries are the $H^q_\Lambda(f)$ under the preceding identifications. If these entries are invertible, the finite triangular matrix is invertible by back substitution. This proves joint detection.

Theorem~\ref{bootstrap} identifies all morphisms between shifted stalks with their derived morphisms in $D^b(\operatorname{mod}\Lambda)$, compatibly with shifted composition. Extending to matrices gives a fully faithful additive functor commuting with suspension. Its image consists of finite sums of the indicated shifts and is closed under summands. Le and Chen \cite[Corollary~B]{LC} give the Krull--Schmidt property for this bounded derived category. Each shift of an indecomposable module has a local endomorphism ring. Thus each summand of a finite sum of the indicated shifts is again a sum of such shifts.
\end{proof}

\begin{remark}
For a fully faithful $j$ satisfying (1) and (2) of Definition~\ref{primary}, Lemma~\ref{evaluation} and Theorem~\ref{formality} apply on $\langle j\M\rangle_n$. The closure arguments and the splitting in Theorem~\ref{bottomsplit} take place on this subcategory.
\end{remark}

\begin{corollary}\label{positiveformal}
If $\operatorname{gl.dim}\Lambda\le n$, every object of every bounded $n$-derived category is a finite direct sum of shifts of objects of $j\M$.
\end{corollary}
\begin{proof}
Every $N\in\M$ is a test object for the first condition defining $\mathcal W$. The cluster tilting equality gives $\mathcal W=\M$.
\end{proof}
We next give a criterion for detecting terms outside $\langle j\M\rangle_n$ in a completion of a morphism of stalks. For this purpose, let $n\ge1$, let $\M$ be an $n$-cluster tilting subcategory of an abelian category $\A$, and let $j\colon \M\to\Fc$ be fully faithful and satisfy (1) and (2) of Definition~\ref{primary}. Denote by $\mathcal S$ the retracts in $\Fc$ of finite direct sums of the objects $\Sigma^t jN$ with $N\in\M$ and $t\in\Z$.

\begin{theorem}\label{syzygyangle}
Let $E\xrightarrow{p}K\xrightarrow{u}P$ lie in $\M$, with $p$ epic and $u$ monic in $\A$. Complete $j(up)$ to any distinguished angle and write $jP\xrightarrow{h}X_2$ for the next arrow. For each $T\in\M$ there is a natural injection
$$
 \frac{\M(T,K)}{p\M(T,E)}
 \lhook\joinrel\longrightarrow\Fc(jT,X_2),
 \hspace{2mm} [a]\longmapsto h\,j(ua).
$$
In particular $h\,j(u)=0$ if and only if $p$ splits. If $p$ does not split and $\Fc(jP,\Sigma^t jN)=0$ for all $N\in\M$ and $t\ne0$, every map from $X_2$ to a suspended stalk kills the nonzero map $h\,j(u)$, hence $X_2\notin\mathcal S$. The vanishing holds in particular for $P$ projective in $\A$. If $p$ splits, there is a completion with all terms in $\mathcal S$.
\end{theorem}
\begin{proof}
Apply $\Fc(jT,-)$ to the angle. Exactness at $\Fc(jT,jP)$ gives $h\,j(ua)=0$ precisely when $j(ua)=j(up)b$ for some $b\colon jT\to jE$. Full faithfulness and monicity of $u$ say precisely that $a$ factors through $p$. This proves the injection and its naturality. Taking $T=K$ and $a=1_K$ gives the splitting criterion.

Given $w\colon X_2\to\Sigma^t jN$, the assumed vanishing gives $wh=0$ for $t\ne0$. For $t=0$, $wh$ is a map of stalks and $wh\,j(up)=0$, so epicity of $p$ gives $wh\,j(u)=0$. If $X_2$ were a retract of a finite sum of suspended stalks, each component of its split inclusion into that sum would annihilate $h\,j(u)$. The split inclusion would then annihilate $h\,j(u)$ itself, contrary to $h\,j(u)\ne0$. For projective $P$, negative vanishing follows from (1), and a positive map is effaced by an epimorphism onto $P$, which splits. Finally, a monomorphism $u$ in $\M$ extends to an $n$-exact sequence. If $p$ splits, take the direct sum of its angle with a rotated trivial angle beginning $j(\Ker p)\to0$.
\end{proof}

\begin{corollary}\label{splitexist}
For $n\ge1$, the following are equivalent.
\begin{enumerate}
\item The homological dimension of $\A$ is at most $n$.
\item There is a bounded $n$-derived category of $\M$ in which every object is a finite direct sum of suspensions of stalks.
\end{enumerate}

\end{corollary}
\begin{proof}
For $n\ge2$ sufficiency follows from Theorem~\ref{exists}, and necessity follows from Theorem~\ref{interior}. For $n=1$ the hereditary case follows by splitting the truncation triangles. Conversely, assume (2).
When $n=1$, Theorem~\ref{classical} identifies $j\A$ with the heart of a bounded $t$-structure. Each $a\colon jA\to\Sigma^2 jB$ occurs in a triangle $\Sigma jB\to X\to jA\xrightarrow{a}\Sigma^2 jB$. This is the truncation triangle of $X$ in degrees $-1,0$. Under (2) $X$ is a finite direct sum of shifted heart objects, so its truncation triangle splits and $a=0$. Theorem~\ref{bootstrap} gives $\Ext^2_\A(-,-)=0$ and hence (1).
\end{proof}

\begin{corollary}\label{Wexist}
Let $n\ge2$ and let $\M\subseteq\operatorname{mod}\Lambda$ be $n$-cluster tilting for an algebra $\Lambda$ of finite dimension over a field. Suppose $j$ satisfies (1) and (2) of Definition~\ref{primary}. If $M\in\M$ has projective dimension greater than $n$, take the differential $d_n\colon P_n\to P_{n-1}$ in a projective resolution of $M$. In any completion
$$jP_n\longrightarrow jP_{n-1}\xrightarrow{h}X_2\longrightarrow\cdots,$$
the map $H^0_\Lambda(h)$ represents a nonzero class in $\Ext^{n-1}_\Lambda(M,H^0_\Lambda X_2)$, where $H^0_\Lambda X_2=\Fc(j\Lambda,X_2)$. Here the Ext group is computed in all right modules if $H^0_\Lambda X_2$ has infinite dimension. The object $X_2$ lies outside $\langle j\M\rangle_n$.
\end{corollary}
\begin{proof}
Take a projective resolution of $M$. Let $K$ be the image of its differential $P_n\to P_{n-1}$, the $n$th syzygy of $M$, and write $u\colon K\hookrightarrow P_{n-1}$ for the inclusion. Dimension shift and the vanishing in degrees $n+i$ from Theorem~\ref{bootstrap} give $\Ext^i_\Lambda(K,\M)=0$ for $1\le i<n$, so $K\in\M$. The epimorphism $P_n\to K$ in the chosen resolution cannot split. A splitting would make its image $K$ projective, and the part of the resolution from $K$ to $M$ would give $\operatorname{pd}_\Lambda M\le n$. Write $d_i\colon P_i\to P_{i-1}$ for the differentials. Complete $j(d_n)$ to an angle and write $h\colon jP_{n-1}\to X_2$ for the next arrow. The map
$$
 \bar h=H^0_\Lambda(h)\colon P_{n-1}\to H^0_\Lambda X_2
$$
annihilates $d_n$, and hence is a cocycle in degree $n-1$. If it were a coboundary, we would have $\bar h=t d_{n-1}$ for some $t\colon P_{n-2}\to H^0_\Lambda X_2$. Projective evaluation, valid for every $X_2$ by taking finite sums and summands of $\Lambda$, lifts $t$ to $w\colon jP_{n-2}\to X_2$, and the same evaluation isomorphism at $P_{n-1}$ gives $h=w j(d_{n-1})$. This implies $h j(u)=0$, contrary to Theorem~\ref{syzygyangle}. Thus the class of $\bar h$ is nonzero. If $X_2$ belonged to $\langle j\M\rangle_n$, it would be a finite sum of suspended stalks by Theorem~\ref{bottomsplit}. Its zeroth cohomology would belong to $\M$, and $n$-rigidity would give $\Ext^{n-1}_\Lambda(M,H^0_\Lambda X_2)=0$.
\end{proof}

The dimension bound can also be tested inside $\M$ by applying an extension functor in degree $n$ and examining the last terms of the resulting sequence. The following version keeps the first variable fixed.

\begin{theorem}\label{tailtest}
Let $n\ge1$, let $\M$ be an $n$-cluster tilting subcategory of an
abelian category $\A$, and fix $T\in\M$. Put
$F_T=\nExt^{1}_\M(T,-)$. The following are equivalent.
\begin{enumerate}
\item $\Ext^{n+1}_\A(T,Y)=0$ for every $Y\in\A$.
\item For every $n$-exact sequence $M_0\to M_1\to\cdots\to M_{n+1}$,
the sequence
$$
 F_T(M_1)\longrightarrow F_T(M_2)\longrightarrow\cdots
 \longrightarrow F_T(M_{n+1})\longrightarrow0
$$
is exact at $F_T(M_2),\cdots,F_T(M_{n+1})$.
\end{enumerate}
For $n\ge2$, a bounded $n$-derived category of $\M$ exists if and only
if {\rm(2)} holds for every $T\in\M$. Equivalently, the dual test
with $\nExt^{1}_\M(-,T)$ holds for every $T\in\M$.
\end{theorem}
\begin{proof}
Ebrahimi and Nasr-Isfahani \cite[Theorem~4.2]{EN} identify Yoneda classes of $n$-exact sequences with ambient extensions between objects of $\M$, functorially in the endpoints. Thus $F_T$ is the restriction of $F=\Ext^n_\A(T,-)$ to $\M$. Decompose the given sequence into short exact sequences
$$
 0\longrightarrow Z_{j-1}\longrightarrow M_j
 \longrightarrow Z_j\longrightarrow0\hspace{2mm}(1\le j\le n),
 \hspace{2mm} Z_0=M_0,\hspace{2mm} Z_n=M_{n+1}.
$$
For $1\le j<n$, the map $F(Z_j)\to F(M_{j+1})$ is injective.
Its kernel is an image of $\Ext^{n-1}_\A(T,Z_{j+1})$. To see that this group vanishes, start with $Z_n=M_{n+1}$, for which $\Ext^j_\A(T,Z_n)=0$. For $j+2\le k\le n$ the connecting map from $\Ext^{n+j-k}_\A(T,Z_k)$ to $\Ext^{n+j-k+1}_\A(T,Z_{k-1})$ is surjective, since $\Ext^{n+j-k+1}_\A(T,M_k)=0$ by rigidity. Composing these maps gives the desired vanishing at $Z_{j+1}$. When $j=n-1$ there are no intervening maps. Under {\rm(1)} all the
maps $F(M_j)\to F(Z_j)$ are surjective by the long exact sequences.
Together with these injections, exactness at each internal
$F(M_j)$ for $2\le j\le n$ follows from the long exact sequence
of $0\to Z_{j-1}\to M_j\to Z_j\to0$.
The map $F(M_n)\to F(Z_n)$ is surjective as well. This proves
{\rm(2)}, including $n=1$, when only the surjectivity is required.

Conversely, assume {\rm(2)}. We prove
$\Ext^{n+r}_\A(T,M)=0$ for all $M\in\M$ in succession for
$1\le r\le n$. For a class $\alpha\in\Ext^{n+r}_\A(T,M_0)$,
choose a monomorphism $M_0\to M_1$ in $\M$ killing it, by
embedding the second object of a Yoneda representative into an object of
$\M$. Complete the monomorphism to an $n$-exact sequence and use
the notation above. The first connecting map lifts $\alpha$ to
$\Ext^{n+r-1}_\A(T,Z_1)$. Successive connecting maps lift this class
further to $\beta\in F(Z_r)$, since the intervening groups
$\Ext^{n+i}_\A(T,M_j)$ vanish for $1\le i<r$ by induction.
If $r<n$, the image of $\beta$ in $F(M_{r+1})$ is killed by
the next differential. Condition {\rm(2)} at $F(M_{r+1})$ and the
injection $F(Z_r)\to F(M_{r+1})$ proved above show that $\beta$
comes from $F(M_r)$. If $r=n$, the same conclusion is the terminal
surjectivity in {\rm(2)}. The connecting image of $\beta$ is zero,
and hence $\alpha=0$.

Finally resolve any $Y\in\A$ by objects of $\M$ in length at most
$n-1$ using the successive right approximations of
Proposition~\ref{windowtest}. The vanishings just proved give
successive injections from $\Ext^{n+1}_\A(T,Y)$ into
the zero group $\Ext^{2n}_\A(T,K)$ for the last term $K\in\M$. For $n=1$ we already have $\M=\A$. This proves {\rm(1)}.
If {\rm(2)} holds for all $T\in\M$, then the extension window in
Proposition~\ref{windowtest} vanishes, which is equivalent to
$\operatorname{hd}\A\le n$. For $n\ge2$ apply Theorem~\ref{interior}.
Passing to $\A^{\mathrm{op}}$ gives the dual criterion.
\end{proof}

\begin{corollary}\label{onecover}
Let $\Lambda$ be an algebra of finite dimension over a field and let $n\ge2$. Suppose that $\M=\add G$ is $n\Z$-cluster tilting in $\operatorname{mod}\Lambda$. Let $p\colon P\twoheadrightarrow G$ be any epimorphism with $P$ projective in $\operatorname{mod}\Lambda$. Then $\M$ has a bounded $n$-derived category if and only if
$$
 \Ext^n_\Lambda(G,P)\xrightarrow{\,p_*\,}\Ext^n_\Lambda(G,G)
$$
is surjective.
\end{corollary}
\begin{proof}
The long exact sequence of Ebrahimi and Nasr-Isfahani \cite[Theorem~5.1]{EN} gives exactness at the interior terms in Theorem~\ref{tailtest}(2). It remains to test surjectivity at the last term for every epimorphism $E\to N$ in $\M$ and every $T\in\M$. Necessity follows by taking $T=N=G$ and the indicated epimorphism $p$, since projectives belong to $\M$. Conversely, assume $p_*$ surjective. By additivity $\Ext^n_\Lambda(T,P^a)\to\Ext^n_\Lambda(T,G^a)$ is surjective for all $T\in\add G$ and positive integers $a$. Write $N$ as a summand of $G^a$. Lift its split projection composed with $p^a\colon P^a\to G^a$ to a map $P^a\to E$ by projectivity. It follows that any class in $\Ext^n_\Lambda(T,N)$, first included into $\Ext^n_\Lambda(T,G^a)$, lifts through $\Ext^n_\Lambda(T,E)$. Now apply Theorem~\ref{tailtest}.
\end{proof}

The splitting of Theorem~\ref{bottomsplit} also determines which aisles can lie between two consecutive suspension degrees. We use the definitions of J{\o}rgensen \cite[Definition~0.1 and Section~7]{JorgensenTorsion}.
For a full subcategory $\mathcal U$, a sequence
$V^1\to\cdots\to V^n$ is $\mathcal U$-exact if applying
$\Hom(U,-)$ and adjoining zeros at both ends gives an exact sequence
for every $U\in\mathcal U$. A torsion class in $\M$ is a full
subcategory $\mathcal U$ such that each $M\in\M$ has an $n$-exact
sequence $U\to M\to V^1\to\cdots\to V^n$ with $U\in\mathcal U$
and $\mathcal U$-exact tail. J{\o}rgensen \cite[Lemma~1.7(iii)]{JorgensenTorsion} proves that such a class is closed under finite sums and summands. In an $(n+2)$-angulated category a torsion class
$\mathcal X$ is required to be closed under finite sums and summands,
and each object $C$ must occur in an angle
$$
 X\xrightarrow{f}C\longrightarrow Y^1\longrightarrow\cdots
 \longrightarrow Y^n\longrightarrow\Sigma X
$$
with $X\in\mathcal X$ and $\mathcal X$-exact tail
$Y^1\to\cdots\to Y^n$. An aisle is a torsion class with
$\Sigma\mathcal X\subseteq\mathcal X$. All these subcategories are
taken closed under isomorphisms.

\begin{theorem}\label{intermediateaisles}
Let $n\ge2$ and let $(\Fc,j)$ be a bounded $n$-derived category of
$\M$. For $s=0,1$ put
$\Fc_{\ge s}=\add\{\Sigma^qjM\mid M\in\M,\ q\ge s\}$.
There is an order isomorphism from the torsion classes in $\M$ to
the aisles $\mathcal X$ of $\Fc$ with
$\Fc_{\ge1}\subseteq\mathcal X\subseteq\Fc_{\ge0}$. The mutually
inverse maps are
$$
 \mathcal U\longmapsto\add(j\mathcal U\cup\Fc_{\ge1}),
 \hspace{2mm}
 \mathcal X\longmapsto\{M\in\M\mid jM\in\mathcal X\}.
$$
\end{theorem}
\begin{proof}
The criterion of J{\o}rgensen \cite[Lemma~1.7(ii)]{JorgensenTorsion} says that the tail of the displayed angle is $\mathcal X$-exact precisely when $\Fc(W,f)$ is surjective and the connecting morphism induces the zero map $\Fc(W,Y^n)\to\Fc(W,\Sigma X)$ for every $W\in\mathcal X$. By exactness at $\Fc(W,\Sigma X)$ the latter condition is equivalent to injectivity of $\Fc(W,\Sigma f)$.

Suppose $\mathcal U$ is a torsion class and put
$\mathcal X=\add(j\mathcal U\cup\Fc_{\ge1})$. This subcategory is
closed under $\Sigma$. For an unshifted stalk, the image of a torsion
sequence in $\M$ gives the required angle. Its tail is exact against
$j\mathcal U$ by full faithfulness and vanishes against positive
suspensions of stalks by negative vanishing. For $C=\Sigma^qjM$ with
$q\ge1$ take the trivial angle beginning $1_C$. For $q<0$ use the
rotation of a trivial angle beginning $0\to C$. Its tail is exact
against $\mathcal X$ since $\Fc(\mathcal X,C)=0$. Finite sums give
the required angles for every object by Theorem~\ref{bottomsplit}.
Thus $\mathcal X$ is an aisle.

Conversely let $\mathcal X$ be intermediate and set
$\mathcal U=j^{-1}\mathcal X$. Given $M\in\M$, take its torsion angle
beginning $f\colon X\to jM$. Write $X=jU\oplus X_+$ with $U\in\mathcal U$
and $X_+\in\Fc_{\ge1}$. Such a decomposition follows from
Theorem~\ref{bottomsplit}, since cohomology in the degrees excluded by
$\Fc_{\ge0}$ vanishes also on its summands. Negative vanishing gives
$f|_{X_+}=0$. Since $\Sigma X_+\in\mathcal X$, injectivity of
$\Fc(\Sigma X_+,\Sigma f)$ forces the suspended inclusion of $X_+$ in $X$ to vanish. This inclusion has a retraction, so $1_{X_+}=0$. Write $f=ju$.
Taking $W=\Sigma jT\in\mathcal X$ in the same injectivity assertion
shows $\M(T,u)$ is injective for every $T\in\M$. Thus $u\colon U\to M$ is
monic. Complete it to an $n$-exact sequence in $\M$. The associated
angle starts with $f$ and hence satisfies the same two conditions on
$\Fc(W,f)$ and $\Fc(W,\Sigma f)$. Its restriction to $W\in j\mathcal U$
gives a $\mathcal U$-exact tail in $\M$. This proves that $\mathcal U$ is
a torsion class.

For an intermediate $\mathcal X$, taking the summands of each of its
objects gives $\mathcal X=\add(j\mathcal U\cup\Fc_{\ge1})$.
Conversely $H^0$ sends the latter subcategory into $\mathcal U$ since
$\mathcal U$ is closed under sums and summands and $H^0(\Fc_{\ge1})=0$.
The indicated operations are therefore inverse, and they preserve
inclusions.
\end{proof}

J{\o}rgensen \cite[Theorem~7.5]{JorgensenTorsion} proves this correspondence for $n$-representation-finite algebras. In his indexing $\Fc_{\ge0}=\mathcal C^{\le0}(\Lambda)$ and $\Fc_{\ge1}=\mathcal C^{\le-n}(\Lambda)$.

For $n=1$, let $\Fc^{\le0}$ be the aisle of the bounded $t$-structure with heart $j\M$ from Theorem~\ref{classical}. The classical correspondence induced by tilting at a torsion pair in the sense of Happel, Reiten and Smal{\o} \cite[Chapter~I, Section~2]{HRS} sends a torsion class $\mathcal U$ to
$$
 \{X\in\Fc^{\le0}\mid H^0(X)\in j\mathcal U\}.
$$
Here $H^0$ is the cohomology functor of this $t$-structure and the intermediate aisles lie between $\Fc^{\le-1}$ and $\Fc^{\le0}$. In particular it applies to $D^b(\A)$ for every abelian category $\A$. When the heart is hereditary, splitting the truncation triangles gives the same additive formula as in Theorem~\ref{intermediateaisles}.

\section{An obstruction to bounded generation}\label{sec:line}

Let $k$ be a field and let $n,r\geq2$. Let $Q$ have vertices $0,\cdots,rn$
and arrows $i\to i+1$, and put $\Lambda=kQ/J^2$, where $J$ is the arrow
ideal. We take right $\Lambda$-modules to be diagrams oriented as $Q$.
Write $L_i$ for the simple at $i$ and $B_i$ for the module supported on
$i\to i+1$ with arrow $k\xrightarrow{1}k$. The indecomposable
projectives are $P_i=B_i$ for $0\leq i<rn$ and $P_{rn}=L_{rn}$.
For $1\leq i<rn$ let $d_i\colon B_i\to B_{i-1}$ be the composite of the quotient
$B_i\twoheadrightarrow L_i$ with the inclusion $L_i\hookrightarrow B_{i-1}$.
Put
$$
 \M=\add\left(\bigoplus_{a=0}^{r}L_{an}\ \oplus\
                    \bigoplus_{i=0}^{rn-1}B_i\right).
$$

\begin{theorem}\label{line}
The subcategory $\M$ is $n\mathbb Z$-cluster tilting in
$\operatorname{mod}\Lambda$ and $\operatorname{gl.dim}\Lambda=rn$.
The $n$-abelian category $\M$ has no bounded $n$-derived category.
\end{theorem}
\begin{proof}
Vaso \cite[Theorem~C, Theorem~4.7]{VasoLine} proves that for a line with $m$ vertices
an $n\mathbb Z$-cluster tilting subcategory exists precisely when $n$ divides $m-1$.
Here $m=rn+1$, and Herschend, Kvamme and Vaso
\cite[Proposition~4.2(a)]{HKV} identify its indecomposables as the summands
in the definition of $\M$. For $i<rn$ the simple $L_i$ has
projective cover $B_i$ with kernel $L_{i+1}$. Accordingly
$\operatorname{pd}L_i=rn-i$, $\operatorname{id}L_i=i$ by duality, and
$$
 \Ext^t_\Lambda(L_i,L_j)=
 \begin{cases} k,&j=i+t,\\0,&j\ne i+t,\end{cases}
 \hspace{2mm} t>0.
$$
Indeed, after applying $\Hom_\Lambda(-,L_j)$ to the minimal projective
resolution of $L_i$, its only possible nonzero term is
$\Hom_\Lambda(P_j,L_j)=k$ in degree $j-i$. This gives the asserted
global dimension.

In the resolution of $L_0$ the $n$th differential is $d_n$. For any
realization $j$ satisfying Definition~\ref{primary}(1) and (2),
Corollary~\ref{Wexist} therefore puts the third term $X_2$ of every
completion of $j(d_n)$ outside $\langle j\M\rangle_n$.
In particular $j$ cannot satisfy Definition~\ref{primary}(3).
The two cohomological tests giving the obstruction can also be read
off from the displayed Ext groups. Since $\operatorname{id}L_n=n$,
every $W\in\mathcal W$ in Theorem~\ref{formality} satisfies
$\Ext^1_\Lambda(W,L_n)=0$. Thus $L_{n-1}$ cannot be a summand of $W$.
Among the indecomposable modules, the only one on which
$\Ext^{n-1}_\Lambda(L_0,-)$ is nonzero is $L_{n-1}$. Indeed, the
displayed formula covers the simple modules, and all the $B_i$ are
injective. Thus $\Ext^{n-1}_\Lambda(L_0,W)=0$.
In a bounded target Theorem~\ref{formality} would give
$H^0_\Lambda X_2\in\mathcal W$, whereas Corollary~\ref{Wexist}
gives $\Ext^{n-1}_\Lambda(L_0,H^0_\Lambda X_2)\ne0$.
\end{proof}

When $r=2$, the module $L_n$ has both projective and injective dimension $n$.
For $1\le t<n$ one has
$\Ext^t_\Lambda(L_{n-t},L_n)=k=\Ext^t_\Lambda(L_n,L_{n+t})$.
The two conditions defining $\mathcal W$ therefore exclude all $L_i$ with
$n\nmid i$, and $\mathcal W=\M$. When $r\geq3$, the only
nonprojective simple in $\M$ of projective dimension at most $n$ is
$L_{(r-1)n}$, and the only noninjective simple in $\M$ of injective
dimension at most $n$ is $L_n$. Since $n<n+1<(r-1)n$, the formula
above gives $\Ext^t_\Lambda(L_{(r-1)n},L_{n+1})=0=
\Ext^t_\Lambda(L_{n+1},L_n)$ for $1\le t<n$.
Consequently $L_{n+1}\in\mathcal W\setminus\M$.

Jasso and K\"ulshammer \cite[Proposition, p.~2]{JK} proved that for
$n=r=2$ no $2$-cluster tilting subcategory of
$\Db(\operatorname{mod}\Lambda)$ containing $\M$ can be closed
under both $[2]$ and $[-2]$. They also show that
$\add\{M[2s]\mid M\in\M,\ s\in\Z\}$ admits no $(n+2)$-angulated
structure with suspension $[2]$ in this case. Over an algebraically
closed field, Haugland, Jacobsen and Schroll
\cite[Theorems~4.10 and~4.11]{HJSgentle} exclude an $n$-cluster
tilting subcategory of this derived category closed under $[n]$ for every
$r\geq2$. Their classification applies because $\Lambda$ is gentle.
It requires derived type $A_s$ with $s=n+1$. A derived equivalence
preserves the rank of the Grothendieck group, and here the $rn+1$
simple modules form a basis, giving $s=rn+1$.
J{\o}rgensen \cite[Question~7.4]{Jorgensen} asks whether the Yoneda
extensions and the two long exact sequences of an $n$-abelian category
can be realized in an $(n+2)$-angulated category. His four requirements
allow a target larger than $\langle j\M\rangle_n$. We now construct
such a target for the family in Theorem~\ref{line}.

Put $N=n+r+1$ and $D=\{1,\cdots,n\}$. We use the higher Auslander
algebra $B=A_{r+1}^{n-1}$ of Herschend and J{\o}rgensen
\cite[Definition~2.12 and Theorem~2.14]{HJ}. In their presentation,
$B$ is the opposite of the bound quiver algebra whose vertices are
the increasing $n$-tuples in $\{1,\cdots,N-1\}$. An arrow increases
one coordinate by $1$ when the result is again a vertex. The two paths
that increase two distinct coordinates in opposite orders are equal,
with a missing path understood as zero. For an increasing
$(n+1)$-tuple $x=(x_0,\cdots,x_n)$ in $\{1,\cdots,N\}$ let $M_x$
be the $B$-module supported at the vertices $v$ such that
$x_i\leq v_i<x_{i+1}$ for $0\leq i<n$. Its values there are $k$
and its maps between nonzero values are identities. We identify $x$
with its underlying subset, and set
$$
 \mathcal U_{r+1,n}
   =\add\{M_x[sn]\mid |x|=n+1,\ x\subseteq\{1,\cdots,N\},\
                        s\in\mathbb Z\}
      \ \subseteq\ \Db(\operatorname{mod}B).
$$
By Iyama \cite[Theorem~1.21]{Iyama} this is an $n$-cluster tilting
subcategory. It carries the standard $(n+2)$-angulated structure of
Geiss, Keller and Oppermann \cite[Theorem~1]{GKO} with suspension
$\Sigma=[n]$. Its indecomposables are the displayed shifts. Oppermann and Thomas
\cite[Theorem~3.6]{OT} computed the morphism and extension spaces.
In the notation of Herschend and J{\o}rgensen
\cite[Theorem~2.16]{HJ}, their formulas are
$$
\begin{aligned}
 \Hom_B(M_x,M_y)\ne0
   &\iff x_0\le y_0<x_1\le y_1<\cdots<x_n\le y_n,\\
 \Ext^n_B(M_y,M_x)\ne0
   &\iff x_0<y_0\le x_1<y_1\le\cdots\le x_n<y_n .
\end{aligned}
$$
In either case the space has dimension one over $k$. Between two such modules
all other derived degrees vanish by $n$-rigidity and
$\operatorname{gl.dim}B=n$. Below we also write $x$ for $M_x$ when
displaying objects and maps. For a set $H$ of size
$n+2$ we call the tuples $H\setminus\{h\}$, $h\in H$, its \emph{faces}.
Order them by deleting the largest entry first and the smallest last.
Herschend and J{\o}rgensen \cite[Proposition~2.9 and Corollary~2.19]{HJ} give an exact
sequence of modules in precisely this order. Its terms lie in the
$n$-cluster tilting subcategory, so it is $n$-exact.

\begin{theorem}\label{larger}\label{sub:typeA}
There is a fully faithful additive functor $j\colon \M\to\mathcal U_{r+1,n}$
satisfying Definition~\ref{primary}(1) and (2). Its generated
subcategory $\langle j\M\rangle_n$ is proper and consists of the
finite direct sums of suspensions of stalks. Suppose that
$\V\subseteq\mathcal U_{r+1,n}$ is full and additive, contains $j\M$,
and is closed under isomorphisms, direct summands and $\Sigma^{\pm1}$.
If each morphism of $\V$ has a completion to an $(n+2)$-angle with all
terms in $\V$, then $\V=\mathcal U_{r+1,n}$.
\end{theorem}
\begin{proof}
Write $C_t=D\cup\{t\}$ for $n+1\leq t\leq N$ and
$E_{u,a}=(D\setminus\{a\})\cup\{u,u+1\}$ for $n+1\leq u<N$ and
$a\in D$. Associate to $P_{rn}$ the object $T_{rn}=C_N$.
For $1\le b\le r$ and $1\le a\le n$ put
$$
 T_{(r-b)n+a-1}=E_{N-b,a}[(b-1)n], \hspace{2mm} T=\bigoplus_{i=0}^{rn}T_i.
$$
In descending order of $i$, block $b$ therefore runs from $a=n$ to
$a=1$. We compute $\Hom(T_i,T_j[m])$ for all $i,j,m$.
For a map $E_{u,a}\to E_{v,c}$ in degree zero the last two
coordinates give $u\leq v<u+1$, so $v=u$. At each of the first
$n-1$ positions the two coordinates come from $D$ with $a$ and
$c$ deleted, respectively. Both $c=a$ and, when $a>1$, $c=a-1$ satisfy the inequalities.
If $c>a$ the target is smaller at position $a-1$, and if $c<a-1$
its entry at position $c-1$ equals the next entry in the source.
For $\Ext^n_B(E_{u,a},E_{v,c})$ the last two coordinates give
$v<u\leq v+1<u+1$. The entries of $D\setminus\{a\}$ must be
strictly larger, position by position, than those of
$D\setminus\{c\}$. This forces $a=1$ and $c=n$, and these labels
satisfy the remaining inequalities. Here $v=u-1$, so the
target is in the next block and its shift has increased by $n$.
Thus this extension gives a map of degree zero between the shifted
objects. The first and last entries of $C_N$ make it both projective
and injective by Herschend and J{\o}rgensen
\cite[Theorem~2.16(1),(2)]{HJ}. The Hom inequalities show that its
only map to a distinct listed tuple is $C_N\to E_{N-1,n}$, and that
no distinct listed tuple maps to $C_N$. We have proved
$$
 \Hom(T_i,T_j[m])\cong
 \begin{cases}
 k,&m=0\text{ and }(j=i\text{ or }j=i-1),\\
 0,&\text{otherwise}.
 \end{cases}
$$
In particular every composite $T_i\to T_{i-1}\to T_{i-2}$ is zero.
Choosing a basis of each adjacent Hom space identifies
$\operatorname{End}(T)$ with
$\operatorname{End}_\Lambda(\bigoplus_iP_i)=\Lambda$. Indeed, for both
algebras the projections onto the summands together with one arrow from
each index $i>0$ to $i-1$ form a basis, and products of two arrows vanish.
The isomorphism carries each projection onto $T_i$ to the projection onto $P_i$.

Choose a bounded projective complex for each $T_i$ and let $G$ be the
differential graded endomorphism algebra of their sum. Since $H^mG=\Hom(T,T[m])$, its cohomology is concentrated
in degree zero. Truncation gives quasi-isomorphisms of differential graded algebras
$G\leftarrow\tau_{\leq0}G\to H^0G=\Lambda$ that preserve the projections
onto the chosen summands. Keller
\cite[Theorem~3.8(b)]{Keller} identifies the thick subcategory
generated by $T$ with $\operatorname{per}G$. Under this equivalence the
summand $T_i$ corresponds to the image of its projection on the free
module $G$. The two quasi-isomorphisms above identify $\operatorname{per}G$
with $\operatorname{per}\Lambda$ and carry these images to the
projectives $P_i$. Here $\operatorname{per}\Lambda$ denotes the category
of perfect complexes of $\Lambda$-modules. These are the complexes isomorphic in the derived category to bounded complexes of finitely generated projectives. As $\Lambda$ has
finite global dimension, we obtain a fully faithful triangle functor
$$
 F\colon \Db(\operatorname{mod}\Lambda)=\operatorname{per}\Lambda
      \longrightarrow\Db(\operatorname{mod}B),\hspace{2mm} F(P_i)\simeq T_i .
$$

We claim $F(L_{(r-b)n})\simeq C_{N-b}[bn]$ for $0\leq b\leq r$.
For $b=0$ this is the choice of $T_{rn}$. For the induction let
$m=(r-b)n$ and $u=N-b$. The exact sequence
$$
 0\to L_{m+n}\to P_{m+n-1}\to\cdots\to P_m\to L_m\to0
$$
expresses $L_m$ as the complex of the preceding $n+1$ terms, with
$P_m$ in degree zero. Remove the common shift $[(b-1)n]$ from the
images of those terms. They become $C_{u+1},E_{u,n},\cdots,E_{u,1}$
in degrees $-n,\cdots,0$. The image maps are nonzero and determined
up to scalars. Rescaling the terms identifies them with the maps of
the face sequence
$$
 0\to C_u\to C_{u+1}\to E_{u,n}\to\cdots\to E_{u,1}\to0 .
$$
For $-n\le p\le0$ take the subcomplex of the source complex consisting
of the terms in degrees $p,\cdots,0$. Write $U_p$ for its image under
$F$ after removing the common shift. Let $A_{-n}=C_{u+1}$ and
$(A_{-n+1},\cdots,A_0)=(E_{u,n},\cdots,E_{u,1})$, and put $A_1=0$.
Then $U_0=A_0$. We show by descending induction that $U_p$ has
cohomology only in degree $p$, where it is $\Ker(A_p\to A_{p+1})$.
For $p<0$, the inclusion of successive subcomplexes gives a triangle
$$
 U_{p+1}\longrightarrow U_p\longrightarrow A_p[-p]
       \longrightarrow U_{p+1}[1].
$$
By induction its cohomology sequence has the segment
$$
 0\longrightarrow H^p U_p\longrightarrow A_p
    \longrightarrow \Ker(A_{p+1}\to A_{p+2})
    \longrightarrow H^{p+1}U_p\longrightarrow0 ,
$$
and all other cohomology of $U_p$ vanishes. Composing the middle map
with the inclusion into $A_{p+1}$ gives the differential of the
complex, up to sign. Exactness of the face sequence at $A_{p+1}$
makes the middle map surjective, giving the induction step. At
$p=-n$ the kernel is $C_u$, so $U_{-n}\simeq C_u[n]$ by ordinary
truncation. Restoring the shift gives $F(L_m)\simeq C_u[bn]$.

It follows that $j=F|_{\M}$ takes values in $\mathcal U_{r+1,n}$.
Let $Y_0\to\cdots\to Y_{n+1}$ be an $n$-exact sequence in $\M$,
representing $\xi\in\Ext^n_\Lambda(Y_{n+1},Y_0)$. Cutting it at
its successive images gives $n$ short exact sequences and hence $n$
triangles in $\Db(\operatorname{mod}\Lambda)$. Their images under $F$
give the diagram of triangles defining a standard $(n+2)$-angle in
$\mathcal U_{r+1,n}$. Its last map $jY_{n+1}\to\Sigma jY_0$ is
the composite of the shifted connecting morphisms. Full faithfulness gives
$\mathcal U_{r+1,n}(jX,\Sigma^qjY)=0$ for $q<0$ and identifies this
space with $\Ext^{qn}_\Lambda(X,Y)$ for $q\geq0$. For $q>0$ a
projective epimorphism $P\twoheadrightarrow X$ kills every class on
pullback because $\Ext^{qn}_\Lambda(P,Y)=0$. Since $P\in\M$,
this proves condition~(2).

We verify the two connecting maps explicitly. Since $\M$ is
$n\mathbb Z$-cluster tilting, Ebrahimi and Nasr-Isfahani
\cite[Theorem~5.1]{EN} identify $\nExt^q_\M$ with
$\Ext^{qn}_\Lambda$ on $\M$. Fix $Z\in\M$ and $q\ge0$. Write $H^q(X,Y)=\mathcal U_{r+1,n}(jX,\Sigma^q jY)$, and let $\delta\colon jY_{n+1}\to\Sigma jY_0$ be the last morphism of the angle. Under the comparison isomorphisms, the two connecting maps give the following squares.
{\small
$$
\begin{tikzcd}[column sep=small,row sep=normal]
\Ext^{qn}_\Lambda(Z,Y_{n+1})\arrow[r,"\eta\mapsto\xi\eta"]\arrow[d,"\sim"'] &
 \Ext^{(q+1)n}_\Lambda(Z,Y_0)\arrow[d,"\sim"]\\
 H^q(Z,Y_{n+1})\arrow[r,"{f\mapsto(\Sigma^q\delta)f}"'] & H^{q+1}(Z,Y_0)
\end{tikzcd}\hspace{2mm}
\begin{tikzcd}[column sep=small,row sep=normal]
\Ext^{qn}_\Lambda(Y_0,Z)\arrow[r,"\theta\mapsto\theta\xi"]\arrow[d,"\sim"'] &
 \Ext^{(q+1)n}_\Lambda(Y_{n+1},Z)\arrow[d,"\sim"]\\
 H^q(Y_0,Z)\arrow[r,"{g\mapsto(\Sigma g)\delta}"'] & H^{q+1}(Y_{n+1},Z).
\end{tikzcd}
$$
}
Both squares commute because $\xi$ corresponds to $\delta$ and Theorem~\ref{bootstrap} takes Yoneda products to shifted composites. The remaining maps are induced by the arrows $Y_i\to Y_{i+1}$ in
the respective variables. With the same rotation convention, these are
the two long exact sequences required by J{\o}rgensen
\cite[Question~7.4(iv)]{Jorgensen}.

Theorem~\ref{bottomsplit} identifies $\langle j\M\rangle_n$ with
the finite direct sums of suspensions of stalks. If this were the whole
target, Theorem~\ref{line} would be contradicted.
To prove the assertion about $\V$, recall that a \emph{minimal
completion} of a map is a distinguished $(n+2)$-angle starting with
it in which the differentials between consecutive intermediate objects
belong to the categorical radical. In the present Krull--Schmidt
category this means that each matrix entry between indecomposable
summands is a nonisomorphism. Oppermann and Thomas
\cite[Lemma~5.18(2)]{OT} give uniqueness up to isomorphism. In any
completion one successively splits off trivial angles at invertible
matrix entries between intermediate terms. Indeed, row and column operations isolate each such entry as an
identity block. The adjacent maps vanish on this block because the
composition of consecutive maps is zero. The identity and its two
copies of the summand therefore form a rotated trivial angle, which
splits off. The process terminates since each step reduces the number
of indecomposable summands. The remaining completion is minimal, so
every completion contains it as a direct summand.

The images of the simples give $C_t\in\V$ for every $n+1\leq t\leq N$.
We prove that $\V$ contains each $M_x$ by induction on the number $p$
of entries of $x$ outside $D$. The
case $p=1$ is exactly the assertion for the $C_t$. For $p\geq2$
adjoin a missing element of $D$ to $x$, obtaining a set $H$ of size
$n+2$. Choose two consecutive entries among the $p$ entries of $H$ outside
$D$, and form the two faces obtained by deleting one or the other.
All entries outside $D$ exceed those in $D$, so these two faces are
consecutive in the face sequence. Each has only $p-1$ entries outside $D$. The nonzero
map between them therefore belongs to $\V$. Rotate the face angle to
start at this map. Its intermediate terms are shifts of distinct
indecomposable faces, so the completion is minimal. By hypothesis a
completion lies in $\V$. Splitting off the minimal completion and
undoing its shifts puts every face of $H$ in $\V$, including $x$.
Finally $\V$ is closed under finite sums and suspensions, and the
objects $M_x[sn]$ exhaust the indecomposables of $\mathcal U_{r+1,n}$.
\end{proof}

Over an algebraically closed field the assertion about $\V$ also
follows from Fedele \cite[Theorem~A]{Fedele} and Herschend and
J{\o}rgensen \cite[Theorem~3.1 and Remark~3.2]{HJ}. Closure under
completions and rotations makes $\V$ wide. It is functorially finite
because there are finitely many suspension orbits and, for a fixed
object, only finitely many shifts in each orbit have a nonzero Hom
space in either direction. The corresponding wide subcategory of
modules contains all $C_t$. The maps $C_t\to C_{t+1}$ put their labels
in one block of the classification, and their union is
$\{1,\cdots,N\}$. The explicit embedding also determines which objects
are forced by particular morphisms.

\begin{corollary}\label{newsummands}
In a minimal completion of $j(d_n)\colon jB_n\to jB_{n-1}$ exactly one
indecomposable summand in each of the $n$ intermediate positions lies
outside $\langle j\M\rangle_n$. Up to suspension these summands are
$$
 (D\setminus\{a\})\cup\{n+1,n+3\},\hspace{2mm} 1\leq a\leq n.
$$
Every completion contains them with the same shifts as the minimal one.
\end{corollary}
\begin{proof}
Removing the shift $[(r-2)n]$ identifies the arrow with a nonzero map
$M_y\to M_x[n]$, where $y=E_{n+2,1}$ and $x=E_{n+1,n}$.
Rotate the extension sequence of Oppermann and Thomas
\cite[Theorem~3.8]{OT}, in the tuple notation of Herschend and
J{\o}rgensen \cite[Theorem~2.17]{HJ}, to begin with this map.
Up to the resulting common shift of the intermediate objects, the
summands in position $h$ are precisely the increasing tuples obtained
by taking $h$ coordinates from $y$ and the others from $x$.
In the first $n-1$ positions the alternatives are
$(1,\cdots,n-1)$ and $(2,\cdots,n)$. Strict increase forces the
choices from $y$ to form a suffix, giving each $D\setminus\{a\}$ once.
The possible last two entries are $(n+1,n+2)$, $(n+1,n+3)$ and
$(n+2,n+3)$, since the fourth choice repeats $n+2$.
The first and third pairs give stalk labels. The middle pair is
nonconsecutive and belongs to none of the labels $C_t,E_{u,a}$.
For this pair exactly one of the last two entries comes from $y$.
Thus a suffix of length $h-1$ gives the unique new summand in
position $h$, for $1\leq h\leq n$. Each tuple occurs in only one
position, so the completion is minimal. The splitting argument in
Theorem~\ref{larger} applies to every completion.
\end{proof}

\begin{corollary}\label{distantsimples}
Let $0\leq a<b\leq r$, $q=b-a$, $t=n+1+a$ and $s=n+1+b$.
Write $E_{t,s,c}=(D\setminus\{c\})\cup\{t,s\}$ for $c\in D$.
For every nonzero map $jL_{an}\to\Sigma^qjL_{bn}$, the intermediate
objects in its minimal completion are indecomposable and, up to the
common shift $[(r-a)n]$, are given in order by
$$
 E_{t,s,n},\ E_{t,s,n-1},\ \cdots,\ E_{t,s,1}.
$$
For $q=1$ they belong to $\langle j\M\rangle_n$. For $q\geq2$ every
completion contains a summand outside $\langle j\M\rangle_n$ at each
intermediate position. These summands, as $(a,b)$ varies with
$b-a\geq2$, represent $n\binom r2$ distinct suspension orbits.
\end{corollary}
\begin{proof}
The formulas for the simple images give $jL_{an}=C_t[(r-a)n]$ and
$\Sigma^q jL_{bn}=C_s[(q+r-b)n]$. The shifts coincide, and the Hom
inequalities give $\Hom_B(C_t,C_s)=k$. The faces of $D\cup\{t,s\}$
give the angle
$$
 C_t\longrightarrow C_s\longrightarrow E_{t,s,n}\longrightarrow
 \cdots\longrightarrow E_{t,s,1}\longrightarrow C_t[n].
$$
The first map spans $\Hom_B(C_t,C_s)$. Multiplication by a nonzero
scalar gives an isomorphic completion. The intermediate terms are
distinct indecomposables, so this completion is minimal.
A stalk label with two entries outside $D$ has the form $E_{u,c}$,
in which those entries are consecutive. Thus the displayed terms
belong to the generated subcategory precisely when $s=t+1$.
Among the $r+1$ possible entries outside $D$ there are
$\binom{r+1}{2}-r=\binom r2$ nonconsecutive pairs, and each has
$n$ choices of $c$. Distinct labels give distinct suspension orbits.
\end{proof}

\begin{example}
Take $n=r=2$ and write $abc$ for $M_{(a,b,c)}$. The source is the
example of Jasso and K\"ulshammer \cite[pp.~2--3]{JK}. The embedding
of Theorem~\ref{larger} is given by
$$
\begin{array}{c|ccccccc}
 &L_4&B_3&B_2&L_2&B_1&B_0&L_0\\ \hline
 j&125&145&245&124[2]&134[2]&234[2]&123[4].
\end{array}
$$
Of the ten subsets of size three in $\{1,\cdots,5\}$, the three
missing suspension orbits are represented by $135,235,345$.
The minimal completion of $j(d_2)$ is
$$
 245\longrightarrow134[2]\longrightarrow(234\oplus135)[2]
 \longrightarrow(235\oplus145)[2]\longrightarrow245[2].
$$
It contributes $135[2]$ and $235[2]$ in the two intermediate
positions. The same embedding realizes the class in
$\Ext^4_\Lambda(L_0,L_4)=k$ by a nonzero map
$123[4]\to125[4]$, even though it fails the bounded generation axiom.
\end{example}

\section{Realization functors and uniqueness}\label{sec:external}

Letz and Sauter \cite[Theorem~1.1, Lemma~2.17 and Corollary~2.19]{LS} construct realization functors for admissible exact subcategories of algebraic triangulated categories and characterize their full faithfulness by effacement. In our setting the source of a realization functor is the triangulated envelope $\E_n(\M)\simeq\Db(\A_\M)$. We will show that one can test effacement on the objects of $\M$. We first explain when an additive functor on $\M$ extends to bounded complexes.

\begin{lemma}\label{stablelift}
Let $\mathcal B$ be an additive category, let $\T=h\mathcal C$ be the homotopy category of a stable $\infty$-category, and let $i\colon\mathcal B\to\T$ be additive. If $\Hom_{\T}(iB,iB'[t])=0$ for all $B,B'\in\mathcal B$ and $t<0$, then $i$ extends to a triangle functor $\Kb(\mathcal B)\to\T$.
\end{lemma}
\begin{proof}
Let $\mathcal C_0$ be the full subcategory of $\mathcal C$ on representatives of the objects $iB$. For $k>0$ the $k$th homotopy group of $\operatorname{Map}_{\mathcal C}(iB,iB')$ at the zero map is $\Hom_{\T}(iB,iB'[-k])$ and hence vanishes. Translation by a point identifies its component with the component of zero, since the mapping spaces of a stable $\infty$-category are infinite loop spaces. Each mapping space of $\mathcal C_0$ is therefore equivalent to its discrete set of components. It follows that $\mathcal C_0\to N(h\mathcal C_0)$ is an equivalence, where $N$ denotes the nerve of an ordinary category. Composing $Ni$ with an inverse gives a lift $N\mathcal B\to\mathcal C$.

Equip $\mathcal B$ with its split exact structure. The lift preserves finite direct sums, so it takes every split exact sequence to a split cofiber sequence in $\mathcal C$. It is thus exact. The universal property and the identification of the stable hull proved by Klemenc \cite[Theorem~1.2 and Corollary~4.29]{Klemenc} extend this lift to an exact functor from the bounded derived $\infty$-category of $\mathcal B$ to $\mathcal C$. For the split exact structure every bounded acyclic complex is contractible, so the homotopy category of the source is $\Kb(\mathcal B)$. Passing to homotopy categories gives the required extension.
\end{proof}

Let $\V$ be an $n$-cluster tilting subcategory of a triangulated category $\T$, closed under $[n]$ and $[-n]$ and equipped with its standard $(n+2)$-angulation. For $n=1$ put $\V=\T$. Suppose that $j\colon\M\to\V$ is fully faithful and additive, that each $n$-exact sequence in $\M$ extends under $j$ to a distinguished $(n+2)$-angle, and that
$$
 \Hom_{\T}(jX,jY[qn])=0\hspace{2mm}(X,Y\in\M,\ q<0).
$$
If $t=qn+r$ with $0<r<n$, then $jY[qn]$ belongs to $\V$ and rigidity gives $\Hom_{\T}(jX,jY[t])=0$. Together with the displayed condition this gives vanishing in every negative degree. Assume that $j$ extends to a triangle functor $\Kb(\M)\to\T$. Lemma~\ref{stablelift} supplies such an extension whenever $\T$ admits an enhancement by a stable $\infty$-category, in particular whenever it has a differential graded enhancement.

\begin{theorem}\label{external}
Under these assumptions the following conditions are equivalent.
\begin{enumerate}
\item Every morphism $jX\to jY[qn]$, for $X,Y\in\M$ and $q>0$, is right effaceable.
\item Every such morphism is left effaceable.
\item There is a fully faithful triangle functor $F\colon\E_n(\M)\to\T$ whose restriction to $\M$ is isomorphic to $j$.
\item Each such morphism is effaceable on at least one side, which may depend on the morphism.
\end{enumerate}
The essential image in (3) is $\thick_{\T}(j\M)$. Under these conditions $\M$ is $n\mathbb Z$-cluster tilting in $\A_\M$, and for $q>0$ there are natural isomorphisms
$$
 \nExt^{q}_{\M}(X,Y)\simeq\Hom_{\T}(jX,jY[qn]).
$$
\end{theorem}
\begin{proof}
Let $G\colon\Kb(\M)\to\T$ extend $j$. For a bounded complex, its filtration by terms gives a tower of triangles. Applying $G$ gives a tower with terms and differentials induced by $j$. Its final object, with the last term of the complex placed in degree zero, is called a convolution of the complex of images. The negative Hom vanishing proved above applies to each pair of its terms. Orlov \cite[Lemma~1.5]{Orlov} therefore gives an isomorphism between any two such convolutions.

Take the complex associated to an $n$-exact sequence $M_1\to\cdots\to M_{n+2}$. By the construction of Geiss, Keller and Oppermann \cite[Theorem~1]{GKO}, the standard $(n+2)$-angle on its image is given by a diagram of $n$ triangles. For $n=1$ this is the triangle itself. These triangles give a convolution of $jM_1\to\cdots\to jM_{n+1}$ isomorphic to $jM_{n+2}$, with the map from $jM_{n+1}$ equal to the last differential. To continue this tower across the last differential we may thus take the identity of $jM_{n+2}$. Its cone is zero. By the preceding uniqueness statement, the convolution supplied by $G$ is also zero. The kernel of $G$ is thick, so it contains the subcategory $\mathcal N_n(\M)$ generated by these complexes. Thus $G$ factors through the quotient functor $Q$, as in the following diagram, which commutes up to natural isomorphism.
$$
\begin{tikzcd}[column sep=large,row sep=normal]
\Kb(\M)\arrow[r,"G"]\arrow[d,"Q"'] & \T\\
 \E_n(\M)\arrow[ur,dashed,"F"'] &
\end{tikzcd}
$$
Proposition~\ref{envelope} identifies the source of $F$ with $D^b(\A_\M)$.
In $\A_\M$, cutting the same sequence at its images gives $n$ short exact sequences. The shifted composite of their triangle boundaries is its Yoneda class $M_{n+2}\to M_1[n]$. Applying $F$ to the $n$ triangles gives a diagram for a standard $(n+2)$-angle on $jM_1\to\cdots\to jM_{n+2}$. Its connecting morphism is the image under $F$ of that composite. Lemma~\ref{boundary} identifies it with the connecting morphism given by $j$.

Either (1) or (2) implies (4). Suppose (4) holds. For $X,Y\in\M$ consider the map induced by $F$,
$$
 \Hom_{\Db(\A_\M)}(X,Y[t])\longrightarrow\Hom_{\T}(jX,jY[t]).
$$
In degree zero this is the isomorphism given by full faithfulness of $j$, and for $t<0$ both groups vanish. For $t>0$ outside $n\mathbb Z$ the source vanishes by Theorem~\ref{bootstrap} and the target by rigidity. If $t=qn>0$, Theorem~\ref{bootstrap} identifies each class on the left with a splice of $q$ classes of $n$-exact sequences. Since $F$ preserves composition and suspension, the computation for one sequence identifies the displayed map with the isomorphism of that theorem.

To extend this comparison, first fix $X\in\M$. The objects $Y\in\E_n(\M)$ for which the map is an isomorphism in every degree form a thick subcategory. Closure under cones follows by comparing the two long exact Hom sequences, and closure under summands follows by additivity. This subcategory contains $\M$ and hence is the whole source by Proposition~\ref{envelope}. Now fix any $Y\in\E_n(\M)$ and apply the same argument to the first variable, using the contravariant long exact sequences. This proves (3).

Conversely, suppose (3) holds. A morphism $jX\to jY[qn]$ with $q>0$ is the image of a Yoneda extension of $X$ by $Y$ in $\A_\M$. Let $E\twoheadrightarrow X$ be its last epimorphism. Pullback along this map splits the last short exact sequence and kills the extension class. Since $\M$ generates $\A_\M$, choose an epimorphism $X'\twoheadrightarrow E$ with $X'\in\M$. The composite $X'\to X$ is an epimorphism in $\M$ and its image under $j$ kills the original morphism by precomposition. Dually, pushing out along the first monomorphism $Y\hookrightarrow E'$ kills the class. Composing with a monomorphism from $E'$ into an object of $\M$ proves (2).

The essential image of $F$ is triangulated by full faithfulness. Any idempotent defining a summand of an object in the image lifts to an idempotent in $\Db(\A_\M)$, where it splits by Theorem~\ref{classical}. The image is therefore thick. Since the stalks generate the source, the image equals $\thick_{\T}(j\M)$. The final assertions follow from Theorem~\ref{bootstrap}.
\end{proof}

\begin{corollary}\label{realizationcomparison}
Retain the hypotheses on $j$, $\V$ and $\T$.
\begin{enumerate}
\item Suppose $\Un(\M)$ exists and $\T=\thick_{\T}(j\M)$. Right effacement is equivalent to the existence of a triangle equivalence $\E_n(\M)\simeq\T$ over $\M$ which restricts to an $(n+2)$-angulated equivalence $\Un(\M)\simeq\V$.
\item Suppose $n\ge2$ and $\operatorname{hd}\A_\M\le n$. If right effacement holds, $F$ identifies $\Un(\M)$ with $\V\cap\thick_{\T}(j\M)$ as an $(n+2)$-angulated category.
\item For the $2$-abelian category of Jasso and K\"ulshammer \cite[Proposition, p.~2]{JK}, right effacement and $\T=\thick_{\T}(j\M)$ cannot hold simultaneously. The same obstruction holds if right effacement is replaced by the requirement that every morphism $jX\to jY[2q]$ with $q>0$ be a composite of shifted connecting morphisms of $2$-exact sequences.
\end{enumerate}
\end{corollary}
\begin{proof}
Under the generation assumption in (1), Theorem~\ref{external} gives a triangle equivalence. The inverse image of $\V$ is an $n$-cluster tilting subcategory containing $\M$ and closed under $[n]$ and $[-n]$. It equals $\Un(\M)$ by Theorem~\ref{one}. The equivalence and its inverse preserve triangles, so both preserve the diagrams of triangles defining the standard $(n+2)$-angles. Conversely, a triangle equivalence as in (1) gives condition (3) of Theorem~\ref{external} and hence right effacement.

For (2), Theorem~\ref{exists} gives $\Un(\M)=\add\{M[qn]\mid M\in\M,\ q\in\mathbb Z\}$, so $F\Un(\M)\subseteq\V$. If $FX\in\V$, rigidity and closure under $[n]$ and $[-n]$ give $\Hom_{\T}(jM,FX[t])=0$ for $M\in\M$ and $t\notin n\mathbb Z$. Full faithfulness gives the corresponding vanishing for $X$, so $X\in\R_n(\M)=\Un(\M)$. This proves the equality of the two subcategories on objects. To check the angles, take a standard $(n+2)$-angle in $\V$ whose terms lie in the image of $F$. In its defining diagram of triangles the first intermediate object is a cone of the first morphism. Each subsequent intermediate object is a cone of a map from the preceding one to a term of the angle. Induction puts the entire diagram in the thick image of $F$. Transporting it through the inverse equivalence on this image gives the required diagram in $\E_n(\M)$. The forward implication follows by applying $F$ to such a diagram.

In (3), right effacement and generation would identify $\T$ with $\Db(\fp A)$ for the algebra $A$ in the example. The inverse image of $\V$ would be a $2$-cluster tilting subcategory containing the prescribed stalks and closed under $[2]$ and $[-2]$. Jasso and K\"ulshammer \cite[Proposition, p.~2]{JK} exclude such a subcategory. In a composite as in the last assertion the first connecting morphism is killed by precomposition with the preceding epimorphism. The whole composite is therefore right effaceable, giving the same contradiction.
\end{proof}

When $\V$ itself is a bounded $n$-derived category, generation in $\V$ forces generation in the ambient triangulated category.

\begin{theorem}\label{reconstruction}
Let $(\Fc,j)$ be a bounded $n$-derived category realized as an $n$-cluster tilting subcategory $\V$ of a triangulated category $\T$. Suppose $\V$ is closed under $[n]$ and $[-n]$ and carries the standard $(n+2)$-angulation. Suppose also that $j$ extends to a triangle functor $\Kb(\M)\to\T$, as it does if $\T$ admits an enhancement by a stable $\infty$-category. Then there is a triangle equivalence over $\M$
$$
 \E_n(\M)\simeq\Db(\A_\M)\xrightarrow{\ \sim\ }\T .
$$
It identifies the suspension of $\Fc$ with $[n]$ on $\V$ and its $(n+2)$-angles with the standard ones. Both $\T$ and $\Fc$ are idempotent complete. Every weakly idempotent complete algebraic bounded $n$-derived category admits such a realization.
\end{theorem}
\begin{proof}
Put $\mathcal H=\thick_{\T}(j\M)$. Suppose $n+1$ terms of a standard $(n+2)$-angle lie in $\mathcal H$. After rotation we may assume that the unknown term is the last one, since $\mathcal H$ is closed under all shifts. The diagram of triangles expresses that term as a succession of cones of maps between objects already known to be in $\mathcal H$. Thus it belongs to $\mathcal H$ as well. Definition~\ref{primary}(3) now gives $\V\subseteq\mathcal H$. The successive right approximations by objects of $\V$ in the proof of Theorem~\ref{one} give
$$
 \T=\V*\V[1]*\cdots*\V[n-1].
$$
Every factor lies in $\mathcal H$, so $\mathcal H=\T$. Right effacement holds by Definition~\ref{primary}(2), and Theorem~\ref{external} gives the triangle equivalence. Its source is idempotent complete, so the same is true of $\T$. The orthogonality characterization of $\V$ shows that it is closed under summands in $\T$, so idempotents in $\V$ split there as well. Preservation of the standard $(n+2)$-angles follows as in Corollary~\ref{realizationcomparison}(1).

For $n\ge2$, Kvamme \cite[Theorem~7.5]{Kvamme} realizes a weakly idempotent complete algebraic $(n+2)$-angulated category as such a subcategory of an algebraic triangulated category. For $n=1$ take $\T=\Fc$. In either case the resulting algebraic triangulated category has a differential graded enhancement by Keller \cite[Theorem~3.8(a)]{Keller}, applied to the family of all objects, viewed as a set using the universe convention of Section~\ref{sec:definition}. Lemma~\ref{stablelift} therefore provides the required extension.
\end{proof}

\begin{corollary}\label{strong}
Suppose $\Un(\M)$ is the canonical bounded $n$-derived category $D^b_n(\M)$. Every bounded $n$-derived category of $\M$ satisfying the hypotheses of Theorem~\ref{reconstruction} is $(n+2)$-angulated equivalent to $D^b_n(\M)$ over $\M$.
\end{corollary}
\begin{proof}
Under the equivalence of Theorem~\ref{reconstruction}, the inverse image of $\V$ is $\Un(\M)$ by the uniqueness in Theorem~\ref{one}. The equivalence identifies the standard $(n+2)$-angles by Corollary~\ref{realizationcomparison}(1).
\end{proof}

\begin{corollary}\label{algunique}
For every $n\ge1$, each algebraic bounded $n$-derived category of $\M$ is $(n+2)$-angulated equivalent over $\M$ to $D^b_n(\M)$.
\end{corollary}
\begin{proof}
For $n=1$ this is Theorem~\ref{classical}. For $n\ge2$, Theorems~\ref{interior} and \ref{exists} give the canonical target, and Corollary~\ref{intrinsiccriteria} gives idempotent completeness of the given target. Theorem~\ref{reconstruction} and Corollary~\ref{strong} now apply.
\end{proof}

\section{\texorpdfstring{Uniqueness for arbitrary $(n+2)$-angulated targets}{Uniqueness for arbitrary (n+2)-angulated targets}}\label{sec:anytarget}

\subsection{\texorpdfstring{Comparison of distinguished $(n+2)$-angles}{Comparison of distinguished (n+2)-angles}}
Fix $n\geq2$. Whenever a bounded target exists, Corollary~\ref{intrinsiccriteria}
identifies its underlying additive category with suspension, over $\M$, with
$(D_n^b(\M),\Sigma)$. We use the identification of Theorem~\ref{bootstrap}
on morphisms between stalks and their suspensions. It sends the connecting
morphism of each $n$-exact sequence to its Yoneda class. After transport the two structures therefore agree on the $(n+2)$-angle of
each $n$-exact sequence in $\M$, including its last morphism. The following
criterion gives a sufficient condition for these sequences to determine all
distinguished $(n+2)$-angles.

\begin{proposition}\label{common-first}
Suppose that every morphism in $D_n^b(\M)$ is isomorphic, as an arrow, to
the first morphism of a sequence obtained from trivial $(n+2)$-angles and
the $(n+2)$-angles of $n$-exact sequences in $\M$ by finite direct sums,
direct summands, suspensions and rotations. Then every bounded target of
$\M$ is $(n+2)$-angulated equivalent over $\M$ to $D_n^b(\M)$.
\end{proposition}
\begin{proof}
Transport both structures to $D_n^b(\M)$. Both contain the sequences in the
hypothesis, with the same rotation sign $(-1)^{n+2}$. Given a distinguished
$(n+2)$-angle $X_\bullet$ of the first structure, choose such a common
sequence $Y_\bullet$ and identify its first arrow with that of $X_\bullet$.
Axiom (F3) in the first structure extends the identities on these two terms
to a morphism $Y_\bullet\to X_\bullet$. It is a weak isomorphism, meaning
that two consecutive components are isomorphisms. Applying $\mathcal S(T,-)$ to either sequence and all its rotations
gives an exact sequence of abelian groups, where $\mathcal S=D_n^b(\M)$
and $T\in\mathcal S$. This exactness depends only on the underlying
sequence and the suspension. The weak isomorphism lemma of Geiss, Keller and
Oppermann \cite[Lemma~2.4]{GKO}, applied in the
second structure, now shows that $X_\bullet$ is distinguished there.
Interchanging the structures proves the assertion.
\end{proof}

Let $\mathcal B$ be a semisimple abelian category. Consider the abelian
category $\A$ of diagrams $X_0\to\cdots\to X_n$ in $\mathcal B$ with
two consecutive differentials composing to zero. For $V\in\mathcal B$,
write $L_i(V)$ for the diagram concentrated at $i$ with value $V$ and
$B_i(V)$ for the diagram supported at $i,i+1$ with differential $1_V$.
Let $\M$ be the full subcategory of finite direct sums of objects of the
following forms and their isomorphic copies.
$$
 L_n(V),\hspace{2mm} B_{n-1}(V),\cdots,B_0(V),\hspace{2mm} L_0(V)
 \hspace{2mm} (V\in\mathcal B).
$$

\begin{theorem}\label{line-unique}
The subcategory $\M$ is $n$-cluster tilting in $\A$. Every bounded
$n$-derived category of $\M$ is $(n+2)$-angulated equivalent over $\M$ to
the canonical one. One may take $\mathcal B$ to be the category of all vector spaces over a
field, or its subcategory of spaces of finite dimension.
\end{theorem}
\begin{proof}
Write $I_i=\operatorname{Im}d_{i-1}$, $Z_i=\Ker d_i$ and
$H_i=Z_i/I_i$, where $d_i\colon X_i\to X_{i+1}$ denotes the differential and
the terms outside $0,\cdots,n$ are zero. Semisimplicity splits both
$I_i\subseteq Z_i$ and $Z_i\subseteq X_i$. With respect to the resulting
decompositions $X_i\simeq I_i\oplus H_i\oplus I_{i+1}$, the only nonzero
component of $d_i$ is the identity from the last summand onto the first
summand of $X_{i+1}$. Thus $X$ is the direct sum of the $L_i(H_i)$ and
the $B_i(I_{i+1})$. The identities
$$
 \A(B_i(V),X)\simeq\mathcal B(V,X_i),\hspace{2mm}
 \A(X,B_i(V))\simeq\mathcal B(X_{i+1},V)
$$
show that $B_i(V)$ is projective and injective. Likewise $L_n(V)$ is
projective and $L_0(V)$ is injective. For $0\le i<n$, splicing the short
exact sequences
$0\to L_{i+1}(V)\to B_i(V)\to L_i(V)\to0$ gives a projective resolution
of $L_i(V)$ of length $n-i$. For $r>0$ it gives
$$
 \Ext^r_\A(L_i(V),L_j(W))\simeq
 \begin{cases}
 \mathcal B(V,W)&j=i+r,\\
 0&j\ne i+r .
 \end{cases}
$$
Indeed, in this resolution only the projective at vertex $j$ has a
nonzero Hom group into $L_j(W)$, and that group is $\mathcal B(V,W)$.
For $0<i<n$, a right $\M$-approximation of $L_i(V)$ is the projection
$B_i(V)\to L_i(V)$, and a left approximation is the inclusion
$L_i(V)\to B_{i-1}(V)$. The displayed Hom formulas verify the required
factorizations on the $B_j(W)$, and there are no maps between distinct
diagrams concentrated at different vertices. The Ext formula gives $n$-rigidity. If $V\ne0$,
the identity of $V$ detects $L_i(V)$ in both
$\Ext^i_\A(L_0(V),L_i(V))$ and
$\Ext^{n-i}_\A(L_i(V),L_n(V))$. The decomposition of $X$ now gives
both cluster tilting equalities. The projectives and injectives above
also show that $\M$ generates and cogenerates $\A$. Since
$\operatorname{hd}\A\le n$, Theorem~\ref{exists} constructs the canonical
target with suspension $\Sigma=[n]$.

Put $m=n+2$ and write $T_0=L_n$, $T_s=B_{n-s}$ for $1\le s\le n$,
and $T_{m-1}=L_0$. For $r=qm+s$ with $0\le s<m$, put
$P_r(V)=\Sigma^q T_s(V)$, identifying the diagrams with their stalks.
Theorem~\ref{intro:existence} expresses every object in the target as a
finite sum of the $P_r(V)$. In a single suspension degree, the Hom
formulas above leave only the maps between equal or consecutive
positions. Between successive suspension degrees only the group
$\Ext^n_\A(L_0(V),L_n(W))$ can be nonzero. Consequently
$$
 D_n^b(\M)(P_r(V),P_t(W))\simeq
 \begin{cases}
 \mathcal B(V,W)&t=r\text{ or }t=r+1,\\
 0&\text{otherwise}.
 \end{cases}
$$
At the transition $s=m-1$, the arrow with coefficient $1_V$ is the
class of the displayed projective resolution of $L_0(V)$, by dimension
shift. The composite of two arrows increasing the position is zero.

Consequently a morphism between two finite sums has coefficient maps
$a_r\colon V_r\to W_r$ and $b_r\colon V_r\to W_{r+1}$. In $\mathcal B$ each
$a_r$ splits as an isomorphism on a summand and zero on its complement.
Eliminating that isomorphism by row and column operations can introduce
only a correction from position $r-1$ to position $r+1$. Indeed, if
$e\colon U\to U'$ is the chosen isomorphism at position $r$, the change in
the remaining matrix is the negative of the composite of the entry into
$U'$, then $e^{-1}$, then the entry out of $U$. The incoming and outgoing
entries both raise the position by one. Their composite therefore lies
in a morphism group from position $r-1$ to position $r+1$, which is zero
by the displayed formula.
After these isomorphisms have been split off, each source and each target
occurs in at most one remaining block $b_r$. Splitting each $b_r$ in
$\mathcal B$ decomposes the arrow into identities, zero arrows and
arrows $P_r(V)\to P_{r+1}(V)$ with coefficient $1_V$. The first two
kinds have completions by sums of rotations of trivial $(n+2)$-angles.
For the third kind, the projective resolution
$$
 L_n(V)\longrightarrow B_{n-1}(V)\longrightarrow\cdots
 \longrightarrow B_0(V)\longrightarrow L_0(V)
$$
is an $n$-exact sequence in $\M$. Its distinguished $(n+2)$-angle,
together with its rotations and suspensions, gives all required first
arrows up to sign. Changing the sign of an arrow gives an isomorphic arrow by composing it
with minus the identity of its target. Proposition~\ref{common-first}
now applies. The decomposition uses only finitely many positions,
regardless of the dimensions of the vector spaces in the two examples.
\end{proof}

For a general source we compare the transported structures by means of
the stable category of finitely presented functors. Assume that a bounded
target exists and put $\mathcal S=D_n^b(\M)$ and $m=n+2$. Write
$yX=\mathcal S(-,X)$ and $\mathcal P=\fp\mathcal S$.
By Geiss, Keller and Oppermann
\cite[Proposition~2.5(b)]{GKO}, $\mathcal P$ is a Frobenius abelian category.
Its projectives and injectives coincide. Each projective is a summand of a
representable, and every such summand is representable because idempotents
split in $\mathcal S$. In the stable category
$\mathcal D=\underline{\mathcal P}$ the morphisms are taken modulo maps
factoring through these objects. We denote the syzygy by $\Omega$ and
the suspension of $\mathcal D$ by $[1]=\Omega^{-1}$. Thus $\Omega H$ is
the kernel of a projective epimorphism onto $H$, up to stable isomorphism.
Write $\Sigma_*$ for the autoequivalence induced by $\Sigma$ on
$\mathcal D$, so that on representables $\Sigma_* yX\simeq y(\Sigma X)$
before passage to the stable category.

In the Heller correspondence of Geiss, Keller and Oppermann
\cite[Proposition~3.4]{GKO}, a
pre-$(n+2)$-angulation on $(\mathcal S,\Sigma)$ is determined by an
isomorphism of triangle functors $\delta\colon \Sigma_*\xrightarrow{\sim}[m]$.
For a distinguished $(n+2)$-angle beginning with $v$, its periodic
sequence of representables computes $\delta$ at $\Ker(yv)$.
For the two transported structures write $\delta_1,\delta_2$ for these
isomorphisms and set
$$
 z=\Sigma_*^{-1}(\delta_1^{-1}\delta_2).
$$
Under the canonical identification $\Sigma_*(H[1])\simeq(\Sigma_*H)[1]$, each triangle isomorphism satisfies $\delta_{i,H[1]}=(-1)^m(\delta_{i,H})[1]$, where $m=n+2$. The two signs cancel in $\delta_1^{-1}\delta_2$, so $z_{H[1]}=(z_H)[1]$. Thus $z$ is a unit in the triangle center $Z^0(\mathcal D)$, the ring of
natural endomorphisms of $1_{\mathcal D}$ commuting with $[1]$. We write
$z_H$ for its component at $H$, and $1_H$ for the identity morphism.
For an epimorphism $p\colon M_1\to M_0$ in $\M$, define
$D_p=\operatorname{Coker}(yjM_1\xrightarrow{yj(p)}yjM_0)$ and also
write $D_p$ for its image in $\mathcal D$.

\begin{proposition}\label{calibratedcenter}
For every epimorphism $p$ in $\M$, one has $z_{D_p}=1_{D_p}$.
\end{proposition}
\begin{proof}
Complete $p$ on the left to an $n$-exact sequence. Its distinguished
$(n+2)$-angle is common to both structures by the choice of their
identifications on stalks and Yoneda classes. Rotate it to put $j(p)$
first. The two Heller components at $K=\Ker(yj(p))$ are computed from
the same sequence of representables, so $z_K=1_K$. The exact sequence
$$
 0\longrightarrow K\longrightarrow yjM_1\longrightarrow yjM_0
 \longrightarrow D_p\longrightarrow0
$$
identifies $K$ with $\Omega^2D_p$ in $\mathcal D$. Since $z$ commutes
with the suspension, $z_{D_p}=1_{D_p}$.
\end{proof}

To pass from stalks to bounded complexes, we need to control $z$ on the cone of a morphism.

\begin{lemma}\label{rigidcones}
Let $A\xrightarrow{f}B\xrightarrow{i}C\xrightarrow{p}A[1]$ be a
distinguished triangle in $\mathcal D$ with $z_A=1_A$ and $z_B=1_B$.
Then $z_C-1_C=iup$ for some $u\colon A[1]\to B$. In particular
$z_C=1_C$ if $\mathcal D(A[1],B)=0$.
\end{lemma}
\begin{proof}
Put $\eta=z-1_{\mathcal D}$, so $\eta_A=\eta_B=0$. We use the
equivalence of D\'iaz Cabrera and Muro \cite[Section~3 and
Theorem~6.2]{DMdefect} between the homotopy category of acyclic complexes
of projectives in $\mathcal P$ and $\mathcal D$. It takes cycles in
degree zero and respects triangles. Use this equivalence to regard
$f,i,p$ as the arrows of a triangle of acyclic complexes.

For two consecutive arrows $f,i$ with $if=0$, write
$\langle i,f\rangle_\theta$ for the naturality defect product of a
graded natural transformation $\theta$, as defined by D\'iaz Cabrera and
Muro \cite[Definition~2.2]{DMdefect}. It is a coset, and vanishing means
that the coset contains zero. By D\'iaz Cabrera and Muro
\cite[Theorem~6.8(4)]{DMdefect}, the products for both $\delta_1$ and
$\delta_2$ vanish because each comes from an $(n+2)$-angulated structure.

The comparison in D\'iaz Cabrera and Muro
\cite[Corollary~2.6, Propositions~2.7(2), 2.7(5) and~2.10, proof of
Proposition~5.5]{DMdefect} applies to
$\delta_2=\delta_1\circ(\Sigma_*z)$. Indeed, the composition rule is
an equality for isomorphisms. In the quotient by its indeterminacy, the
term involving the product for $\delta_1$ is zero. The other term is
the product for $\Sigma_*z$ composed on the left with an isomorphism.
Since the product for $\delta_2$ vanishes, the product for $\Sigma_*z$
also vanishes. Applying $\Sigma_*^{-1}$ identifies this condition with
vanishing for $z$. Finally, the product is additive in the transformation
and its value on the identity vanishes. Thus $\langle i,f\rangle_\eta$
vanishes as well.

The criterion of D\'iaz Cabrera and Muro
\cite[Definition~5.3 and Proposition~5.4]{DMdefect} now applies.
For a transformation which vanishes at the first two terms, it identifies
vanishing of this product with a factorization $\eta_C=iup$ for some
$u\colon A[1]\to B$. Transporting the factorization to $\mathcal D$ gives the commutative square
$$
\begin{tikzcd}[column sep=large,row sep=normal]
C\arrow[r,"p"]\arrow[d,"z_C-1_C"'] & A[1]\arrow[d,"u"]\\
 C & B\arrow[l,"i"']
\end{tikzcd}
$$
If $\mathcal D(A[1],B)=0$, its right edge vanishes, so $z_C=1_C$.
\end{proof}

\begin{proposition}\label{paircomparison}
The two bounded targets are $(n+2)$-angulated equivalent over $\M$ if
and only if $z_H=1_H$ for every $H\in\mathcal D$.
\end{proposition}
\begin{proof}
If all components of $z$ are identities, the two Heller isomorphisms
agree. The Heller correspondence then identifies the two distinguished
classes. Conversely, let $F$ be an $(n+2)$-angulated equivalence between
the two structures on $\mathcal S$, with an identification $Fj\simeq j$.
The suspension isomorphism of $F$ extends this identification to every
$\Sigma^qjM$. It is natural on maps between stalks of equal suspension
degree. Each map raising that degree by one is a suspended connecting
morphism of an $n$-exact sequence, by Theorem~\ref{bootstrap}. Naturality
on such maps follows from the uniqueness of that connecting morphism in
Lemma~\ref{boundary}, since the two transported structures prescribe
the same boundary. All other Hom groups between homogeneous stalks
vanish by Corollary~\ref{intrinsiccriteria}. Passing to matrices on
finite sums therefore gives an isomorphism $F\simeq 1_{\mathcal S}$
compatible with suspension. Hence the identity carries distinguished
$(n+2)$-angles in either direction, which gives $\delta_1=\delta_2$
and proves the assertion.
\end{proof}

\subsection{The stable functor category and uniqueness}
Proposition~\ref{calibratedcenter} determines the Heller unit $z$ on the
defects $D_p$ of epimorphisms in $\M$. To determine it on the rest of
$\mathcal D=\underline{\fp}\,\mathcal S$, we identify these defects
with the heart of a bounded derived category. Here $\mathcal S=D_n^b(\M)$.
Write $M_q=\Sigma^qjM$ and call the full subcategory of the objects
$M_q$, for $M\in\M$, layer $q$. A functor on $\mathcal S^{\rm op}$ is supported on a set of layers
if it vanishes on every $M_q$ outside those layers. It suffices to evaluate on
these objects because every object of $\mathcal S$ is a finite direct sum of them by
Theorem~\ref{bottomsplit}. Corollary~\ref{intrinsiccriteria} gives
$\mathcal S(A_r,B_q)=0$ unless $r=q$ or $r=q-1$. Thus the representable
functor $yB_q$ is supported on layers $q-1$ and $q$.

For an additive functor $V$ on $\M^{\rm op}$ let $L_qV$ take the value
$V(M)$ on $M_q$ and zero on the other homogeneous stalks. To extend
it to their formal finite direct sums, take the block of a morphism
between the summands in layer $q$ and apply $V$ contravariantly. In a
composition, a path through a different layer makes no contribution
to this block, since a nonzero map can only preserve or increase the
layer index. This gives an additive functor which transports to
$\mathcal S$ along the equivalence of Theorem~\ref{bottomsplit}.
We use $\eff\M$ for the Serre subcategory of $\fp\M$ whose objects
are presented by epimorphisms of $\M$, as in Ebrahimi and
Nasr-Isfahani \cite[Section~3]{HA}.

Hanihara \cite[Theorem~1.7]{Hanihara} identifies the singularity
category of the Yoneda category of an algebra of finite dimension over a field with
the bounded derived category of its stable functors. For a weakly
idempotent complete exact category, Sauter
\cite[Chapter~12, Definition~5.1 and Theorem~8.1]{Sauter} obtains the bounded derived
category of its effaceable functors from the stable category of
Yoneda-effaceable functors. In our setting a complete resolution
coming from an $n$-exact sequence computes the extensions between the
objects $L_0V$. The support of the representables then lets us
recover every object of $\underline{\fp}\,\mathcal S$ from these extensions.

\begin{theorem}\label{stabledefects}
Let $n\geq2$ and suppose that a bounded $n$-derived category of $\M$
exists. For $\mathcal S=D^b_n(\M)$ there is a triangle equivalence
$$
 D^b(\eff\M)\xrightarrow{\ \sim\ }\underline{\fp}\,\mathcal S
$$
whose restriction to $\eff\M$ is $L_0$ followed by passage to the
stable category. Moreover, $\operatorname{hd}(\eff\M)\leq n+1$.
\end{theorem}
\begin{proof}
Put $\mathcal P=\fp\mathcal S$ and $m=n+2$. We write $[1]=\Omega^{-1}$
for the suspension of $\mathcal D=\underline{\mathcal P}$, reserving
$\Sigma$ for the suspension of $\mathcal S$. Given an epimorphism
$p\colon T_1\to T_0$ in $\M$, set $V_p=\operatorname{Coker}\M(-,p)$.
Complete $p$ to an $n$-exact sequence
$T_{m-1}\to\cdots\to T_1\to T_0$. Denote the connecting morphism
of its $(n+2)$-angle by $\delta\colon T_0\to\Sigma T_{m-1}$,
suppressing $j$ at layer zero. Exactness on representables gives
$$
 D_p=\operatorname{Coker}(yp)=\im(y\delta)=L_0V_p.
$$
Indeed evaluation at layer zero gives the presentation of $V_p$.
At layer $-1$, the only other layer in the support of $yT_0$,
$y(\Sigma T_{m-1})$ vanishes. Shifting the presentation shows that
$L_qV_p$ is finitely presented for every $q$. Conversely, any map
from layer $q$ to layer $q+1$ is a shift of the connecting morphism
of an $n$-exact sequence by Theorem~\ref{bootstrap}. Its image after applying $y$ is therefore a functor of the form $L_qV_p$.

Suppose $U\in\mathcal P$ is supported on layer $q$, and let $U_q$ be
its restriction to that layer, regarded as an $\M$-module. Choose a
finite family of generators of $U$. All nonzero generators can be
taken on layer $q$, so they give an epimorphism $yN_q\to U$. Its
kernel is finitely presented because $\mathcal P$ is abelian. The
kernel is supported on layers $q-1$ and $q$. The representable of
an object in layer $q-1$ vanishes on layer $q$, so the generators
of the kernel in layer $q$ give all relations on that layer. Hence $U_q$ is finitely
presented over $\M$. If every element of $U_q$ can be killed by an
epimorphism in $\M$, then $U_q\in\eff\M$. Indeed, in a presentation
$\M(-,N_1)\xrightarrow{\M(-,a)}\M(-,N_0)\to U_q\to0$, an
epimorphism killing the class of $1_{N_0}$ factors through $a$.
Thus $a$ is epic and the presentation gives $U_q\in\eff\M$.

The functor $L_0$ identifies $\eff\M$ with a full exact subcategory
$\mathcal H$ of $\mathcal P$. Any extension between two objects of
$\mathcal H$ is supported on layer zero, and its restriction is an
extension in $\fp\M$. Since $\eff\M$ is Serre, the middle term again
belongs to $\mathcal H$. A map between objects of $\mathcal H$ which
factors through a projective is zero. It suffices to check a
factorization through $yN_q$, since every projective is a summand of
a finite sum of such functors. For $q\ne0$ the map $yN_q\to L_0W$
vanishes by evaluation. For $q=0$ a map $L_0V_p\to yN_0$ corresponds
to a morphism $T_0\to N$ annihilating the epimorphism $p$.
Thus $\mathcal H$ embeds fully faithfully in $\mathcal D$. Moreover,
a morphism $G\to F[1]$ for $F,G\in\mathcal H$ is represented by a
short exact sequence $0\to F\to E\to G\to0$ in the Frobenius
category $\mathcal P$. The extension closure just proved gives
$E\in\mathcal H$. Thus $\mathcal H$ is closed under extensions
in $\mathcal D$, and its induced exact structure agrees with
the abelian exact structure of $\eff\M$. Its essential image is
also closed under direct summands. Indeed, full faithfulness lifts
any idempotent on $L_0V$ to an idempotent on $V$ in the abelian
category $\eff\M$, where it splits. Applying $L_0$ gives the
corresponding summand in $\mathcal D$.

Repeat the $(n+2)$-angle of $p$ in both directions and apply $y$.
The result is a complete projective resolution of $L_0V_p$, with
augmentation $yT_0\to L_0V_p$. In homological degree $j+bm$ its
term is $y(\Sigma^{-b}T_j)$, where $0\leq j<m$ and $b\in\Z$.
The differentials on successive periods carry the rotation signs.
After applying $\mathcal P(-,L_0W)$, evaluation on the indicated
stalk is zero unless $b=0$. Computing stable Hom by the complete
resolution therefore gives
$$
 \mathcal D(L_0V,L_0W[t])=0
 \hspace{2mm}\text{for }t<0\text{ or }t>m-1.
$$
At degree $m$ the cokernel of the incoming differential is
$\operatorname{Coker}(y(\Sigma^{-1}p))=L_{-1}V$. By exactness it is
also the image of the differential from degree $m$ to degree $m-1$.
Thus $\Omega^m L_0V\simeq L_{-1}V$ and, on translating the
resolution, $L_qV\simeq(L_0V)[mq]$ in $\mathcal D$ for every integer
$q$.

We have verified that $\mathcal H$ is closed under extensions and
direct summands in $\mathcal D$ and that $\mathcal D(\mathcal H,\mathcal H[t])=0$
for $t<0$. Hence it is admissible exact in the sense of Letz and Sauter
\cite[Definition~2.2]{LS}. Since $\mathcal D$ is the stable category of
the Frobenius category $\mathcal P$, it is algebraic. Letz and Sauter
\cite[Theorem~1.1]{LS} therefore give a triangle functor
$$
 R\colon D^b(\eff\M)\longrightarrow\mathcal D
$$
extending $L_0$ followed by passage to the stable category. To
compute its comparison on positive extensions, fix $F=L_0V_p$ and
$G=L_0W$ in $\mathcal H$. Choose an $n$-exact sequence presenting
$W$, with terms $N_{m-1},\cdots,N_0$. The part of its complete
resolution following $G_0=G$ gives short exact sequences
$$
 0\longrightarrow G_{t-1}\longrightarrow y(\Sigma N_{m-t})
   \longrightarrow G_t\longrightarrow0
   \hspace{2mm}(1\leq t\leq m-1).
$$
Here $G_t$ represents $G[t]$ in $\mathcal D$, since the middle term
is both projective and injective. We claim that every stable morphism
$F\to G[t]$ with $t>0$ is killed by an epimorphism onto $F$ in
$\mathcal H$. For $t=1$ the morphism is represented by a short exact
sequence $0\to G\to E\xrightarrow{e}F\to0$ in $\mathcal H$.
Its pullback along $e$ splits by the diagonal section, so $e$ kills
the morphism in $\mathcal D$.

For $2\leq t\leq m-1$, choose a representative $h\colon F\to G_t$
in $\mathcal P$. Since $yT_0$ is projective, the composite
$yT_0\twoheadrightarrow F\xrightarrow{h}G_t$ lifts to $y(\Sigma
N_{m-t})$. By Yoneda the lift has the form $y\xi$. Restricting it
to the kernel of $yT_0\to F$ gives the commutative diagram
$$
\begin{tikzcd}[column sep=small]
0\ar[r]&\Omega F\ar[r]\ar[d,"u"]&yT_0\ar[r]\ar[d,"y\xi"]&F\ar[r]\ar[d,"h"]&0\\
0\ar[r]&G_{t-1}\ar[r]&y(\Sigma N_{m-t})\ar[r]&G_t\ar[r]&0 .
\end{tikzcd}
$$
Both rows are exact. Since $\Omega F=\im(yp)$, the image of $u$ is
$U=\im(y(\xi p))$. The morphism $\xi p$ goes from layer zero to
layer one, so the calculation of $\im(y\delta)$ above gives
$U\in\mathcal H$. Write $u$ as $\Omega F\to U\to G_{t-1}$.
The two middle terms of the diagram are projective, so the
connecting morphisms in $\mathcal D$ identify $F$ with
$(\Omega F)[1]$ and $G_t$ with $G_{t-1}[1]$. Naturality of
these connecting morphisms identifies $h$ with $u[1]$. The
factorization of $u$ therefore gives a factorization
$$
 F\longrightarrow U[1]\longrightarrow G[t].
$$
By the case $t=1$, an epimorphism in $\mathcal H$ kills the first arrow. This proves the claim, including every remaining
positive degree by the vanishing already established.

The preceding effacement is condition~(4) of the realization
criterion of Letz and Sauter \cite[Lemma~2.17]{LS}. It gives full
faithfulness of $R$ and, on the objects in the heart, the natural
isomorphisms
$$
 \Ext^t_{\eff\M}(V,W)\xrightarrow{\ \sim\ }
 \mathcal D(L_0V,L_0W[t])\hspace{2mm}(t\geq0).
$$
In degree one this map sends a short exact sequence to its connecting
morphism. In higher degrees it sends a Yoneda product to the
corresponding composite of shifted connecting morphisms, since $R$
is a triangle functor. The vanishing for $t>m-1$ gives the asserted bound on
$\operatorname{hd}(\eff\M)$.

It remains to show that every object of $\mathcal D$ belongs to the
essential image $\mathcal L$ of $R$. This image is a full
triangulated subcategory by full faithfulness and contains
$L_q(\eff\M)$ for every $q$ by the shift calculation above. First
take $G=\operatorname{Coker}(yf)$ for $f\colon A_q\to B_q$ on
one layer. Precede its underlying morphism $A\to B$ by an $n$-kernel
in $\M$. Apply $y$ on layer $q$ to these terms and augment the
resulting complex by $G$. Evaluation at layer $q$ is exact by the
$n$-kernel property and the definition of the augmentation. Only
layer $q-1$ can therefore support a homology object. There each
homology is a subquotient of $\Ext^n_{\A_\M}(-,T)|_\M$ for a term
$T$ of the complex. Every element of these functors is killed by an epimorphism in
$\M$ by Theorem~\ref{bootstrap}. This property passes to a subfunctor
by injectivity at each object. For a quotient, lift a given element
to the original functor and use an epimorphism killing the lift. As the complex is bounded in the abelian category
$\mathcal P$, all its homology objects are finitely presented. The
criterion for a functor supported on one layer places them in
$L_{q-1}(\eff\M)$. To pass from homology to $G$, number the terms of
the augmented complex in increasing order from the left. In a
representable term $P_i$, write $Z_i$ for the kernel of the outgoing
map and $B_i$ for the image of the incoming map. The two short exact
sequences
$$
 0\longrightarrow B_i\longrightarrow Z_i\longrightarrow H_i\longrightarrow0,
 \hspace{2mm}
 0\longrightarrow Z_i\longrightarrow P_i\longrightarrow B_{i+1}\longrightarrow0
$$
give triangles in $\mathcal D$. At the left end $B_i=0$. If
$B_i\in\mathcal L$, the first triangle gives $Z_i\in\mathcal L$,
since $H_i\in\mathcal L$. The second gives $B_{i+1}\in\mathcal L$,
since $P_i$ is zero in $\mathcal D$. The final image is $G$, as
the augmentation is an epimorphism.

Next let $F\in\mathcal P$ be generated on layer $q$. The kernel of
$yB_q\twoheadrightarrow F$ is finitely presented and supported on
$q-1,q$. Choosing generators of this kernel on each layer gives a
presentation by a map $(f,\xi)\colon A_q\oplus C_{q-1}\to B_q$.
Its cokernel on representables is obtained from
$\operatorname{Coker}(yf)$ by dividing out the image of $y\xi$ in
that cokernel. This image is finitely presented and is a quotient
of the defect $\im(y\xi)$ supported on layer $q-1$.
Restriction to that layer gives a quotient in the Serre subcategory
$\eff\M$, so the image belongs to $L_{q-1}(\eff\M)$. The resulting short exact sequence gives
$F\in\mathcal L$. Finally, any finitely presented functor $F$ has
finite support since it is a quotient of a finite sum of
representables. If $q$ is its largest nonzero layer, only its
generators on layer $q$ contribute to $F$ there. They generate a
finitely presented subfunctor, being the image of a finite sum of
representables in $F$. This subfunctor belongs to $\mathcal L$ by
the preceding argument. Its quotient vanishes at $q$ and has
strictly fewer nonzero layers. Induction on their number proves
essential surjectivity.
\end{proof}

Under this equivalence the objects at which
Proposition~\ref{calibratedcenter} determines the Heller unit are
precisely the objects of the standard heart. Lemma~\ref{rigidcones}
allows us to pass from that heart to a bounded complex.

\begin{theorem}\label{absoluteunique}
For $n\geq2$, any two bounded $n$-derived categories of $\M$ are
$(n+2)$-angulated equivalent over $\M$. In particular every such
target is algebraic.
\end{theorem}
\begin{proof}
Transport the unit $z$ to $D^b(\eff\M)$ by
Theorem~\ref{stabledefects}. For any $V\in\eff\M$ we can write
$V=V_p$ for an epimorphism $p$ in $\M$. Since $R(V_p)=D_p$ in the
stable category, Proposition~\ref{calibratedcenter} gives $z_V=1$.
The same holds for all shifts of $V$ because $z$ commutes with the
suspension.

Working in $D^b(\eff\M)$, we prove $z_X=1_X$ by induction on the number
of nonzero terms in a bounded complex representing $X$. This holds
for the zero complex and for each complex with one term. Otherwise
let $a$ be the least index with $X^a\ne0$. The complex $B$ agreeing
with $X$ in degrees above $a$ and zero elsewhere is a subcomplex,
and the quotient is $X^a[-a]$. Rotating the triangle of this short
exact sequence of complexes gives
$$
 X^a[-a-1]\longrightarrow B\longrightarrow X
                 \longrightarrow X^a[-a].
$$
The orthogonality of the standard $t$-structure gives
$\Hom(X^a[-a],B)=0$, since the first object has cohomology in degree
$a$ and the second in degrees at least $a+1$. By induction on the
number of terms, $z_B=1$. We also have $z_{X^a[-a-1]}=1$, so
Lemma~\ref{rigidcones} applied to this triangle gives $z_X=1$.
This completes the induction. Proposition~\ref{paircomparison}
now gives the equivalence over $\M$. Taking one target to be the
algebraic category constructed in Theorem~\ref{exists} proves the
last assertion.
\end{proof}

For exact envelopes, Kvamme \cite[Theorems~6.7 and~6.8]{Kvamme} proves that $n$-exact functors and their natural transformations extend to the envelopes. We consider restriction from bounded $n$-derived categories, where the functors preserve distinguished $(n+2)$-angles and the natural transformations commute with suspension. An $(n+2)$-angulated functor carries a specified natural isomorphism commuting with suspension and, using this isomorphism on the last arrow, takes distinguished $(n+2)$-angles to distinguished $(n+2)$-angles.

Let $n\ge2$. For two bounded targets $(\Fc,j)$ and $(\Fc',j')$ write
$\operatorname{Ang}_{\rm st}(\Fc,\Fc')$ for the category of
$(n+2)$-angulated functors taking $j\M$ into the essential image of
$j'\M'$. Its morphisms are natural transformations compatible with the
specified suspension isomorphisms. Write $\operatorname{Ex}_n(\M,\M')$
for the category of additive functors preserving $n$-exact sequences, with
all natural transformations. We identify each source with its image on stalks.

\begin{theorem}\label{restrictfunctors}
Restriction to stalks induces an equivalence
$$
 \operatorname{Ang}_{\rm st}(\Fc,\Fc')\xrightarrow{\ \sim\ }
 \operatorname{Ex}_n(\M,\M').
$$

\end{theorem}
\begin{proof}
First, a distinguished $(n+2)$-angle all of whose first $n+2$ terms lie in
$j'\M'$ gives an $n$-exact sequence in $\M'$. Indeed, applying
$\Fc'(j'T,-)$ gives the $n$-kernel condition and applying
$\Fc'(-,j'T)$ gives the $n$-cokernel condition. In the first test the preceding group is
$\Fc'(j'T,\Sigma^{-1}j'X_{n+2})=0$ for the last stalk $j'X_{n+2}$.
In the second it is $\Fc'(\Sigma j'X_1,j'T)=0$ for the first
stalk $j'X_1$. These vanishings give exactness at both ends required
in the definition of an $n$-exact sequence. Hence the
restriction of an $(n+2)$-angulated functor is $n$-exact.

Let $F,G$ be two such functors and let $\eta$ be a natural transformation
between their restrictions. On a suspended stalk the suspension
isomorphisms of $F$ and $G$ uniquely prescribe the component of an
extension of $\eta$. More explicitly, let
$\phi^F_q\colon F\Sigma^q\xrightarrow{\sim}(\Sigma')^qF$ be the
iterated suspension isomorphism of $F$, using its inverse for negative
powers, and let $\phi^G_q$ denote the corresponding isomorphism of $G$.
The vertical isomorphisms in the following square determine its upper edge uniquely.
$$
\begin{tikzcd}[column sep=large,row sep=normal]
F(\Sigma^qjM)\arrow[r,dashed,"{\eta_{\Sigma^qjM}}"]\arrow[d,"{\phi^F_{q,jM}}"'] &
 G(\Sigma^qjM)\arrow[d,"{\phi^G_{q,jM}}"]\\
 (\Sigma')^qF(jM)\arrow[r,"{(\Sigma')^q\eta_{jM}}"'] & (\Sigma')^qG(jM)
\end{tikzcd}
$$
On a finite sum the components are the direct sum
of these prescribed maps. To check naturality it suffices to consider
one map between suspended stalks at a time. After removing a common
suspension, the only possible degrees are zero and one by
Corollary~\ref{intrinsiccriteria}. In degree zero the assertion is
naturality on $\M$. In degree one every map is the boundary of an
$n$-exact sequence by Theorem~\ref{bootstrap} and the degree $n$ Yoneda
comparison. Applying $F$ and $G$ to that sequence and using $\eta$ on
its terms gives a morphism of $n$-exact sequences in $\M'$. Their
boundaries are natural by Lemma~\ref{boundary} and agree with the
images of the original boundary under the suspension isomorphisms of
$F$ and $G$. This is the required naturality square. The matrix
calculation applies to every isomorphism between two decompositions of
an object. Hence it defines a natural transformation on all of $\Fc$
independently of those decompositions, since Theorem~\ref{bottomsplit}
expresses every object as such a sum. The same calculation gives
uniqueness and suspension compatibility.

Thus restriction is fully faithful. For canonical targets, Proposition~\ref{functors}(3) and Theorem~\ref{interior} extend each $n$-exact functor to an $(n+2)$-angulated functor. For arbitrary bounded targets, composing this extension with the equivalences over the sources from Theorem~\ref{absoluteunique} gives essential surjectivity.
\end{proof}

In particular, an $n$-exact equivalence between the sources lifts to an
$(n+2)$-angulated equivalence of the bounded targets, and a specified
natural isomorphism on stalks extends uniquely. Full faithfulness on natural transformations requires $n\ge2$. For a field $k$ and $R=k[\varepsilon]/(\varepsilon^2)$, Chen and Ye \cite[Lemma~5.3 and Theorem~7.1]{ChenYe} show that the restriction from the triangle center of $D^b(\fp R)$ to the center of $\fp R$ has nonzero kernel. Here restriction is split
surjective since a natural endomorphism of the identity on $\fp R$ acts
termwise on complexes. Thus the analogue of full faithfulness on natural
transformations already fails for the identity triangle functor in
dimension one.

The chosen identifications on $\M$ also determine the isomorphisms between such
equivalences. Fix targets $(\Fc,j)$ and $(\Fc',j')$, together with
equivalences $F,G\colon\Fc\to\Fc'$ and identifications
$\eta\colon Fj\xrightarrow{\sim}j'$ and
$\nu\colon Gj\xrightarrow{\sim}j'$. By
Theorem~\ref{restrictfunctors}, $\nu^{-1}\eta$ extends to a unique
natural isomorphism $F\xrightarrow{\sim}G$ compatible with suspension.

\begin{corollary}\label{allrepfinite}
Let $\Lambda$ be an $n$-representation-finite algebra over a field,
where $n\geq2$, and let $\M=\add M$ be its $n$-cluster tilting
subcategory. Every bounded $n$-derived category of $\M$ is
$(n+2)$-angulated equivalent over $\M$ to
$\add\{M[qn]\mid q\in\Z\}$. In particular this holds for the
standard category $\mathcal U_{m,n}$ of higher type $A$.
\end{corollary}
\begin{proof}
The shifted subcategory is the canonical target by
Corollary~\ref{jorgcomparison}. Apply Theorem~\ref{absoluteunique}.
\end{proof}

In the $n$-representation-finite case the coefficient category in
Theorem~\ref{stabledefects} is a module category. Write
$\underline{\M}$ for the quotient by maps through projective
$\Lambda$-modules. Every $X\in\M$ has a projective resolution of length
at most $n$ since $\operatorname{gl.dim}\Lambda\leq n$. Extending a
shorter resolution by zeros gives an $n$-exact sequence in $\M$, so
$\M$ has enough projectives for the defect construction of Hu, Ma,
Zhang and Zhou \cite[Section~3, Proposition~3.3]{HMZZ}. That construction
identifies the contravariant defects with $\fp\underline{\M}$. Here
the defects are precisely the objects of $\eff\M$, since every
epimorphism in $\M$ completes to an $n$-exact sequence. Hence
$$
 \eff\M\simeq\fp\underline{\M}
          \simeq\fp\underline{\operatorname{End}}_\Lambda(M),
$$
where the last equivalence is evaluation at the additive generator $M$.
For this stable endomorphism algebra, Iyama and Oppermann
\cite[Corollary~4.10 and Theorem~2.23]{IOstable} give the triangle
equivalence and the bound on global dimension that appear in
Theorem~\ref{stabledefects}.

\begin{example}\label{defectsharp}
The bound $n+1$ on $\operatorname{hd}(\eff\M)$ is attained for
every $n\geq2$. Let $\M=\M_{3,n}$ in $\fp A_3^{n-1}$ over a field
$k$. In the tuple description of Herschend and J{\o}rgensen
\cite[Theorem~2.16]{HJ}, the projective objects are indexed by the
$(n+1)$-tuples beginning with $1$. The nonprojectives are indexed
by the $n+2$ faces obtained by omitting one entry of
$\{2,\cdots,n+3\}$. Order them by decreasing omitted entry. The Hom
formula in the same theorem gives no morphisms from these faces to
the projectives. Between distinct faces the only nonzero Hom spaces
go from a face to its immediate successor, and both these spaces
and the endomorphism spaces of the faces have dimension one over $k$.
Consequently the stable endomorphism algebra is the path algebra
of the oriented line on $n+2$ vertices modulo paths of length two.
The syzygies of the simple at one end of the line pass through
each vertex simple in turn, reaching the projective simple after
$n+1$ steps. Starting at any other vertex gives a shorter resolution.
The global dimension is therefore $n+1$. The identification of
$\eff\M$ following Corollary~\ref{allrepfinite} gives the claimed equality.
\end{example}

Restricting the complete resolution of a defect to layer zero also
identifies the kernel of the Verdier quotient in
Proposition~\ref{envelope}.

\begin{corollary}\label{defectlocalization}
Under the hypotheses of Theorem~\ref{stabledefects}, the exact
inclusion $\eff\M\to\fp\M$ induces a fully faithful functor on
bounded derived categories. There is a Verdier localization sequence
$$
 \underline{\fp}\,\bigl(D_n^b(\M)\bigr)\longrightarrow
 K^b(\M)\longrightarrow D^b(\A_\M)
$$
in which the first functor identifies its domain with
$\mathcal N_n(\M)$.
\end{corollary}
\begin{proof}
Write $\rho$ for restriction from $\mathcal S$ to layer zero. It is
an exact functor from $\mathcal P$ to the category of all
$\M$-modules, and $\rho L_0$ is the inclusion on $\eff\M$. For an
epimorphism $p\colon T_1\to T_0$ choose the resolution of
$L_0V_p$ in the proof of Theorem~\ref{stabledefects}, retaining the
nonnegative homological degrees. On restriction its terms in
degrees $0,\cdots,n+1$ are the representables $\M(-,T_j)$, and
every later term is zero. The restricted complex is consequently
a projective resolution of $V_p$ both in $\fp\M$ and in all
$\M$-modules.

On each term $P$ of this resolution before restriction, the map
$\Hom_{\mathcal P}(P,L_0W)\to\Hom(\rho P,W)$ is an isomorphism.
For a term on layer zero both sides are evaluation at the same
object. For a term on a negative layer both vanish. These
identifications commute with the differentials. Thus restriction
induces isomorphisms on all positive Ext groups between $L_0V_p$
and $L_0W$, with the target computed in all $\M$-modules or,
equivalently, in $\fp\M$. The comparison is the map on Yoneda
extensions induced by $\rho$, since $\rho$ takes this projective
resolution to a projective resolution.

For $t>0$ the Frobenius identification
$\Ext^t_{\mathcal P}(L_0V,L_0W)\simeq
\mathcal D(L_0V,L_0W[t])$ sends a short exact sequence to its
connecting morphism and Yoneda products to compositions with
shifts. Hence the extension comparison of
Theorem~\ref{stabledefects} is the map induced by $L_0$ on positive
Ext groups under this identification. Composing with restriction
gives exactly the map induced by $\eff\M\hookrightarrow\fp\M$.
It is an isomorphism for all $t>0$ and also for $t=0$, since the
inclusion is full. For $t<0$ both groups vanish. Fix a shifted
stalk in the first variable and use the truncation triangles of a
bounded complex in the second variable. The long exact Hom sequences
and the five lemma give the comparison isomorphism by induction
on the number of its nonzero cohomology objects. Fix this second
complex and apply the same induction to the first variable. This
proves full faithfulness on both bounded derived categories.
The essential image consists of the
bounded complexes with effaceable cohomology. Indeed the
inclusion is exact, and any such complex is recovered by its
truncation triangles from its cohomology objects. The two descriptions of the localization fit into a diagram commuting up to natural isomorphism.
$$
\begin{tikzcd}[column sep=large,row sep=normal]
D^b(\eff\M)\arrow[r,hook]\arrow[d,"\sim"'] & D^b(\fp\M)\arrow[r]\arrow[d,"\sim"] & D^b(\A_\M)\arrow[d,equal]\\
 \underline{\fp}\,\mathcal S\arrow[r,hook] & K^b(\M)\arrow[r] & D^b(\A_\M).
\end{tikzcd}
$$
The left vertical equivalence is Theorem~\ref{stabledefects}. Under the middle equivalence, Proposition~\ref{envelope} identifies the subcategory of complexes with effaceable cohomology with $\mathcal N_n(\M)$. Hence the lower right arrow is the Verdier quotient by the image of the lower left arrow.
\end{proof}

For an arbitrary abelian category, Krause \cite[Remark~3.3]{Krause}
shows that the inclusion of effaceable functors can fail to induce
a fully faithful functor on bounded derived categories. In the
classical setting of an idempotent complete exact category, Neeman
\cite[Proposition~2.4]{Neeman} proves that the realization from the
bounded derived category of the heart of the acyclic complexes to
the homotopy category of bounded acyclic complexes is an equivalence
precisely in the hereditary case. Sauter
\cite[Chapter~12, Section~2]{Sauter} describes the corresponding
localization in terms of effaceable functors. For the higher
categories in Corollary~\ref{defectlocalization}, the entire stable
functor category is the kernel.

The uniqueness in Theorem~\ref{absoluteunique} concerns the distinguished $(n+2)$-angles and the embedding of $\M$. Jasso and Muro \cite[Theorem~A]{JM} study the uniqueness of differential graded enhancements in the derived Auslander--Iyama correspondence.

\vspace{3mm}

\noindent\textbf{Acknowledgements:}
Jing He is supported by the National Natural Science Foundation of China (Grant No. 12401045).

\vspace{3mm}
\noindent\textbf{Data Availability:}
Data sharing is not applicable to this article, as no datasets were generated or analysed during the current study.

\vspace{3mm}
\noindent\textbf{Conflict of Interests:}
The authors declare that they have no conflicts of interest.

\vspace{3mm}
\noindent{\bf Statement on AI:} The research program, principal ideas and strategy, and main mathematical constructions were conceived by the authors. ChatGPT (OpenAI) was used during paper preparation only as an auxiliary tool for exploratory mathematical discussion, locating relevant literature, checking intermediate arguments, and improving the exposition. All mathematical statements, proofs, and bibliographic references in the final manuscript were independently written or checked by the authors, who take full responsibility for the content.

\end{document}